\documentclass{amsart}
\usepackage{amssymb}

\title{Dual filtered graphs for Kac-Moody algebras}

\author{Shuai Jiang and Mark Shimozono}

\usepackage[utf8]{inputenc}
\usepackage{amsmath}
\usepackage{CJK}
\usepackage{nccmath}
\usepackage{tikz-cd}
\usepackage{tabularx}
\usepackage{geometry}
\usepackage{mathtools}
\usepackage{enumitem}
\usepackage{eulervm}
\usepackage[T1]{fontenc}
\usepackage{latexsym}
\usepackage{amsthm}
\usepackage{graphics}
\usepackage{lipsum}
\usepackage{mathdots}
\usepackage{mathrsfs}

\usepackage{stix}

\usepackage[colorlinks]{hyperref}

\usepackage[colorinlistoftodos]{todonotes}

\makeatletter
\renewcommand*\env@matrix[1][\arraystretch]{%
  \edef\arraystretch{#1}%
  \hskip -\arraycolsep
  \let\@ifnextchar\new@ifnextchar
  \array{*\c@MaxMatrixCols c}}
\makeatother

\usepackage{ytableau}
\ytableausetup{centertableaux}

\newtheorem{theorem}{Theorem}[section]
\newtheorem{lemma}[theorem]{Lemma}
\newtheorem{prop}[theorem]{Proposition}
\newtheorem{corollary}[theorem]{Corollary}
\newtheorem{conjecture}[theorem]{Conjecture}

\theoremstyle{remark}
\newtheorem{example}[theorem]{Example}
\newtheorem{remark}[theorem]{Remark}
\newtheorem{definition}[theorem]{Definition}

\numberwithin{equation}{section}

\newcommand{\abs}{{\mathrm{abs}}}
\newcommand{\af}{{\mathrm{af}}}
\newcommand{\al}{\alpha}

\newcommand{\bay}{\bar{y}}
\newcommand{\bC}{\mathbb{C}}
\newcommand{\bK}{\mathbb{K}}
\newcommand{\bL}{\mathbb{L}}
\newcommand{\bR}{\mathbb{R}}
\newcommand{\braket}[3]{\langle #1|#2|#3\rangle}
\newcommand{\bu}{\bar{u}}
\newcommand{\bx}{\bar{x}}
\newcommand{\bxs}{\boxbslash}
\newcommand{\bX}{\bar{X}}
\newcommand{\bY}{\mathbb{Y}}
\newcommand{\bZV}{\widehat{\Z V}}
\newcommand{\bZW}{\widehat{\Z W}}
\newcommand{\cA}{\mathcal{A}}
\newcommand{\cB}{{\mathcal{B}}}
\newcommand{\cC}{\mathcal{C}}

\newcommand{\cG}{\mathcal{G}}
\newcommand{\Ch}{\mathrm{Ch}}
\newcommand{\cH}{\mathcal{H}}
\newcommand{\cl}{\mathrm{cl}}

\newcommand{\cO}{\mathcal{O}}
\newcommand{\cont}{\mathrm{content}}

\newcommand{\cP}{{\mathcal{P}}}
\newcommand{\cT}{{\mathcal{T}}}
\newcommand{\cV}{\mathcal{V}}
\newcommand{\DL}[1]{d_{#1}}
\newcommand{\Dtr}{D^\tr}
\newcommand{\Eleft}{\overleftarrow{E}}
\newcommand{\Eright}{\overrightarrow{E}}
\newcommand{\es}{\mathrm{es}}
\newcommand{\ev}{\mathrm{ev}}
\newcommand{\fin}{{\mathrm{fin}}}
\newcommand{\fc}{\mathfrak{c}}
\newcommand{\fg}{\mathfrak{g}}
\newcommand{\Fl}{\mathrm{Fl}}
\newcommand{\Frac}{\mathrm{Frac}}
\newcommand{\gdot}{g_\bullet}
\newcommand{\GG}{\mathcal{G}}
\newcommand{\Gmin}{\mathcal{G}^{\mathrm{min}}}
\newcommand{\Gr}{\mathrm{Gr}}
\newcommand{\hdot}{h_\bullet}
\newcommand{\hed}{\mathrm{head}}
\newcommand{\hhd}{\widehat{h}_\bullet}
\newcommand{\Hom}{\mathrm{Hom}}
\newcommand{\hU}{\widehat{U}}
\newcommand{\id}{\mathrm{id}}

\newcommand{\Jleft}{\overleftarrow{J}}
\newcommand{\Jright}{\overrightarrow{J}}
\newcommand{\Kcen}{K_{\mathrm{cen}}}
\newcommand{\la}{\lambda}
\newcommand{\La}{\Lambda}
\newcommand{\Lad}{\mathcal{L}}
\newcommand{\level}{\mathrm{level}}
\newcommand{\lesslex}{<_{\lex}}
\newcommand{\lex}{\mathrm{lex}}

\newcommand{\mleft}{{\overleftarrow{m}}}
\newcommand{\mright}{{\overrightarrow{m}}}
\newcommand{\pair}[2]{\langle #1\,,\,#2\rangle}

\newcommand{\Phiv}{\Phi^{\vee\re}}
\newcommand{\Phivplus}{\Phi^{\vee\re+}}
\newcommand{\prj}{\mathrm{pr}}

\newcommand{\Q}{\mathbb{Q}}
\newcommand{\re}{\mathrm{re}}
\newcommand{\res}{\mathrm{res}}
\newcommand{\sh}{\mathrm{sh}}
\newcommand{\rht}{\mathrm{rht}}

\newcommand{\SY}{\mathbb{SY}}

\newcommand{\tdot}{t_\bullet}
\newcommand{\tFl}{\overline{\Fl}}
\newcommand{\tGr}{{\overline{\Gr}}}
\newcommand{\thuz}{{\theta^0}}
\newcommand{\tr}{\mathrm{tr}}
\newcommand{\tS}{\tilde{\mathfrak{S}}}

\newcommand{\ud}{u_\bullet}
\newcommand{\Utr}{U^\tr}

\newcommand{\Wt}{\mathrm{Wt}}
\newcommand{\Z}{\mathbb{Z}}
\newcommand{\xdot}{x_\bullet}
\newcommand{\ydot}{y_\bullet}

\DeclareMathOperator{\wt}{wt}

\begin{document}

\maketitle

\begin{abstract} Patrias and Pylyavskyy introduced dual filtered graphs, a $K$-theoretic analogue of dual graded graphs, which were introduced by Fomin to clarify and organize the Robinson-Schensted bijection. We introduce a family of dual filtered graphs for affine Kac-Moody algebras. Our definition comes directly from multiplication rules for Schubert bases in the $K$-homology of the affine Grassmannian and the $K$-cohomology of the affine flag variety.
In the large rank limit for untwisted affine type A we recover the M\"obius--Young dual filtered graph, which underlies Hecke insertion.
In the large rank limit for the twisted affine type $D_{n+1}^{(2)}$ we recover the shifted M\"obius--Young dual filtered graph of Patrias and Pylyavskyy.
\end{abstract}

\section{Introduction}
We use Chevalley rules in the $K$-theory of the affine Grassmannian to deduce Schensted-like enumeration theorems 
using the theory of dual filtered graphs introduced by Patrias and Pylyavskyy \cite{PP}.
This work is the $K$-theoretic analogue of the Kac-Moody dual graded graph of \cite{LS-dgg}.

\subsection{Dual graded graphs}
Fomin's \cite{F} formulation of dual graded graphs generalized and clarified the definition and properties of the Robinson-Schensted insertion algorithm, which provides a bijection between permutations and pairs of standard Young tableaux of the same shape. 

A graded graph is a directed graph $\Gamma = (V, E, \rho, m)$ with a vertex set $V$, a set of directed edges $E \subset V^2$, and a grading function $\rho: V \rightarrow \Z_{\geq 0}$, such that each directed edge $(v, w) \in E$ satisfies $\rho(w) = \rho(v) + 1$ and has a multiplicity $m(v, w) \in \Z_{\ge 0}$. Let $\Z V$ be the free abelian group of formal $\Z$-linear combinations of vertices. For a graded graph $\Gamma = (V, E, \rho, m)$, the up and down operators $U,D\in \mathrm{End}_{\Z}(\Z{}V)$ on $\Z V$ are defined by
\begin{align} \label{E: the up and down operators}
    U_{\Gamma}(v)=\sum_{\substack{w\in V \\ (v,w)\in E}} m(v,w)w \quad \text{and} \quad D_{\Gamma}(w)=\sum_{\substack{v\in V \\ (v,w)\in E}} m(v,w)v
\end{align}
A dual graded graph is a pair of graded graphs $(\Gamma_1, \Gamma_2)$ such that $\Gamma_1$ and $\Gamma_2$ have the same vertex sets and grading function, and there is a positive integer $r$ called the differential coefficient \cite{St} such that:
\begin{equation}\label{E:duality}
    D_{\Gamma_2} U_{\Gamma_1}- U_{\Gamma_1} D_{\Gamma_2}=r \cdot \id.
\end{equation}

With motivations rooted in affine Schubert calculus, Lam and Shimozono \cite{LS-dgg} constructed a dual graded graph for any Kac-Moody algebra $\fg$, dominant weight $\La$,
and central coroot lattice element $K$. For simplicity of exposition and to restrict ourselves to cases that are explicitly computable, we assume $\fg$ is of affine type. 
The vertex set is the affine Weyl group graded by the Coxeter length function.
The edges and multiplicities of $\Gamma_1$ are defined by the matrix coefficients of multiplication by
the class $c_1(L^{-\La})$ on the Schubert basis of the cohomology $H^*(\Fl)$ of the Kac-Moody affine flag variety $\Fl$ of $\fg$. This is called a Chevalley rule. Its explicit computation uses Bruhat covers labeled by integers. 
For $\Gamma_2$ in the case of affine root systems there is essentially one choice for $K$, namely, the canonical central element $\Kcen$. 
There is an action of the homology $H_*(\Gr)$ of the affine Grassmannian $\Gr$ associated to $\fg$
on $H^*(\Fl)$ which restricts to an action on $H^*(\Gr)$.
The degree 2 homology Schubert class in $H_*(\Gr)$, which is indexed by the affine simple reflection $s_0$,
defines an operator on $H^*(\Fl)$ which directly gives the multiplicities of $\Gamma_2$.
When restricted to $H^*(\Gr)$ this operator is the adjoint of the Pontryagin multiplication of this
degree 2 class on $H_*(\Gr)$. The computation of this operator involves the left weak Bruhat order on $W$.
In \cite{LS-dgg} it is shown that when $\La=\La_0$ is the $0$-th affine fundamental weight and $K=\Kcen$, 
the dual graded graph on $W$ restricts to one on the affine Grassmannian elements $W^-$ which in type $A_{n-1}^{(1)}$ are in bijection
with $n$-core partitions \cite{LLMSSZ}. It is shown in \cite{LS-dgg} that the large rank limit of the affine type A dual graded graph coincides with the Young dual graded graph controlling the Robinson-Schensted bijection.

\subsection{Dual filtered graphs}
Patrias and Pylyavskyy \cite{PP} introduced the notion of dual filtered graphs. These definitions relax the condition governing grading change across edges and satisfy a slightly different commutation relation between up and down operators compared with \eqref{E:duality}. The prototypical example comes from their M\"obius--Young dual filtered graph, which is the structure underlying 
Hecke insertion \cite{BKSTY}, a Schensted-like bijection involving pairs of tableaux, one increasing and the other set-valued, which was invented to give formulas for $K$-classes of quiver degeneracy loci.
By \cite{Bu} the Schubert basis in the $K$-theory of the Grassmannian (the Grassmannian Grothendieck polynomials)
is realized as generating functions of set-valued tableaux. This is a hint that $K$-theory should produce dual filtered graphs.

Our purpose is to provide a class of examples of dual filtered graphs coming directly from the $K$-theory Schubert calculus of the affine Grassmannians for any affine type, untwisted or twisted. Our definitions differ from those of \cite{PP} but they are equivalent: this is explained in \S \ref{SS:PP}. Our conventions were designed according to the principle that the up and down operators should be viewed as Chevalley operators on $K$-cohomology expressed in the basis of classes of structure sheaves of Schubert varieties in Kashiwara's thick affine flag scheme, after a change of signs that makes all multiplicities nonnegative (Proposition~\ref{R:sign twist}).

A \emph{filtered graph} is a tuple $\Gamma=(V,E,\rho,m)$ with the same ingredients as a graded graph with the following changes: 
for $(v,w)\in E$, $\rho(w) \ge \rho(v)$ and $m(v,w)\in \Z_{\ge0}$. 
Say $\Gamma$ is \emph{$U$-defined} if for any $v\in V$ there are finitely many $z\in V$
such that $m(z,v)\ne0$. 
Say $\Gamma$ is \emph{$D$-defined} if for any $z\in V$ there are finitely many $v\in V$
such that $m(z,v)\ne0$. 
Say that a filtered graph is \emph{strict} if
$\rho(w)>\rho(v)$ for all $(v,w)\in E$.
For a filtered graph $\Gamma$ one defines $U_\Gamma$ and $D_\Gamma$ with the same formula as for a graded graph. 
If $\Gamma$ is $U$-defined then $U$ is a well-defined operator on the completion
$\bZV = \prod_{v\in V} \Z \,v$ consisting of possibly infinite linear combinations of elements of $V$.
If $\Gamma$ is $D$-defined then $D$ is a well-defined operator on $\bZV$.

The pair $(\Gamma_1, \Gamma_2)$ is a dual filtered graph if and only if 
$\Gamma_1$ and $\Gamma_2$ are filtered graphs that share the same vertex set and grading function, 
$\Gamma_1$ is $U$-defined and strict, $\Gamma_2$ is $D$-defined, and there is an $r\in \Z_{\ge0}$ such that the following identity holds as operators on $\bZV$:
\begin{equation} \label{E: dual filtered graph properties}
    D_{\Gamma_2} U_{\Gamma_1}- U_{\Gamma_1} D_{\Gamma_2}=r \left( \id + U_{\Gamma_1}\right).
\end{equation}
Again we call $r$ the differential coefficient.

\subsection{Kac-Moody dual filtered graph \texorpdfstring{$\Gamma_\La$}{Gamma\_Lambda}}
For a Kac-Moody algebra $\fg$, dominant integral weight $\La$ and central coroot lattice element $K$, one may construct a pair $\Gamma_{(\La,K)} = (\Gamma_1(\La),\Gamma_2(K))$ of filtered graphs.
In this article we do this for $\fg$ of affine type (untwisted or twisted) and $K$ equal to the canonical central element $\Kcen$\footnote{The element $K$ must be central. In affine type $\Kcen$ is the distinguished generator of the central elements. The proof of Theorem~\ref{C:main conjecture} uses only that $\Kcen$ is central.} and write
$\Gamma_\La=\Gamma_{\La,\Kcen}$. 
Both graphs $\Gamma_1(\La)$ and $\Gamma_2=\Gamma_2(\Kcen)$ 
have vertex set equal to the affine Weyl group $W$, with grading given by the length function.
Let $[L^{-\La}]\in K^*(\tFl)$ be the class of the standard line bundle of weight $-\La$ on the Kashiwara thick flag scheme $\tFl$
associated with $\fg$. Up to the sign $(-1)^{\ell(v)-\ell(z)+1}$, the $\Gamma_1(\Lambda)$ multiplicities are given by a Chevalley rule \cite{LenS} for
the matrix entries of the action of multiplication
by $\id - [L^{-\La}]$ on the structure sheaf basis $\cO^w$ of finite codimensional
Schubert varieties in $K^*(\tFl)$; the sign is removed by conjugating with $w\mapsto(-1)^{\ell(w)}w$ (Proposition~\ref{R:sign twist}). In \S \ref{S:Lambda chains} we describe the $\La$-chain model of \cite{LP}, which is used in \cite{LenS} to give an explicit combinatorial formula for these Chevalley coefficients. The multiplicities of the dual filtered graph $\Gamma_\La$ are given in \S \ref{S:dual}.

Our main result is the following theorem, which is proved in \S \ref{S:dual}. We write
$\braket{v^*}{F}{z}$ for the coefficient of $v$ in $F(z)$.

\begin{theorem}\label{C:main conjecture}
For every dominant integral affine weight $\La$, the pair $\Gamma_\La$
is a dual filtered graph
with differential coefficient
$r=\pair{\Kcen}{\La}$. 
\end{theorem}

The proof appears in \S \ref{S:dual} and \S \ref{S:proof master}.
Unlike the short sweet proof of duality 
for the Kac-Moody dual graded graphs in \cite{LS-dgg}, the proof of duality
of the corresponding dual filtered graph is considerably more involved.
The reason is that the Chevalley rule in cohomology is controlled by single
labeled Bruhat covers, while the corresponding rule in $K$-cohomology (\cite{LenS}, using the $\La$-chain technology of \cite{LP})
involves arbitrarily long chains of labeled Bruhat covers with a 
nontrivial condition (decreasing $\La$-hyperplane condition).

In \S \ref{S:parabolic} we show that when $\La$ is a multiple of $\La_0$ (modulo $\delta$), the Kac-Moody dual filtered graph $\Gamma_\La$
on the affine Weyl group $W$ restricts to the subset $W^-$ of Grassmannian elements.

In \S \ref{S:count} we remind the reader of enumerative identities that arise from dual filtered graphs.

In \S \ref{sec:affine-type-A} we recover the M\"obius--Young dual filtered graph by taking the $n\to\infty$ limit of $\Gamma_{\La_0}$ for affine type $A_{n-1}^{(1)}$, where $\La_0$ is the $0$-th affine fundamental weight. In \S \ref{sec:shifted-mobius-young} we describe the analogous operators for the twisted affine type $D^{(2)}_{n+1}$, whose Grassmannian elements are the self-conjugate $2n$-cores, and prove
that their $n\to\infty$ limit is the shifted M\"obius--Young dual filtered graph of \cite{PP} (Theorem~\ref{T:shifted limit}).
This should be related to a $K$-theoretic analogue of folding for dual graded graphs studied in \cite{LS-dgg}.

In the appendices \S \ref{S:app up} and \S \ref{S:app down} we explain the $K$-theoretic affine Kac-Moody Schubert geometry that was used to find the dual filtered graph $\Gamma_\La$.

\subsection{AI Statement}
AI was used to find some proofs in \S 8 and \S 9, namely, the results that
showed that our dual filtered graphs in types $A_{n-1}^{(1)}$ and $D_{n+1}^{(2)}$
converged in the large rank limit to the M\"obius--Young and shifted M\"obius--Young dual shifted graphs respectively. Human computer programming in sage-math was used to discover the initial duality relation among the geometrically-defined up and down operators. The proof of duality was entirely human-derived. AI was also used to check validity of proofs and to streamline arguments. The authors take full responsibility for the contents of this article. Many of the main ideas and techniques originate from the first author's Ph. D. thesis \cite{J}.

\section{Affine root system and affine Weyl group}
\label{S:affine root system}

\subsection{Affine root system}
\label{SS:root system}
Let $\mathfrak{g}$ be a Kac-Moody Lie algebra of affine type \cite{Kac}, untwisted or twisted,
with the Dynkin node $0$ labeled as in \cite[\S~4.8, Tables Aff1--Aff3]{Kac},
$\mathfrak{g}_\fin$ its classical subalgebra,
$I_\fin=\{1,2,\dotsc,n\}$ the Dynkin node set for $\mathfrak{g}_\fin$
and $I=\{0\}\sqcup I_\fin$ the affine Dynkin node set.

The affine weight lattice $P$ is by definition the free $\Z$-module 
with basis $\{a_0^{-1}\delta\} \sqcup \{\La_i\mid i\in I\}$, where $a_0\in\{1,2\}$ is the mark of node $0$ defined below
($a_0=2$ for $A_{2n}^{(2)}$ and $a_0=1$ otherwise).
The element $\delta$ is called the null root and the $\La_i$ are the affine fundamental weights.
Let $P^*=\Hom_\Z(P,\Z)$ and denote by
$\pair{\cdot}{\cdot}: P^* \otimes_\Z P \to \Z$ the evaluation pairing.
The ordered basis $\{a_0^{-1}\delta,\La_0,\La_1,\dotsc,\La_n\}$ of $P$
has dual basis of $P^*$ given by $\{d, \alpha_0^\vee,\alpha_1^\vee,\dotsc,\alpha_n^\vee\}$.
The element $d$ is called the degree generator and $\alpha_i^\vee$ is the simple coroot for $i\in I$. Let $P^+ = \{\La\in P\mid \text{$\pair{\alpha_i^\vee}{\La} \ge0$ for all $i\in I$} \}$ be the dominant weights. 

Let $A=(a_{ij})_{i,j\in I}$ be the affine Cartan matrix \cite[\S~4.8]{Kac}. It is fully determined by the affine Dynkin diagram. Let $(a_i)_{i\in I}$ and $(k_i)_{i\in I}$ be the relatively prime
positive integer vectors satisfying
$\sum_{i\in I}a_i a_{ji}=0$ and
$\sum_{i\in I}k_i a_{ij}=0$ for every $j\in I$. The $k_i$ are Kac's dual marks $a_i^\vee$ \cite{Kac}.
In every affine type $k_0=1$, and $a_0=1$ except for $A_{2n}^{(2)}$, where $a_0=2$ \cite[\S~6.1]{Kac}.

Define the affine simple roots $\{\alpha_i\mid i\in I\} \subset P$ by 
$\alpha_j = \delta_{j0}a_0^{-1}\delta + \sum_{i\in I} a_{ij} \La_i$ for $j\in I$ where $\delta_{ij}$ is the Kronecker delta. We have $\pair{\alpha_i^\vee}{\alpha_j}=a_{ij}$ for $i,j\in I$.
Let $Q=\bigoplus_{i\in I} \Z\alpha_i \subset P$ be the root lattice.

The canonical central element is $\Kcen=\sum_{i\in I}k_i\alpha_i^\vee$. Since the Cartan matrix $A$ kills the column vector with coefficients $a_j$ for $j\in I$, the definition of the
$\alpha_j$ gives $\sum_{i\in I}a_i\alpha_i=\delta$, as in \cite[\S~6.1]{Kac}.
The $\alpha_j$ are linearly independent.
Using the definitions we have
$\pair{\Kcen}{\alpha_j} = 0$ for all $j\in I$. In particular
\begin{equation}\label{E:Kcen property}
\pair{\Kcen}{\beta} = 0
\qquad\text{for all $\beta\in Q$.}
\end{equation}
The affine Weyl group $W$ is generated by the simple reflections $s_i$ for $i\in I$.
Their actions on $P$ and $P^*$ are given by
\begin{align}
\label{E: action on root}
s_i\la
&=\la-\pair{\alpha_i^\vee}{\la}\alpha_i
&&\text{for all $\la\in P$} \\
\label{E: action on coroot}
s_i\mu
&=\mu-\pair{\mu}{\alpha_i}\alpha_i^\vee
&&\text{for all $\mu\in P^*$.}
\end{align}
Write $\ell(w)$ for Coxeter length, and call an expression
$w=s_{i_1}\cdots s_{i_{\ell(w)}}$ a reduced word for $w$.
The evaluation pairing is $W$-invariant: 
\begin{align}\label{E:pairing W invariant}
\pair{w(\mu)}{w(\la)}=\pair{\mu}{\la} \qquad\text{for all $w\in W$, $\la\in P$, and $\mu\in P^*$.}
\end{align}
Using \eqref{E:Kcen property}, $\Kcen$ is $W$-invariant:
\begin{align}\label{E:W invariance of Kcen}
  w \Kcen = \Kcen \qquad\text{for all $w\in W$.}
\end{align}

Define $\level:P\to\Z$ by $\level(\la):=\pair{\Kcen}{\la}$.
By \eqref{E:W invariance of Kcen} and \eqref{E:pairing W invariant} we have
\begin{align}\label{E:W preserves level}
  \level(w\la)=\level(\la)\qquad\text{for all $w\in W$.}
\end{align}

Let $W_\fin=\langle s_i:i\in I_\fin\rangle$ be the classical Weyl group. Let $W^-$ denote the set of minimum-length representatives of
the cosets in $W/W_\fin$. Its elements are called (affine) Grassmannian elements.

The classical weight lattice is $
P_\fin\cong P/(\Z a_0^{-1}\delta\oplus\Z\La_0)
      =\bigoplus_{i\in I_\fin}\Z\omega_i$,
where $\omega_i$ is the classical fundamental weight, the image of $\La_i$ under the quotient map
$\cl:P\to P_\fin$. There is a lift of $P_\fin$ to the level-zero part of $P/\Z a_0^{-1}\delta$, via the section
$\omega_i\longmapsto\La_i-k_i\La_0$ for 
$i\in I_\fin$. Under this lift
\begin{equation}\label{E:Kcen P}
\pair{\Kcen}{P_\fin} = 0
\end{equation}
by \eqref{E:Kcen property} since $\Q \otimes_{\Z} P_\fin = \Q\otimes_{\Z} Q_\fin$ where $Q_\fin= \bigoplus_{i\in I_\fin} \Z\alpha_i \subset Q$.

\subsection{Reflections, coroots, left weak Bruhat order}
The affine coroot lattice is $Q^\vee=\bigoplus_{i\in I}\Z\alpha_i^\vee\subset P^*$.
Set $Q^+=\bigoplus_{i\in I}\Z_{\geq0}\alpha_i$ and define the set of real affine roots
$\Phi^\re=W\cdot\{\alpha_i:i\in I\}$ and its decomposition $\Phi^\re = \Phi^{\re+}\sqcup \Phi^{\re-}$
into its positive part
$\Phi^{\re+} = \Phi^\re\cap Q^+$ and negative part
$\Phi^{\re-}=-\Phi^{\re+}$.
For $u\in W$ and $i\in I$, the real root $\beta=u\alpha_i\in\Phi^\re$ has associated coroot
$\beta^\vee = u\alpha_i^\vee$ and associated reflection $s_\beta=us_i u^{-1}$.
These definitions are independent of the choice of $u$ and $i$.
For all $\beta\in \Phi^{\re}$ we have $s_\beta(\la)=\la-\pair{\beta^\vee}{\la}\beta$ for all $\la\in P$,
and $s_\beta(\mu) = \mu - \pair{\mu}{\beta} \beta^\vee$ for all $\mu\in P^*$. 
Let $\Phivplus=\{\beta^\vee:\beta\in\Phi^{\re+}\}$ be the set of
positive real affine coroots.
For $\beta\in \Phi^{\re+}$ we define $s_{\beta^\vee}=s_\beta\in W$.
We write $\gamma^\vee>0$ if $\gamma^\vee \in \Phi^{\vee\re+}$
and $\gamma^\vee<0$ if $-\gamma^\vee>0$. 

The Bruhat order $\le$ on $W$ is generated by the covers
$w\lessdot ws_\alpha$ for $w\in W$ and $\alpha\in\Phi^{\re+}$ satisfying
$\ell(ws_\alpha)=\ell(w)+1$. We say that $\alpha^\vee>0$ is the
\emph{right reflection coroot} of the cover.

\begin{definition}
For $j\in I$ the covers in $W$ of the form $w \lessdot s_jw$ are called \emph{$j$-vertical} covers.\footnote{The name is inspired by the diagram \eqref{E:preladder}.} Using all $j\in I$ the union of $j$-vertical covers 
are the covering relations of the left weak Bruhat order $\preceq$ on $W$.
The left descent and ascent sets of $w\in W$ are denoted
\begin{align}
D_L(w)&=\{j\in I:s_jw < w\},
\label{E:DL}\\
A_L(w)&=\{j\in I:w < s_jw\}.
\end{align}
\end{definition}
Clearly $D_L(w)\sqcup A_L(w)=I$. If $j\in D_L(w)$ (resp. $j\in A_L(w)$) we call $w$ a $j$-descent (resp. $j$-ascent).

\begin{lemma}[Diamond Lemma {\cite[\S~2.2]{BB}}]
\label{L:diamond lemma}
Let $s$ be a simple reflection and $x\lessdot y$.
\begin{enumerate}
\item If $sy<y$ and $x\ne sy$, then $sx<x$ and $sx\lessdot sy$.
\item If $sx>x$ and $y\ne sx$, then $sy>y$ and $sx\lessdot sy$.
\item In particular, if $sx>x$ and $sy<y$, then $y=sx$. If $sx>x$ and $sy>y$, or $sx<x$ and $sy<y$, then
$sx\lessdot sy$.
\end{enumerate}
\end{lemma}

\subsection{\texorpdfstring{$j$}{j}-absent Bruhat chains and iterating the Diamond Lemma}

For $z,v\in W$ let $\Ch(z,v)$ be the set of saturated Bruhat chains from $z$ to $v$. A chain is \emph{$j$-present} if it contains a $j$-vertical cover and \emph{$j$-absent} otherwise. Denote by $\Ch_j(z,v)$ (resp. $\Ch_j^\abs(z,v)$) the subsets of $\Ch(z,v)$
given by the $j$-present (resp. $j$-absent) chains.

\begin{lemma} \label{L:absent chain ladder}
Let $x,y,\bx,\bay\in W$, $j\in I$, with $\bx=s_jx$ and $\bay=s_jy$.
\begin{enumerate}
   \item Suppose $j\in A_L(x)$ and $\Ch_j^\abs(x,y)\ne\emptyset$.
    Then left multiplication by $s_j$ gives an injective map
    $\Ch_j^\abs(x,y)\to \Ch_j^\abs(\bx,\bay)$ and $j\in A_L(y)$.
    \item Suppose $j\in D_L(\bay)$ and $\Ch_j^\abs(\bx,\bay)\ne\emptyset$.
    Then left multiplication by $s_j$ gives an injective map
    $\Ch_j^\abs(\bx,\bay)\to \Ch_j^\abs(x,y)$ and $j\in D_L(\bx)$.
    \item In particular
    $j\in A_L(x)$ and $\Ch_j^\abs(x,y)\ne\emptyset$ if and only if 
    $j\in D_L(\bay)$ and $\Ch_j^\abs(\bx,\bay)\ne\emptyset$, and in this case left multiplication by $s_j$
    gives a bijection $\Ch_j^\abs(x,y)\cong \Ch_j^\abs(\bx,\bay)$. 
\end{enumerate}
All these maps preserve the sequence of right reflection coroots.
\end{lemma}
\begin{proof} For (1), let $\ud=(u_0\lessdot  \dotsm \lessdot u_L)\in \Ch_j^\abs(x,y)$ with right reflection
coroots $\beta_1^\vee,\dotsc,\beta_L^\vee$, installed as the lower row of the following diagram, and let
$\bu_p=s_ju_p$ for $0\le p\le L$. By definition $u_p\lessdot \bu_p$ is a $j$-vertical cover if and only if
$j\in A_L(u_p)$.
\begin{equation}\label{E:preladder}
\begin{tikzcd}
   \bx= \bu_0 \arrow[r,"\cdot s_{\beta_1^\vee}"] & \bu_1 \arrow[r,"\cdot s_{\beta_2^\vee}"] & \dotsm \arrow[r,"\cdot s_{\beta_L^\vee}"] & \bu_L=\bay \\
   x= u_0 \arrow[u,"s_j\cdot"] \arrow[r,swap,"\cdot s_{\beta_1^\vee}"] & u_1 \arrow[u,"s_j\cdot"]\arrow[r,swap,"\cdot s_{\beta_2^\vee}"] &\dotsm \arrow[r,swap,"\cdot s_{\beta_L^\vee}"] & u_L=y\arrow[u,"s_j\cdot"]
\end{tikzcd}
\end{equation}

Since $j\in A_L(x)$, $u_0\lessdot\bu_0$ is a $j$-vertical cover. If $u_p\lessdot\bu_p$ is $j$-vertical, then
$u_{p+1}\ne\bu_p$ by $j$-absence, so Lemma~\ref{L:diamond lemma}(2) gives $j\in A_L(u_{p+1})$ and
$\bu_p\lessdot\bu_{p+1}=\bu_p s_{\beta_{p+1}^\vee}$. By induction the top row is a saturated Bruhat chain from $\bx$ to
$\bay$ with the same right reflection coroots, and $j\in A_L(y)$. It is $j$-absent: if $\bu_{p+1}=s_j\bu_p$, then
$u_{p+1}=\bu_p=s_ju_p$, contradicting the $j$-absence of $\ud$. Left multiplication by $s_j$ is injective.

Part (2) is proved in the same way, starting from a chain in the top row and applying
Lemma~\ref{L:diamond lemma}(1) from right to left. Part (3) follows from (1) and (2).
\end{proof}

\subsection{\texorpdfstring{$j$}{j}-switching}

\begin{definition}[Elementary $j$-switch]
\label{D:elementary-j-switch-final}
Let $x\lessdot y\lessdot z$ be a chain of length 2
such that $x$ and $y$ are $j$-ascents and $z$ is a $j$-descent. 
By Lemma \ref{L:diamond lemma}(3) $z=s_jy$
and $x\lessdot y'=s_jx \lessdot z$, so $y'$ is a $j$-descent.
We call the operation that changes $x\lessdot y\lessdot z$
to $x\lessdot y'\lessdot z$ an elementary left $j$-switch (because it moves the $j$-vertical edge to the left,
that is, earlier in the chain). Its inverse is called an elementary right $j$-switch, which applies whenever
the chain consists of a $j$-ascent, a $j$-descent, and a $j$-descent in that order.

For a saturated Bruhat chain $\xdot$, performing an elementary left $j$-switch at three consecutive vertices (which only changes one interior vertex and leaves all others unchanged) is called an elementary left $j$-switch on $\xdot$.
Elementary right $j$-switches on $\xdot$ are defined similarly.
\end{definition}

\[
\begin{tikzcd}
    & z \\
x \arrow[r, swap, "\cdot s_{\alpha^\vee}"] & y \arrow[u,"s_j\cdot"] 
\end{tikzcd}
\qquad \begin{matrix}
\text{left $j$-switch} \\
    \text{$\longrightarrow$}\\
    \text{$\longleftarrow$} \\
    \text{right $j$-switch}
\end{matrix}
\qquad
\begin{tikzcd}
y' \arrow[r, "\cdot s_{\alpha^\vee}"]    & z \\
x \arrow[u,"s_j\cdot"] 
\end{tikzcd}
\]

\begin{remark}\label{R:preladder}
In the diagram \eqref{E:preladder} of Lemma \ref{L:absent chain ladder} consider the set of saturated chains
from $x$ to $\bay$ that pass through the two-row rectangular poset. There are $L+1$ such chains,
uniquely specified by their $j$-vertical cover. For $0\le p \le L$ let $x_\bullet^{(p)}$ be the saturated chain
that goes from $x=u_0$ along the bottom row to $u_p$, then the
$p$-th $j$-vertical cover $u_p \lessdot \bu_p$, and then follows the top row from $\bu_p$ to $\bu_L=\bay$.
Right elementary $j$-switches go from $x_\bullet^{(p)}$ to $x_\bullet^{(p+1)}$ for all $0\le p<L$,
while left elementary $j$-switches go from $x_\bullet^{(p)}$ to $x_\bullet^{(p-1)}$ for $1\le p\le L$.
\end{remark}

\subsection{Switching classes, connectors, regions, and ladders}
\begin{definition}[Switching classes]
Fix $z,v\in W$ and $j\in I$.
Denote by $\sim_j$ the equivalence relation on $\Ch(z,v)$ generated by left and right elementary $j$-switches.
The $\sim_j$-equivalence classes are called \emph{$j$-switching classes}.
\end{definition}

\begin{definition}[Connectors and regions]
\label{D:j-connectors-and-regions}
Fix $j\in I$. We say that a cover $x\lessdot y$ is a
descent-to-descent cover if $x$ and $y$ are both left $j$-descents.
Ascent-to-ascent, ascent-to-descent, and descent-to-ascent covers are defined similarly.

A descent-to-ascent cover is called a \emph{$j$-connector}.

Viewing a saturated Bruhat chain $\xdot$ as a directed graph that is a directed path,
the \emph{$j$-regions} of $\xdot$ are the connected components (each a directed path,
possibly having only one vertex) that remain after the
$j$-connector edges are cut. \emph{Carrier regions} are those that contain a
$j$-vertical edge; those that do not are \emph{non-carrier regions}.
\end{definition}

\begin{lemma} \label{L:region structure} In a $j$-present chain from $z$ to $v$:
\begin{enumerate}
\item An edge is vertical if and only if it is an ascent-to-descent edge.
\item Each region consists of ascents followed by descents, and so has at most one vertical edge.
\item Every region other than the first and last is a carrier.
\item The first region is a noncarrier if and only if $j\in D_L(z)$, and in that case consists of descents only.
The last region is a noncarrier if and only if $j\in A_L(v)$, and in that case consists of ascents only. 
\end{enumerate}
\end{lemma}
\begin{proof} (1) A $j$-vertical cover $x\lessdot s_jx$ is ascent-to-descent by definition, and an ascent-to-descent
cover is $j$-vertical by Lemma~\ref{L:diamond lemma}(3). (2) A region contains no descent-to-ascent cover, so it
consists of ascents followed by descents, and by (1) it has at most one vertical edge. (3) A region other than the
first and last starts just after a connector, hence with an ascent, and ends just before one, hence with a descent.
So it contains an ascent-to-descent edge, which is vertical by (1). (4) If $j\in D_L(z)$, then by (2) the first
region consists of descents only, so it is a noncarrier. If $j\in A_L(z)$, then the chain, being $j$-present,
contains a descent. No connector precedes the first descent, so the first descent lies in the first region, and
the edge into it is vertical by (1). The statement for the last region follows in the same way, using the last
ascent.
\end{proof}

Lemma \ref{L:region structure} tells us the following. The connector covers are constant on each switching class:
a switch at $x_t$ changes only $x_t$, from an ascent to a descent (or back) while $x_{t-1}$ is an ascent and 
$x_{t+1}$ a descent. Hence the positions of regions inside the chain remain constant over a switching class.
Finally, switching just moves a vertical edge within a region, so whether or not a region is a carrier remains constant on switching classes.

\begin{definition}[$j$-ladders]
\label{D:j-ladder-revised}
The $j$-ladder of a chain $\xdot$ with respect to a fixed carrier region $R$ (more precisely the set of positions of the region within the chain) is the maximal connected family containing $\xdot$ obtained by switching the unique vertical edge within $R$,
while fixing the chain outside that region. It is denoted $\Lad_{j,R}(\xdot)$. 
\end{definition}

Equivalently, $\Lad_{j,R}(\xdot)$ is the class of $\xdot$ under $j$-switches inside $R$. If $R$ has $L+1$
covers, then by Remark~\ref{R:preladder} the chains of $\Lad_{j,R}(\xdot)$ agree with $\xdot$ outside $R$, and inside
$R$ they are the $L+1$ paths $x_\bullet^{(p)}$ through \eqref{E:preladder}, from the $j$-ascent $u_0$ at the start of
$R$ to the $j$-descent $\bu_L$ at its end.

\begin{example} 
Work in affine type $A_4^{(1)}$ and take $j=1$. The following ladder has only one region.
Let $\beta_1^\vee=\alpha_2^\vee+\alpha_3^\vee$ and $\beta_2^\vee=\alpha_2^\vee+\alpha_3^\vee+\alpha_4^\vee$. The corresponding reflections are 
$s_{\beta_1^\vee}=s_2s_3s_2$ and $s_{\beta_2^\vee}=s_2s_3s_4s_3s_2$.
Consider the following diagram of Bruhat covers. The edge label $s_1\cdot$ from $x$ to $y$ means $x<y=s_1x$ 
and the label $\cdot s_\alpha$ from $x$ to $y$ means $x\lessdot y=xs_\alpha $.
\[
\begin{tikzcd}[column sep=large,row sep=large]
s_1s_2
  \arrow[r,"\cdot s_{\beta_1^\vee}"]
&
s_1s_3s_2
  \arrow[r,"\cdot s_{\beta_2^\vee}"]
&
s_1s_4s_3s_2
\\
s_2
  \arrow[r,"\cdot s_{\beta_1^\vee}"']
  \arrow[u,"s_1\cdot"]
&
s_3s_2
  \arrow[r,"\cdot s_{\beta_2^\vee}"']
  \arrow[u,"s_1\cdot"]
&
s_4s_3s_2
  \arrow[u,"s_1\cdot"']
\end{tikzcd}
\]
This diagram of covers defines the ladder consisting of the three chains
\begin{align*}
\xdot^{(0)}
&=(s_2\lessdot s_1s_2\lessdot s_1s_3s_2
       \lessdot s_1s_4s_3s_2),\\
\xdot^{(1)}
&=(s_2\lessdot s_3s_2\lessdot s_1s_3s_2
       \lessdot s_1s_4s_3s_2),\\
\xdot^{(2)}
&=(s_2\lessdot s_3s_2\lessdot s_4s_3s_2
       \lessdot s_1s_4s_3s_2)
\end{align*}
which are precisely the paths from $s_2$ to $s_1s_4s_3s_2$ in this diagram.
Their unique $1$-vertical edges occur in the first, second, and third positions, respectively.
There are no connectors and there is a single region $R$ which is a carrier region with three edges.
Successive routes differ by one elementary $1$-switch.
\end{example}

\begin{remark}\label{R:product of ladders}
A switching class is the product of its ladders in the following sense.
Fix a switching class $\fc$, a chain $\xdot\in\fc$, and its carrier regions $R_1,\ldots,R_q$, labeled from earlier to later in $\xdot$.
There is a bijection $\prod_{\ell=1}^{q}\Lad_{j,R_\ell}(\xdot) \longrightarrow\fc.$
Given one chain from each ladder $\Lad_{j,R_\ell}(\xdot)$, form a chain that agrees with the $\ell$th chosen chain on $R_\ell$, while retaining the connector edges and noncarrier regions of $\xdot$. Switches in different carrier regions change disjoint sets of interior vertices, so these choices can be made independently. Conversely, a chain in $\fc$ determines its $\ell$th factor by retaining its segment in $R_\ell$
and restoring $\xdot$ outside that region.
\end{remark}

\section{\texorpdfstring{$\La$}{Lambda}-chains and \texorpdfstring{$\La$}{Lambda}-paths}
\label{S:Lambda chains}
In this section we recall the notion of $\La$-chain from \cite{LP, LP1}. We use the 
language of \cite[Definition 4.3]{LenS}. These are used in the definition of the Kac-Moody filtered graph $\Gamma_1(\La)$ in \S \ref{S:dual}. The new material is Lemma \ref{L: number of lambda chain reflection formula}, which is proved in the first author's doctoral thesis \cite{J}, and the insertion counts in Lemmas \ref{L:hyperplane-insertion-count} and \ref{L:ladder-insertion-count}.

\subsection{\texorpdfstring{$\La$}{Lambda}-chains and hyperplane counts}
Let 
\[
H_{\alpha^\vee,t}
=\{x\in\bR\otimes_{\Z}P:
       \pair{\alpha^\vee}{x}=t\}
\]
be the hyperplane normal to $\alpha^\vee\in \Phivplus$
at height $t\in\Z$. Let $\cH = \{ H_{\alpha^\vee,t}\mid \text{$\alpha^\vee\in \Phivplus$, $t\in \Z$} \}$
be the set of all such hyperplanes. We will write $(\alpha^\vee,t)$ for $H_{\alpha^\vee,t}$.

Fix $\La\in P^+$. We call $H_{\alpha^\vee,t}\in \cH$ a \emph{$\La$-hyperplane} if
$0\leq t<\pair{\alpha^\vee}{\La}$.
Let $\cH_\La$ be the set of $\La$-hyperplanes.

Given a total order on $\cH_\La$, $h\in \cH_\La$,
and $\eta^\vee\in\Phivplus$, define the counting function
\[
N_{<h}(\eta^\vee) = |\{s\in\Z\mid 
      0\leq s<\pair{\eta^\vee}{\La},\
      (\eta^\vee,s)<h\}|.
\]
This is the number of $h'\in \cH_\La$ with coroot $\eta^\vee$
such that $h'<h$. In particular
\begin{equation}\label{E:orthogonal count}
   N_{<h}(\eta^\vee) = 0 \qquad\text{if $\pair{\eta^\vee}{\La} = 0$.}
\end{equation}

\begin{definition}
\label{D: definition of lambda chain}
A \emph{$\La$-chain} is a total order on $\cH_\La$ such that
\begin{enumerate}
\item If $(\alpha^\vee,t_1),(\alpha^\vee,t_2)\in\cH_\La$ 
      with $t_1<t_2$, then
      $(\alpha^\vee,t_1)<(\alpha^\vee,t_2)$.
\item Given $h=(\beta^\vee,t)\in\cH_\La$, 
      $\alpha^\vee\in \Phivplus$ with $\alpha^\vee\ne\beta^\vee$, and $m\in\Z$ such that
      $\gamma^\vee=\alpha^\vee+m\beta^\vee\in\Phivplus$, we have
      \begin{equation}\label{E: chain identity}
      N_{<h}(\gamma^\vee)
      =N_{<h}(\alpha^\vee)+mN_{<h}(\beta^\vee).
      \end{equation}
\end{enumerate}
\end{definition}
Condition (1) implies that 
\begin{equation}\label{E:label and hyperplane count}
  N_{<h}(\beta^\vee)=t\qquad\text{when $h=(\beta^\vee,t)$.}
\end{equation}
For every $h\in\cH_\La$ and every 
$\eta^\vee\in\Phi^{\vee \re+}$, following \cite[\S 4]{LP1} extend the counting function to negative real coroots by
\begin{equation}
\label{E: negative root lambda hyperplane formula}
N_{<h}(-\eta^\vee):=1-N_{<h}(\eta^\vee).
\end{equation}
The extended values are integers that may be negative.

\begin{definition}[Lex order on $\cH_\La$]
Order the affine Dynkin nodes by $I=\{0<1<\cdots<n\}$.
Denote by $\vec{c}: \Phiv\to \Z^{n+1}$ the map
$\alpha^\vee\mapsto(c_0,c_1,\dotsc,c_n)$
where $\alpha^\vee=\sum_{i=0}^n c_i\alpha_i^\vee$.
Let $\lesslex$ denote the 
lexicographic order on the images of the map
$\cH_\La\to \mathbb{Q}^{n+2}$:
\[
(\alpha^\vee,t)
\longmapsto
\frac{1}{\pair{\alpha^\vee}{\La}}\bigl(t,\vec{c}(\alpha^\vee)\bigr).
\]
This map is injective: equal images force $\vec{c}(\alpha^\vee)$ and $\vec{c}(\alpha'^\vee)$ to be
proportional, hence $\alpha^\vee=\alpha'^\vee$ (real coroots are primitive in $Q^\vee$, being $W$-translates of simple coroots), and then $t=t'$.
The first component of this map is called the relative height $\rht(\alpha^\vee,t)=t/\pair{\alpha^\vee}{\La}\in\mathbb{Q}$.
\end{definition}

The lex order on $\cH_\La$ is a $\La$-chain \cite{LP1}; see also \cite[Proposition~4.5]{LenS}.
A direct proof is given in Corollary~\ref{C:lex is Lambda chain}.
We use this $\La$-chain. Write $\chi(\text{True})=1$ and $\chi(\text{False})=0$.

\begin{remark}\label{R:crossing} Fix $\La\in P^+$.
Let $h=(\beta^\vee,t)\in\cH_\La$ and $\gamma^\vee\in\Phivplus\setminus\{\beta^\vee\}$. If
		$\pair{\gamma^\vee}{\La}=0$ then $N_{<h}(\gamma^\vee)=0$. Otherwise let
		$q=t\pair{\gamma^\vee}{\La}/\pair{\beta^\vee}{\La}$. Then
		\[
		N_{<h}(\gamma^\vee)=
		\begin{cases}
			\lceil q\rceil & q\notin\Z,\\[2pt]
			q+\chi\left(\dfrac{\vec{c}(\gamma^\vee)}{\pair{\gamma^\vee}{\La}}\lesslex\dfrac{\vec{c}(\beta^\vee)}{\pair{\beta^\vee}{\La}}\right) & q\in\Z
		\end{cases}
		\]
where lex order is used on $\Q^{n+1}$ when $q\in \Z$. This follows from Lemma~\ref{L:N formula} below by
expanding $\pair{\gamma^\vee}{\sigma(s_h)}=q+\pair{\gamma^\vee}{\La}\bigl(\frac{\vec{c}(\beta^\vee)}{\pair{\beta^\vee}{\La}}-\frac{\vec{c}(\gamma^\vee)}{\pair{\gamma^\vee}{\La}}\bigr)\cdot(\varepsilon_0,\dots,\varepsilon_n)$.
Geometrically, the lex order is the order in which a slightly perturbed copy of the line $\bR\La$ crosses the
$\La$-hyperplanes. Without the perturbation, the crossing order would be by relative height alone, and the
perturbation breaks the ties.
\end{remark}

We make the perturbation precise. Fix real infinitesimals $\varepsilon_0\gg\varepsilon_1\gg\cdots\gg\varepsilon_n>0$.
Formally, we work with expressions $x=x_*+\sum_{i=0}^n x_i\varepsilon_i$ with $x_*,x_i\in\bR$, ordered
lexicographically by $(x_*,x_0,\dots,x_n)$, and we embed $\bR$ by $x_*\mapsto x_*$. If $x_*\notin\Z$ or
$(x_0,\dots,x_n)\neq0$, then $x$ is not an integer and $\lceil x\rceil$ denotes the least integer $N$ with $N>x$.
Let $w_\varepsilon=\sum_{i=0}^n\varepsilon_i\La_i$ and consider the path $\sigma(s)=s\La-w_\varepsilon$. It is a
``backward'' perturbation of the line $\bR\La$ that is largest in the direction of $\La_0$ and decreases with the
index. For $h=(\beta^\vee,t)\in\cH_\La$ we have
\begin{align}\label{E:sh}
\pair{\beta^\vee}{\sigma(s_h)}=t\qquad\text{where $s_h=\frac{t+\pair{\beta^\vee}{w_\varepsilon}}{\pair{\beta^\vee}{\La}}$}
\end{align}
that is, $\sigma$ meets $H_{\beta^\vee,t}$ at the parameter $s_h$. Note that
$0<s_h<1$, since $0\le t\le\pair{\beta^\vee}{\La}-1$ and $\pair{\beta^\vee}{w_\varepsilon}$ is a positive
infinitesimal.

\begin{lemma}\label{L:N formula}
Let $h=(\beta^\vee,t)\in\cH_\La$.
\begin{enumerate}
\item For $h'\in\cH_\La$ we have $h'<_\lex h$ if and only if $s_{h'}<s_h$. That is, the lex order is the order in
which $\sigma$ crosses the $\La$-hyperplanes.
\item $\pair{\gamma^\vee}{\sigma(s_h)}\notin\Z$ for every $\gamma^\vee\in\Phiv\setminus\{\pm\beta^\vee\}$.
\item We have
\begin{equation}\label{E:N formula}
N_{<h}(\gamma^\vee)=\bigl\lceil\pair{\gamma^\vee}{\sigma(s_h)}\bigr\rceil
\qquad\text{for all $\gamma^\vee\in\Phiv$ with $\gamma^\vee\neq-\beta^\vee$.}
\end{equation}
\end{enumerate}
\end{lemma}
\begin{remark}
The formula \eqref{E:N formula} fails for $\gamma^\vee=-\beta^\vee$, where the left side is $1-t$ and the right
side is $-t$.
\end{remark}
\begin{proof}
For (1) let $h'=(\alpha^\vee,t')\in\cH_\La$ with $\vec{c}(\alpha^\vee)=(c_0,\dots,c_n)$. We have
\[
s_{h'}=\frac{t'}{\pair{\alpha^\vee}{\La}}+\sum_{i=0}^n\frac{c_i}{\pair{\alpha^\vee}{\La}}\,\varepsilon_i .
\]
By the definition of the order on such expressions, $s_{h'}<s_h$ holds exactly when the key of $h'$ is lex smaller
than the key of $h$.

For (2) write $\vec{c}(\gamma^\vee)=(a_0,\dots,a_n)$ and $\vec{c}(\beta^\vee)=(b_0,\dots,b_n)$, and let
$\lambda=\pair{\gamma^\vee}{\La}/\pair{\beta^\vee}{\La}$. Then
\[
\pair{\gamma^\vee}{\sigma(s_h)}=s_h\pair{\gamma^\vee}{\La}-\pair{\gamma^\vee}{w_\varepsilon}
=\lambda t+\sum_{i=0}^n(\lambda b_i-a_i)\,\varepsilon_i .
\]
If all $\lambda b_i-a_i$ vanished, then $\vec{c}(\gamma^\vee)=\lambda\,\vec{c}(\beta^\vee)$. This is impossible:
$\vec{c}(\gamma^\vee)\neq0$, and a real coroot proportional to $\beta^\vee$ is $\pm\beta^\vee$. Hence the infinitesimal part is nonzero, and the value is not an integer.

For (3), if $\gamma^\vee=\beta^\vee$ then both sides equal $t$ by \eqref{E:label and hyperplane count}. Let
$\gamma^\vee>0$ with $\gamma^\vee\ne\beta^\vee$, and let $x=\pair{\gamma^\vee}{\sigma(s_h)}$, which is not an
integer by (2). If $\pair{\gamma^\vee}{\La}=0$, then $N_{<h}(\gamma^\vee)=0$ by \eqref{E:orthogonal count}, and
$x=-\pair{\gamma^\vee}{w_\varepsilon}$ is a negative infinitesimal, so $\lceil x\rceil=0$. If
$\pair{\gamma^\vee}{\La}>0$, then by (1), for $0\le s<\pair{\gamma^\vee}{\La}$,
\[
(\gamma^\vee,s)<_\lex h\iff s_{(\gamma^\vee,s)}<s_h\iff s+\pair{\gamma^\vee}{w_\varepsilon}<s_h\pair{\gamma^\vee}{\La}
\iff s<x .
\]
Since $0<s_h<1$, we have $-1<x<\pair{\gamma^\vee}{\La}$. So the number of such integers $s$ is
$\lceil x\rceil$. Finally, let $\gamma^\vee<0$ with $\gamma^\vee\neq-\beta^\vee$, and let $\eta^\vee=-\gamma^\vee$.
By \eqref{E: negative root lambda hyperplane formula} and the positive case,
$N_{<h}(\gamma^\vee)=1-\lceil\pair{\eta^\vee}{\sigma(s_h)}\rceil=\lceil\pair{\gamma^\vee}{\sigma(s_h)}\rceil$,
because $1-\lceil y\rceil=\lceil -y\rceil$ for non-integers $y$.
\end{proof}

\begin{corollary}\label{C:lex is Lambda chain}
The lex order on $\cH_\La$ is a $\La$-chain.
\end{corollary}

\begin{proof}
Condition (1) of Definition~\ref{D: definition of lambda chain} holds because relative height increases with $t$.
For (2), let $h=(\beta^\vee,t)$ and $\gamma^\vee=\alpha^\vee+m\beta^\vee\in\Phivplus$ with
$\alpha^\vee\in\Phivplus\setminus\{\beta^\vee\}$. Neither $\alpha^\vee$ nor $\gamma^\vee$ is $-\beta^\vee$, and
$\pair{\beta^\vee}{\sigma(s_h)}=t$. So Lemma~\ref{L:N formula}(3) gives
$N_{<h}(\gamma^\vee)=\lceil\pair{\alpha^\vee}{\sigma(s_h)}+mt\rceil=N_{<h}(\alpha^\vee)+mt=N_{<h}(\alpha^\vee)+mN_{<h}(\beta^\vee)$.
\end{proof}

\begin{lemma} \label{L: number of lambda chain reflection formula}
Let $h=(\beta^\vee,t)\in\cH_\La$. 
Then the following hold.
\begin{enumerate}
\item For every 
$\gamma^\vee\in\Phiv$ with $\gamma^\vee\ne\pm\beta^\vee$,
\begin{equation}\label{E:reflection formula}
N_{<h}(s_{\beta^\vee}\gamma^\vee)
=N_{<h}(\gamma^\vee)
-\pair{\gamma^\vee}{\beta} N_{<h}(\beta^\vee).
\end{equation}
\item If $\gamma^\vee,\eta^\vee\in\Phivplus\setminus\{\beta^\vee\}$ satisfy
$\gamma^\vee+\eta^\vee=m\beta^\vee$ for an integer $m\ge1$,
then
\begin{equation}\label{E:mixed coroot count}
N_{<h}(\gamma^\vee)+N_{<h}(\eta^\vee)
=1+mN_{<h}(\beta^\vee).
\end{equation}
\end{enumerate}
\end{lemma}
\begin{proof} 
For (1) we have
\begin{align*} 
\pair{s_{\beta^\vee}(\gamma^\vee)}{\sigma(s_h)} = 
\pair{\gamma^\vee}{\sigma(s_h)} - \pair{\gamma^\vee}{\beta} t
\end{align*}
using \eqref{E:sh}. Neither $\gamma^\vee$ nor $s_{\beta^\vee}\gamma^\vee$ equals $-\beta^\vee$
(the latter because $\gamma^\vee\ne\beta^\vee$). Applying \eqref{E:N formula} to both, and using that
$\pair{\gamma^\vee}{\beta} t\in \Z$ and \eqref{E:label and hyperplane count}, we obtain \eqref{E:reflection formula}.

For (2), let $x=\pair{\gamma^\vee}{\sigma(s_h)}$. Since $\gamma^\vee\notin\{\pm\beta^\vee\}$ we have $x\notin\Z$,
and $\pair{\eta^\vee}{\sigma(s_h)}=mt-x$ because $\eta^\vee=m\beta^\vee-\gamma^\vee$ and
$\pair{\beta^\vee}{\sigma(s_h)}=t$ by \eqref{E:sh}. Since also
$\eta^\vee\notin\{\pm\beta^\vee\}$, \eqref{E:N formula} gives
\[
N_{<h}(\gamma^\vee)+N_{<h}(\eta^\vee)=\lceil x\rceil+\lceil mt-x\rceil=mt+\lceil x\rceil+\lceil -x\rceil=1+mN_{<h}(\beta^\vee).
\]
\end{proof}

\subsection{\texorpdfstring{$\La$}{Lambda}-paths: admissible labelings of Bruhat chains}

\begin{definition}[\cite{LP} \cite{LP1} \cite{LenS}]\label{D:Lambda path} Fix $\La\in P^+$.
A \emph{$\La$-path} is a pair $(\xdot,\hdot)$ where $\xdot$ is a saturated Bruhat chain $\xdot=(x_0\lessdot\dotsm\lessdot x_L)$ and $\hdot=(h_1,\dotsc,h_L)$ 
is a lex-decreasing sequence $h_1>\dotsm>h_L$ of $\La$-hyperplanes of the form $h_p=(\beta_p^\vee,t_p)\in\cH_\La$ where $(\beta_1^\vee,\dotsc,\beta_L^\vee)$ is the sequence of right reflection coroots of the covers in $\xdot$. Since $\xdot$ determines the $\beta_p^\vee$, $(\xdot,\hdot)$ consists of a saturated Bruhat chain whose covers are labeled by integers $\tdot = (t_1,\dotsc,t_L)$ such that the pairs $h_p=(\beta_p^\vee,t_p)\in\cH_\La$ form a lex-decreasing sequence of $\La$-hyperplanes. So it is the same to prescribe the pair $(\xdot,\tdot)$.
We call $\tdot$ an admissible labeling of $\xdot$.

Let $\cP(z,v)$ be the set of $\La$-paths from $z$ to $v$, that is, those
whose saturated Bruhat chain goes from $z$ to $v$. Let $c_z^v = |\cP(z,v)|$.
\end{definition}

\begin{remark} \label{R:trivial Lambda path facts}
We have $\cP(z,v)=\emptyset$ unless $z\le v$.
$\cP(z,z)$ is a singleton consisting of the empty $\La$-path from $z$ to $z$.
\end{remark}

\begin{lemma}[Counting labels on an inserted vertical edge]
\label{L:hyperplane-insertion-count}
Let $\ud=(u_0\lessdot\cdots\lessdot u_L)$ be a saturated Bruhat chain with right reflection coroots
$\beta_1^\vee,\dotsc,\beta_L^\vee$. Fix $j\in I$ and suppose $j\in A_L(u_p)$ for $0\le p\le L$. Let
$\bu_p=s_ju_p$ for $0\le p\le L$ and $\gamma^\vee=u_0^{-1}\alpha_j^\vee$. Then $\gamma^\vee>0$, $\ud$ is $j$-absent, and
$u_0\lessdot\bu_0\lessdot\bu_1\lessdot\dotsm\lessdot\bu_L$ is a saturated Bruhat chain with right
reflection coroots $\gamma^\vee,\beta_1^\vee,\dotsc,\beta_L^\vee$.
\[
\begin{tikzcd}
\bu_0\arrow[r,"\cdot s_{\beta_1^\vee}"]&\bu_1\arrow[r] & \dotsm \arrow[r,"\cdot s_{\beta_L^\vee}"] & \bu_L \\
u_0\arrow[r,swap,"\cdot s_{\beta_1^\vee}"] \arrow[u,"s_j\cdot","\cdot s_{\gamma^\vee}"'] & u_1\arrow[r] \arrow[u,"s_j\cdot"]&\dotsm\arrow[r,swap,"\cdot s_{\beta_L^\vee}"] & u_L\arrow[u,"s_j\cdot"]
\end{tikzcd}
\]
Let $\xdot$ be a saturated chain ending at $u_0$ and $y_\bullet$ a saturated chain starting at $\bu_L$, and let $c_\bullet$ be
the saturated chain that follows $\xdot$, then $u_0\lessdot\bu_0\lessdot\dotsm\lessdot\bu_L$, then $y_\bullet$.
Fix labels on all covers of $c_\bullet$ except the vertical cover $u_0\lessdot\bu_0$, write
$h_p=(\beta_p^\vee,t_p)$ for the label of $\bu_{p-1}\lessdot\bu_p$ ($1\le p\le L$), and let $h_0$ and $h_{L+1}$
be the labels of the last cover of $\xdot$ and the first cover of $y_\bullet$, with $h_0=+\infty$ if $\xdot$ has no covers
and $h_{L+1}=-\infty$ if $y_\bullet$ has no covers. Here $N_{<+\infty}(\xi^\vee)=\pair{\xi^\vee}{\La}$ and
$N_{<-\infty}(\xi^\vee)=0$ for $\xi^\vee\in\Phivplus$. Suppose the fixed labels are lex-decreasing along $c_\bullet$.
Then labeling $u_0\lessdot\bu_0$ by $s$ gives an admissible labeling of $c_\bullet$ if and only if $s\in\cV$, where
\begin{equation}\label{E:admissible-insertion-heights}
\cV = \{B,B+1,\dotsc,A-1\},\qquad A=N_{<h_0}(\gamma^\vee),\quad B=N_{<h_1}(\gamma^\vee).
\end{equation}
Consequently
\begin{align}
|\cV|
&=A-B,
\label{E:insertion-gap-count}\\
\sum_{s\in\mathcal V}2s
&=|\mathcal V|(A+B-1)
=|\mathcal V|\bigl(2A-|\mathcal V|-1\bigr).
\label{E:insertion-height-sum}
\end{align}
\end{lemma}
\begin{proof}
Since $u_0<s_ju_0$ we have $\gamma^\vee=u_0^{-1}\alpha_j^\vee>0$ \cite[Lemma~3.11]{Kac}, and
$s_ju_0=u_0s_{\gamma^\vee}$. If $u_{p+1}=s_ju_p$ for some $p$, then $j\in D_L(u_{p+1})$, contrary to
hypothesis; so $\ud$ is $j$-absent. Lemma~\ref{L:absent chain ladder}(1) with $x=u_0$ and $y=u_L$ shows that
$\bu_0\lessdot\dotsm\lessdot\bu_L$ is a saturated chain with right reflection coroots
$\beta_1^\vee,\dotsc,\beta_L^\vee$. This proves the assertions before the diagram.

Since the fixed labels are lex-decreasing, labeling the vertical cover by $s$ is admissible if and only if
$(\gamma^\vee,s)\in\cH_\La$ and $h_0>_\lex(\gamma^\vee,s)>_\lex h_1$. Consecutive covers in a saturated chain have
distinct right reflections, and the covers labeled $h_0$ and $h_1$ are adjacent to $u_0\lessdot\bu_0$, so neither
has coroot $\gamma^\vee$. By Definition~\ref{D: definition of lambda chain}(1), for every $h$ the $\La$-hyperplanes
with coroot $\gamma^\vee$ below $h$ are exactly those of heights $0,\dotsc,N_{<h}(\gamma^\vee)-1$. Since $h_1$ does
not have coroot $\gamma^\vee$, $(\gamma^\vee,s)>_\lex h_1$ if and only if $s\ge B$, and
$(\gamma^\vee,s)<_\lex h_0$ if and only if $s<A$. This proves \eqref{E:admissible-insertion-heights} and
\eqref{E:insertion-gap-count}; note that $B\le A$ since $h_1<_\lex h_0$. Finally,
\[
\sum_{s\in\cV}2s
=\sum_{s=B}^{A-1}2s=(A-B)(A+B-1)=|\mathcal V|(A+B-1)=|\mathcal V|\bigl(2A-|\mathcal V|-1\bigr).
\]
\end{proof}

\begin{lemma}[Insertion counts along a $j$-ladder]
\label{L:ladder-insertion-count}
Let
\[
u_0\lessdot\cdots\lessdot u_L,
\qquad
\bar u_0\lessdot\cdots\lessdot\bar u_L
\]
be the lower and upper rows of a $j$-ladder, where
$\bar u_p=s_ju_p$ and $u_p\lessdot\bar u_p$.
Let $\beta_i^\vee$ be the common positive coroot
labeling the two horizontal covers at position $i$,
and fix their hyperplane label
$h_i=(\beta_i^\vee,t_i)$.
Fix the chain and labels outside the ladder.
Let $h_0$ and $h_{L+1}$ be the labels immediately
before and after the ladder, with
\[
h_0>_\lex h_1>_\lex \cdots>_\lex h_L>_\lex h_{L+1}.
\]
At a missing boundary, use $h_0=+\infty$ or
$h_{L+1}=-\infty$, with the conventions of
Lemma~\ref{L:hyperplane-insertion-count}.

For $0\leq p\leq L$, let $\gamma_p^\vee=u_p^{-1}\alpha_j^\vee>0$.
The route with vertical edge at position $p$ is
\[u_0\lessdot\cdots\lessdot u_p
\lessdot\bar u_p\lessdot\cdots\lessdot\bar u_L.\]
Let $\mathcal V_p$ be the set of admissible heights
of its vertical hyperplane:
\[
\mathcal V_p
=
\left\{
s\in\Z_{\geq0}:
\begin{array}{l}
(\gamma_p^\vee,s)\text{ is a }\La\text{-hyperplane},\\
h_p>_\lex (\gamma_p^\vee,s)>_\lex h_{p+1}
\end{array}
\right\}.
\]
Then
\begin{equation}\label{E:ladder-insertion-count}
\sum_{p=0}^L|\mathcal V_p|
=
N_{<h_0}(\gamma_0^\vee)
-
N_{<h_{L+1}}(\gamma_L^\vee)
-
\sum_{i=1}^L
\pair{\gamma_{i-1}^\vee}{\beta_i}t_i.
\end{equation}
\end{lemma}

\begin{proof}
By Lemma~\ref{L:hyperplane-insertion-count} applied to $u_p\lessdot\cdots\lessdot u_L$, with $\xdot$ the chain up to $u_p$ and $y_\bullet$ the chain from $\bu_L$,
$
|\mathcal V_p|
=
N_{<h_p}(\gamma_p^\vee)
-
N_{<h_{p+1}}(\gamma_p^\vee).$
Since $u_i=u_{i-1}s_{\beta_i}$, we have
$\gamma_i^\vee=s_{\beta_i}\gamma_{i-1}^\vee.$
The horizontal covers are nonvertical, so
$\gamma_{i-1}^\vee\ne\pm\beta_i^\vee$.
Lemma \ref{L: number of lambda chain reflection formula} therefore gives
\[
N_{<h_i}(\gamma_i^\vee)
-
N_{<h_i}(\gamma_{i-1}^\vee)
=
-\pair{\gamma_{i-1}^\vee}{\beta_i}t_i.
\]
Summing the insertion counts over all positions yields
\begin{align*}
\sum_{p=0}^L|\mathcal V_p|
&=
N_{<h_0}(\gamma_0^\vee)
-
N_{<h_{L+1}}(\gamma_L^\vee)+
\sum_{i=1}^L
\left(
N_{<h_i}(\gamma_i^\vee)
-
N_{<h_i}(\gamma_{i-1}^\vee)
\right),
\end{align*}
which proves \eqref{E:ladder-insertion-count}.
\end{proof}

\section{Duality of Kac-Moody dual filtered graphs}
\label{S:dual}

\subsection{Kac-Moody filtered graph \texorpdfstring{$\Gamma_1(\La)$}{Gamma\_1(Lambda)}}
\label{SS:Gamma1}

\begin{definition} \label{D:KM up}
For the dominant integral weight $\La$,
the affine Kac-Moody filtered graph $\Gamma_1(\La)$ has vertex set the affine Weyl group $W$,
graded by the Coxeter length function $w\mapsto \ell(w)$. $\Gamma_1(\La)$ has an edge $(z,v)$ if
$z < v$ with multiplicity $m_{\Gamma_1(\La)}(z,v) = c_z^v$; for the definition of the nonnegative integer $c_z^v$ see Definition \ref{D:Lambda path}. $\Gamma_1(\La)$ is a strict filtered graph.
\end{definition}

\begin{example} \label{X:cover}
If $z\lessdot v$ with right reflection coroot $\beta^\vee\in\Phivplus$,
then $\Ch(z,v)= \{\xdot\}$ consists of the single chain $\xdot = (z\lessdot v)$. 
The admissible labels of this cover are $s$ for $0\le s < \pair{\beta^\vee}{\La}$.
Thus $c_z^v = \pair{\beta^\vee}{\La}$. 
In particular, if $z\lessdot s_j z$ then $c_z^{s_jz} = \pair{z^{-1}(\alpha_j^\vee)}{\La}$
and if $s_jz\lessdot z$ then $c_{s_jz}^z=\pair{(s_jz)^{-1}(\alpha_j^\vee)}{\La}=-\pair{z^{-1}(\alpha_j^\vee)}{\La}$.
\end{example}

\subsection{Kac-Moody filtered graph \texorpdfstring{$\Gamma_2$}{Gamma\_2}}

\begin{definition} \label{D:KM down}
The affine Kac-Moody filtered graph
$\Gamma_2$ is defined as follows.
It has vertex set $W$ and grading function given by the Coxeter length function. 
For every pair $(v,w)\in W^2$ such that $v=s_jw<w$ for some $j\in I$,
there is an edge $(v,w)\in E(\Gamma_2)$ with multiplicity $m_{\Gamma_2}(v,w)=k_j$ (see \S \ref{SS:root system}). For every $w\in W$ there is a loop $(w,w)\in E(\Gamma_2)$ with multiplicity $m_{\Gamma_2}(w,w)=\DL{w}$ where
\begin{equation}\label{E:d}
\DL{w}=\sum_{j\in D_L(w)}k_j.
\end{equation}
\end{definition}

\begin{remark} \label{R:KM down}
$D_{\Gamma_2}(e) = 0$ for the identity element $e\in W$.
\end{remark}

\subsection{Duality}
Our main theorem is:
\begin{theorem}\label{thm:main} 
$\Gamma_\La=(\Gamma_1(\La),\Gamma_2)$ is a dual filtered graph with differential coefficient $r=\pair{\Kcen}{\La}$.
\end{theorem}
Let $U=U_{\Gamma_1(\La)}$, $\hU=\id + U$, and $D=D_{\Gamma_2}$.
Equation \eqref{E: dual filtered graph properties} holds if and only if 
\begin{align}\label{E:hU dual filtered graph condition}
   D\hU-\hU D &= r\hU.
\end{align}
Let $w^*:\bZW\to \Z$ be the functional that picks out the coefficient of $w$.
Write $\langle w^*|f\rangle$ for the coefficient of $w$ in $f\in\bZW$.
If $F$ is an operator on $\bZW$, write $\braket{w^*}{F}{z}=\langle w^* | F(z)\rangle$.
Equation \eqref{E:hU dual filtered graph condition} is equivalent to
\begin{equation}\label{E:KM duality}
\braket{v^*}{D\hU-\hU D-r\hU}{z}
=
0
\qquad\text{for all $z,v\in W$.}
\end{equation}
Using the definitions and Remark \ref{R:trivial Lambda path facts} for the summand $w=z$ in $\hU$ we have 
\[
D(w)=\DL{w}w+\sum_{j\in D_L(w)}k_js_jw,
\qquad
\hU(z)=\sum_{\substack{w \in W\\ w\ge z}} c_z^w\,w.
\]

All operator identities are understood coefficientwise on $\bZW$. 

\begin{lemma}[Entrywise form]\label{lem:entry}
Theorem~\ref{thm:main} holds if and only if, for all
$z,v\in W$,
\begin{equation}\label{eq:star}
(r+\DL{z}-\DL{v})c_z^v
=
\sum_{j\in A_L(v)}k_jc_z^{s_jv}
-\sum_{j\in D_L(z)}k_jc_{s_jz}^v.
\end{equation}
\end{lemma}
\begin{proof} The duality statement of Theorem \ref{thm:main} holds
if and only if \eqref{E:KM duality} holds.
Since $c_z^v\neq0$ implies $z\le v$ and Bruhat intervals $[e,v]$ are finite,
for each $v$ only finitely many $z$ have $m_{\Gamma_1(\La)}(z,v)\ne0$, so $\Gamma_1(\La)$ is $U$-defined.
Since $m_{\Gamma_2}(v,w)\ne0$ implies $w=v$ or $w=s_jv$ for some $j$, $\Gamma_2$ is $D$-defined. We have
\begin{align*}
    \braket{v^*}{D}{w} &= d_w \delta_{vw} + \sum_{j\in D_L(w)} k_j \delta_{v,s_jw}  \\
    &= d_v \delta_{vw} + \sum_{j\in A_L(v)} k_j \delta_{w,s_jv}  \\
    &= \langle d_v v^* + \sum_{j\in A_L(v)} k_j (s_jv)^* | w \rangle.
\end{align*}
Therefore the right action of $D$ on the coefficient functional $v^*$ is
\[
v^*D
=
\DL{v}v^*
+\sum_{j\in A_L(v)}k_j(s_jv)^*.
\]
We have
\begin{align*}
\braket{v^*}{D\hU}{z}
&=
\pair{
\DL{v}v^*+\sum_{j\in A_L(v)}k_j(s_jv)^*
}{
\sum_{w\geq z}c_z^w\,w
}
=
\DL{v}c_z^v
+\sum_{j\in A_L(v)}
 k_jc_z^{s_jv},\\
\braket{v^*}{\hU D}{z}
&=
\pair{
v^*
}{
\hU\left(
\DL{z}z+\sum_{j\in D_L(z)}k_js_jz
\right)
}
=
\DL{z}c_z^v
+\sum_{j\in D_L(z)}
 k_jc_{s_jz}^v,
\end{align*}
and $\braket{v^*}{r\hU}{z}= r\, c_z^v$.
Combining these equations we get
\begin{align*}
  \braket{v^*}{D\hU-\hU D-r\hU}{z} &= \sum_{j\in A_L(v)} k_j c_z^{s_j v} - \sum_{j\in D_L(z)} k_j c_{s_jz}^v -(r+d_z-d_v) c_z^v,
\end{align*}
so \eqref{E:KM duality} holds if and only if \eqref{eq:star} holds.
\end{proof}

For the geometric definitions and notation see Appendices \ref{S:app up} and \ref{S:app down}.

\begin{prop}[Geometric operators]\label{R:sign twist}
Let $\sigma$ be the involution of $\bZW$ with $\sigma(w)=(-1)^{\ell(w)}w$, and let $U^{\mathrm{geo}}=-\sigma U\sigma$ and
$D^{\mathrm{geo}}=-\sigma D\sigma$, where $U=U_{\Gamma_1(\La)}$ and $D=D_{\Gamma_2}$. Then
\begin{equation}\label{E:geo ops}
U^{\mathrm{geo}}(z)=\sum_{v>z}(-1)^{\ell(v)-\ell(z)+1}c_z^v\,v,
\qquad
D^{\mathrm{geo}}(w)=-\DL{w}\,w+\sum_{j\in D_L(w)}k_j\,s_jw,
\end{equation}
and these are the following geometric operators:
\begin{enumerate}
\item Identifying $\bZW$ with $K^*(\tFl)=\prod_{w\in W}\Z\,\cO^w$ by $w\mapsto\cO^w$, $U^{\mathrm{geo}}$ is
multiplication by $1-[L^{-\La}]$.
\item Identifying $\widehat{\Z[W^-]}$ with $K^*(\tGr)=\prod_{w\in W^-}\Z\,\cO^w_{\tGr}$, the restriction of $D^{\mathrm{geo}}$
is the map $m_0^*$ dual to multiplication by $\xi_{s_0}$ on $K_*(\Gr)$, where $\xi_{s_0}$ is the class of the ideal sheaf of the boundary of the degree 2 Schubert variety in $\Gr$.
\end{enumerate}
Moreover $D^{\mathrm{geo}}U^{\mathrm{geo}}-U^{\mathrm{geo}}D^{\mathrm{geo}}=r(\id-U^{\mathrm{geo}})$ is equivalent to
Theorem~\ref{thm:main}.
\end{prop}
\begin{proof}
Since $\braket{v^*}{\sigma F\sigma}{z}=(-1)^{\ell(v)-\ell(z)}\braket{v^*}{F}{z}$ for any operator $F$, the
entries of $U^{\mathrm{geo}}$ are given by $-(-1)^{\ell(v)-\ell(z)}c_z^v$ for $z<v$, and the entries of $D^{\mathrm{geo}}$ are 
$-(-1)^{-1}k_j=k_j$ at $(s_jw,w)$ for $j\in D_L(w)$ and $-\DL{w}$ at $(w,w)$. This is \eqref{E:geo ops}. Part (1)
is the formula for $(\id-L^{-\La})\cO^z$ in Appendix~\ref{S:app up}, which follows from the $K$-Chevalley rule
\eqref{E: line bundle class multiplication}. Part (2): by Proposition~\ref{P:K homology Pieri} and the duality of the bases $\{\ev(k_w)\}$ and $\{\cO^w\}$, the map dual to multiplication by $\ev(k_{s_0})$ on $\bL_0$ is $\cO^w\mapsto-\DL{w}\cO^w+\sum_{i\in D_L(w)}k_i\cO^{s_iw}$, which is $D^{\mathrm{geo}}$ restricted to $W^-$. Finally $\bL_0\cong K_*(\Gr)$ with $\ev(k_w)\mapsto\xi_w$, by \cite[Theorems~6.4 and~6.8]{LSS} in untwisted type and with the product of Remark~\ref{R:twisted geometry} in twisted type, which gives the geometric statement.

Finally, $[D^{\mathrm{geo}},U^{\mathrm{geo}}]=[-\sigma D\sigma,-\sigma U\sigma]=\sigma[D,U]\sigma$ and $\sigma\,r(\id+U)\,\sigma=r(\id-U^{\mathrm{geo}})$, so conjugating \eqref{E: dual filtered graph properties} by $\sigma$ gives the last claim.
\end{proof}
\begin{remark}
The geometric operators have entries that alternate in sign with codimension, since $K$-theoretic Schubert structure constants do \cite{Ku}. The twist by $\sigma$ removes these signs, so that $\Gamma_\La$ has nonnegative multiplicities, as
required in a dual filtered graph. The proof of Theorem~\ref{thm:main} is an identity among the nonnegative integers $c_z^v$, $k_j$ and $\DL{w}$.
\end{remark}

\begin{remark} \label{rem:diag} As a sanity check, let us verify the case $v=z$ of Lemma \ref{lem:entry}.
Since $c_z^z=1$ by Remark \ref{R:trivial Lambda path facts}, equation \eqref{eq:star} becomes
\begin{equation}
\label{E:diagonal entry}
r
=
\sum_{j\in A_L(z)}k_jc_z^{s_jz}
-\sum_{j\in D_L(z)}k_jc_{s_jz}^z.
\end{equation}
By Example \ref{X:cover}, for $j\in A_L(z)$ we have
$c_z^{s_jz}=\pair{z^{-1}\alpha_j^\vee}{\La} $
and for $j\in D_L(z)$ we have
$c_{s_jz}^z = -\pair{z^{-1}\alpha_j^\vee}{\La}$.
Using \eqref{E:W invariance of Kcen}  the right-hand side of \eqref{E:diagonal entry} is therefore
\[
\sum_{j\in I}k_j
\pair{z^{-1}\alpha_j^\vee}{\La}
=
\pair{z^{-1}\Kcen}{\La}
=
\pair{\Kcen}{\La}
=r.
\]

\end{remark}

\begin{remark} $\Gamma_2$ is the M\"obius deformation \cite{PP} of the Kac-Moody graded graph $\Gamma_w(\Kcen)$
of \cite{LS-dgg}. 
\end{remark}

\subsection{Vertical edges and endpoint counts}
The following definitions will be used to rewrite the right hand side of 
\eqref{eq:star}.

\begin{definition}[Vertical edges and $j$-presence]\label{def:vert}
Fix $j\in I$. A $\La$-path has the same
$j$-presence or $j$-absence as its underlying chain.  Let $\cP_j(z,v)$ (resp. $\cP_j^{\mathrm{abs}}(z,v)$) be the set of $j$-present (resp. $j$-absent) paths in $\cP(z,v)$. Thus
\[
\mathcal P(z,v)
=
\mathcal P_j(z,v)
\sqcup
\mathcal P_j^{\mathrm{abs}}(z,v).
\] 
\end{definition}

\begin{definition}[Endpoint counts]\label{def:Pup}

Fix $j\in I$. For $z,v\in W$, define the $j$-present (denoted $P_j$) and total (denoted $T_j$) endpoint counts by
\begin{align*}
P_j^\uparrow(z,v)
&= \chi(j\in A_L(v)) \,|\cP_j(z,s_jv)| \\
P_j^\downarrow(z,v)
&= \chi(j\in D_L(z)) \,|\cP_j(s_jz,v)| \\
T_j^\uparrow(z,v)
&=
\chi(j\in A_L(v))\, c_z^{s_jv} \\
T_j^\downarrow(z,v)
&= \chi(j\in D_L(z))\, c_{s_jz}^{v} 
\end{align*}
\end{definition}

When $z,v$ are fixed, we omit $(z,v)$ from the notation in these four counts.

\subsection{Cancellation of absent paths}
We now do some cancellation on the right hand side of \eqref{eq:star}.

\begin{lemma}[Cancellation of absent paths]
\label{lem:absent}\label{L:j absent}
The $j$-absent contributions to $T_j^\uparrow(z,v)$ and
$T_j^\downarrow(z,v)$ are equal. Consequently,
\[
T_j^\uparrow(z,v)-T_j^\downarrow(z,v)
=P_j^\uparrow(z,v)-P_j^\downarrow(z,v).
\]
\end{lemma}
\begin{proof} 
By definition,
\begin{align*}
	\chi(j\in A_L(v))\,|\cP_j^\abs(z,s_jv)| &= T_j^\uparrow(z,v) - P_j^\uparrow(z,v), \\
	\chi(j\in D_L(z))\,|\cP_j^\abs(s_jz,v)| &= T_j^\downarrow(z,v) - P_j^\downarrow(z,v).
\end{align*}
We show that the left-hand sides agree. Apply Lemma~\ref{L:absent chain ladder} with $x=s_jz$ and $y=v$,
so that $\bx=z$ and $\bay=s_jv$. Note that $j\in A_L(x)$ if and only if $j\in D_L(z)$, and
$j\in D_L(\bay)$ if and only if $j\in A_L(v)$.
If $j\in D_L(z)$ and $\Ch_j^\abs(s_jz,v)\ne\emptyset$, part (1) gives $j\in A_L(v)$, and part (3) gives a
bijection $\Ch_j^\abs(s_jz,v)\cong\Ch_j^\abs(z,s_jv)$ preserving the sequence of right reflection coroots.
Since admissibility of a labeling depends only on that sequence, it induces a bijection
$\cP_j^\abs(s_jz,v)\cong\cP_j^\abs(z,s_jv)$, and both left-hand sides equal $|\cP_j^\abs(z,s_jv)|$.
Symmetrically, if $j\in A_L(v)$ and $\Ch_j^\abs(z,s_jv)\neq\emptyset$, part (2) gives $j\in D_L(z)$ and we are in
the previous case. In every remaining case both left-hand sides are $0$.

\end{proof}


\subsection{Weights and the central element}\label{sec:weights}

For any labeled saturated chain $(\xdot,\hdot)$ of length $L$,
with $h_p=(\beta_p^\vee,t_p)$ for $1\le p\le L$, define its weight $\wt(\xdot,\hdot)\in P$ by
\begin{align}\label{E:wt}
\wt(\xdot,\hdot) = x_0 (\La) + \sum_{p=1}^L t_p x_p(\beta_p).
\end{align}
This appears in \cite[(4.12)]{LenS}. Define the $j$-weight $\wt_j(\xdot,\hdot)\in\Z$ by
\begin{align}\label{E:wtj}
\wt_j(\xdot,\hdot) = \pair{\alpha_j^\vee}{\wt(\xdot,\hdot)} 
= \pair{x_0^{-1}\alpha_j^\vee}{\La}
+\sum_{p=1}^L
 \pair{x_p^{-1}\alpha_j^\vee}{\beta_p}\,t_p
 \end{align}
 using the $W$-invariance of $\pair{\cdot}{\cdot}$.
 If $(\xdot,\hdot)$ is a $\La$-path then by \eqref{E:label and hyperplane count} we have
 \begin{align}\label{E:wtj path}
\wt_j(\xdot,\hdot)
&= \pair{x_0^{-1}\alpha_j^\vee}{\La}
+\sum_{p=1}^L
 \pair{x_p^{-1}\alpha_j^\vee}{\beta_p}\,N_{<h_p}(\beta_p^\vee).
 \end{align}
 
Let $\Wt_j(z,v)$ be the total $j$-weight over all $\La$-paths from $z$ to $v$:
\[
\Wt_j(z,v)
=
\sum_{(\xdot,h_\bullet)\in\mathcal P(z,v)}
\wt_j(\xdot,h_\bullet).
\]

\begin{lemma}\label{lem:Kcen}
For every $\La$-path $(\xdot,h_\bullet)$,
\[
\sum_{j\in I}k_j\wt_j(\xdot,h_\bullet)=r.
\]
Consequently
\[
\sum_{j\in I}k_j\Wt_j(z,v)=r\,c_z^v.
\]
\end{lemma}
\begin{proof} By definition $\wt(\xdot,\hdot)-x_0(\La)\in Q$.
By \eqref{E:Kcen property} and \eqref{E:W preserves level}, 
$\level(\wt(\xdot,\hdot))=\level(x_0(\La))=\level(\La)=r$.
\begin{align*}
r = \pair{\Kcen}{\wt(\xdot,\hdot)} = 
\pair{\sum_{j\in I} k_j \alpha_j^\vee}{\wt(\xdot,\hdot)} =
\sum_{j\in I} k_j \wt_j(\xdot,\hdot).
\end{align*}
The second equality is obtained by summing the first equality over $(\xdot,\hdot)\in\cP(z,v)$.
\end{proof}

\subsection{The master identity}\label{sec:master}
Our main theorem can be distilled into a master identity.
Using the notation $\chi$ of \S\ref{S:Lambda chains}, let
\begin{align}
\label{E:epsilon}
\epsilon_j(z,v) &= \chi(j \in D_L(z)) - \chi(j\in D_L(v)).
\end{align}

\begin{theorem}[Master identity]\label{thm:master}
For every $z,v\in W$ and every $j\in I$
\begin{equation}\label{eq:starstar}
P_j^\uparrow(z,v)-P_j^\downarrow(z,v)
=\Wt_j(z,v) +\epsilon_j(z,v) c_z^v.
\end{equation}

\end{theorem}

We first show that Theorem \ref{thm:master} implies Theorem \ref{thm:main}.
\begin{proof}[Proof of Theorem~\ref{thm:main} given \eqref{eq:starstar}]
Fix $z,v\in W$. Multiply \eqref{eq:starstar} by $k_j$
and sum over $j\in I$:
\[
\sum_{j\in I}k_j(P_j^\uparrow(z,v)-P_j^\downarrow(z,v))
=\sum_{j\in I}k_j\Wt_j(z,v)
 +c_z^v\sum_{j\in I}k_j\epsilon_j(z,v).
\]
The definition of $\epsilon_j$ and \eqref{E:d} give
\begin{align*}
\sum_{j\in I}k_j\epsilon_j(z,v)
=\sum_{j\in D_L(z)}k_j-\sum_{j\in D_L(v)}k_j=\DL{z}-\DL{v}.
\end{align*}
Consequently, by Lemma~\ref{lem:Kcen} we obtain
\[
\sum_{j\in I}k_j(P_j^\uparrow(z,v)-P_j^\downarrow(z,v))
=(r+\DL{z}-\DL{v})c_z^v.
\]

On the other hand, Lemma~\ref{lem:absent} and the definitions
of the total endpoint counts imply
\begin{align*}
\sum_{j\in I}k_j(P_j^\uparrow(z,v)-P_j^\downarrow(z,v))
&=\sum_{j\in I}k_j(T_j^\uparrow(z,v)-T_j^\downarrow(z,v))\\
&=\sum_{j\in A_L(v)}k_jc_z^{s_jv}
  -\sum_{j\in D_L(z)}k_jc_{s_jz}^v.
\end{align*}
Combining these equalities yields
\[
\sum_{j\in A_L(v)}k_jc_z^{s_jv}
-\sum_{j\in D_L(z)}k_jc_{s_jz}^v
=(r+\DL{z}-\DL{v})c_z^v.
\]
Applying Lemma \ref{lem:entry}, Theorem \ref{thm:main} follows.
\end{proof}

\section{Proof of the Master Identity}
\label{S:proof master}

\subsection{Mapping \texorpdfstring{$\cP_j(z,s_jv)$}{P\_j(z,s\_jv)} and \texorpdfstring{$\cP_j(s_jz,v)$}{P\_j(s\_jz,v)} into \texorpdfstring{$\cP(z,v)$}{P(z,v)}}
We map paths involved in the left hand side of the master identity \eqref{eq:starstar} 
to paths involved in the right hand side.

In the case that $j\in D_L(z)$ we define a map $\Phi_j:\cP_j(s_jz,v)\to \cP(z,v)$ as follows.
Let $(\ydot,\gdot)\in \cP_j(s_jz,v)$ with $\ydot=(s_jz=y_0\lessdot\dotsm\lessdot y_L=v)$.
Let $p$ be such that $y_p\lessdot y_{p+1}=s_jy_p$ is the first $j$-vertical edge in $\ydot$.
Applying Lemma \ref{L:absent chain ladder} (1) to the $j$-absent chain $y_0\lessdot y_1\lessdot\dotsm \lessdot y_p$ and letting $\bar{y}_m = s_j y_m$ for $0\le m\le p$ we get the following diagram of covers:
\[
\begin{tikzcd}
z=\bar{y}_0 \arrow[r,"\cdot s_{\beta_1^\vee}"] &\bar{y}_1 \arrow[r,"\cdot s_{\beta_2^\vee}"]&\dotsm \arrow[r,"\cdot s_{\beta_{p-1}^\vee}"] & \bar{y}_{p-1} \arrow[r,"\cdot s_{\beta_p^\vee}"] & \bar{y}_p=y_{p+1} \arrow[r,"\cdot s_{\beta_{p+2}^\vee}"] & \dotsm \arrow[r,"\cdot s_{\beta_L^\vee}"] & y_L=v \\
s_jz=y_0 \arrow[r,swap,"\cdot s_{\beta_1^\vee}"]\arrow[u,"s_j\cdot"] & y_1 \arrow[r,swap,"\cdot s_{\beta_2^\vee}"] \arrow[u,"s_j\cdot"] & \dotsm \arrow[r,swap,"\cdot s_{\beta_{p-1}^\vee}"] & y_{p-1} \arrow[r,swap,"\cdot s_{\beta_p^\vee}"]\arrow[u,"s_j\cdot"] & y_p \arrow[u,"s_j\cdot"] 
\end{tikzcd}
\]
The top row of the diagram furnishes a saturated chain $\bar{y}_\bullet=(z=\bar{y}_0\lessdot \dotsm \lessdot \bar{y}_{p-1}\lessdot y_{p+1}\lessdot y_{p+2}\lessdot \dotsm \lessdot y_L=v)$.
Let $\hat{g}_\bullet$ be $\gdot$ except that the $\La$-hyperplane for the vertical edge $y_p\lessdot y_{p+1}$ is omitted. We define $\Phi_j(\ydot,\gdot)=(\bar{y}_\bullet,\hat{g}_\bullet)$.

In the case that $j\in A_L(v)$ we define a map $\Psi_j:\cP_j(z,s_jv)\to\cP(z,v)$ as follows.
For $(\bar{y}_\bullet,\gdot)\in \cP_j(z,s_jv)$ with $\bar{y}_\bullet=(z=\bar{y}_0\lessdot \dotsm \lessdot \bar{y}_L=s_jv)$ let $\bar{y}_p\lessdot \bar{y}_{p+1}=s_j\bar{y}_p$ be its last $j$-vertical edge.
The chain $\bar{y}_{p+1} \lessdot \bar{y}_{p+2} \lessdot \dotsm \lessdot \bar{y}_L = s_j v$ is $j$-absent.
We apply Lemma \ref{L:absent chain ladder} (2) to get the following diagram of covers,
where $y_m = s_j \bar{y}_m$ for $p+1\le m \le L$. Here $\bar{y}_p=y_{p+1}$.
\[
\begin{tikzcd}
&&& \bar{y}_{p+1} \arrow[r,"\cdot s_{\beta_{p+2}^\vee}"] & \bar{y}_{p+2} \arrow[r] &
\dotsm \arrow[r,"\cdot s_{\beta_L^\vee}"] & \bar{y}_L=s_j v \\
z=\bar{y}_0 \arrow[r,swap,"\cdot s_{\beta_1^\vee}"] & \dotsm \arrow[r,swap,"\cdot s_{\beta_{p-1}^\vee}"] & \bar{y}_{p-1} \arrow[r,swap,"\cdot s_{\beta_p^\vee}"] & \bar{y}_p \arrow[u,"s_j\cdot"] \arrow[r,swap,"\cdot s_{\beta_{p+2}^\vee}"] & y_{p+2} \arrow[u,"s_j\cdot"] \arrow[r] & \dotsm\arrow[r,swap,"\cdot s_{\beta_L^\vee}"] & y_L = v \arrow[u,"s_j\cdot"]
\end{tikzcd}
\]
Let $\ydot=(z=\bar{y}_0\lessdot\dotsm\lessdot \bar{y}_p \lessdot y_{p+2}\lessdot \dotsm \lessdot y_L=v)$. Let $\hat{g}_\bullet$ be obtained from $\gdot$ by 
deleting the $\La$-hyperplane of the $j$-vertical edge $\bar{y}_p\lessdot \bar{y}_{p+1}$. Define
$\Psi_j(\bar{y}_\bullet,\gdot)=(\ydot, \hat{g}_\bullet)$.

Both maps $\Phi_j$ and $\Psi_j$ produce elements of $\cP(z,v)$:
in both constructions the right reflection coroots are unchanged and
deleting the distinguished $\La$-hyperplane preserves the lex-decreasing property. 

\begin{definition}
For $(\xdot,\hdot)\in\cP(z,v)$, using the sizes of preimages, define
\begin{align*}
a_j(\xdot,h_\bullet) &= \begin{cases}
|\Phi_j^{-1}(\xdot,h_\bullet)| & \text{if $j\in D_L(z)$} \\
0 &\text{otherwise} 
\end{cases} \\
b_j(\xdot,h_\bullet)
&=\begin{cases} 
|\Psi_j^{-1}(\xdot,h_\bullet)| & \text{if $j\in A_L(v)$} \\
0 &\text{otherwise.}
\end{cases}
\end{align*}

For any subset $X$ of $\cP(z,v)$, define 
\begin{align}
\label{E:AX}
\cA_X &= \sum_{(\xdot,\hdot)\in X} (b_j(\xdot,\hdot)-a_j(\xdot,\hdot)) \\
\label{E:BX}
\cB_X &= \epsilon_j(z,v) | X | + \sum_{(\xdot,h_\bullet)\in X} \wt_j(\xdot,h_\bullet) .
\end{align}
Say that the subset $X\subset \cP(z,v)$ is good if $\cA_X=\cB_X$.
\end{definition}

Let
\begin{equation}\label{eq:endpoint-indicators}
\chi_A = \chi(j\in D_L(z)) \qquad \chi_B = \chi(j\in A_L(v)).
\end{equation}

\begin{theorem}\label{T:refined master identity} There is a partition of $\cP(z,v)$ into good subsets. Consequently 
the master identity (Theorem~\ref{thm:master}) holds, and hence
Theorem~\ref{thm:main} does.
\end{theorem}
\begin{proof} 

Since $\cA_X$ and $\cB_X$
are additive over disjoint unions, a partition of $\cP(z,v)$ into good subsets shows that $\cP(z,v)$ is good.
Since $a_j$ (resp.\ $b_j$) counts preimages under $\Phi_j$ (resp.\ $\Psi_j$), summing over $\cP(z,v)$ gives
$\chi_A|\cP_j(s_jz,v)|$ (resp.\ $\chi_B|\cP_j(z,s_jv)|$). We have
\begin{align*}
\epsilon_j(z,v) c_z^v + \Wt_j(z,v) &=
\cB_{\cP(z,v)} \\
&= \cA_{\cP(z,v)} \\
&= \sum_{(\xdot,\hdot)\in \cP(z,v)} (b_j(\xdot,\hdot)-a_j(\xdot,\hdot)) \\
&= \chi_B |\cP_j(z,s_jv)| - \chi_A |\cP_j(s_jz,v)|  \\
&= P_j^\uparrow(z,v) - P_j^\downarrow(z,v)
\end{align*}
proving the master identity as required.
\end{proof}

\subsection{The partition of \texorpdfstring{$\cP(z,v)$}{P(z,v)} into good subsets}
If $z\not\le v$ then $c_z^v=0$ and $\Wt_j(z,v)=0$. Moreover
$\cP_j(z,s_jv)=\emptyset$ when $j\in A_L(v)$, and $\cP_j(s_jz,v)=\emptyset$ when $j\in D_L(z)$, because $\Psi_j$
and $\Phi_j$ map these sets into $\cP(z,v)=\emptyset$; their construction does not use $z\le v$. 
Hence both sides of \eqref{eq:starstar} vanish, and we may assume $z\le v$.

\subsubsection{\texorpdfstring{$j$}{j}-absent case}

\begin{prop} \label{P:absent good}
If $(\xdot,\hdot)\in\cP(z,v)$ is $j$-absent then the singleton set
$\{(\xdot,\hdot)\}$ is good.
\end{prop}
This is proved in \S \ref{SS:absent good}.

\subsubsection{\texorpdfstring{$j$}{j}-present case}
Fix a $j$-present $j$-switching class $\fc$ of $\Ch(z,v)$.
Let $\cP_\fc$ be the set of pairs $(\xdot,\hdot)\in\cP_j(z,v)$ such that $\xdot\in \fc$.
Given $(\xdot,\hdot)\in\cP_\fc$, let $\hhd$ be the subsequence of $\hdot$
given by removing all $\La$-hyperplanes that label a vertical cover in $\xdot$. Note that the resulting subsequence of coroots
will be the same across all of $\cP_\fc$. Let 
\[
\cP_\fc(\hhd)
=
\left\{
(\xdot,\hdot)\in\cP_\fc \mid 
\text{deleting the vertical labels from $\hdot$ gives $\hhd$} 
\right\}.
\]

\begin{prop} \label{P:re-refined master equation}
$\cP_\fc(\hhd)$ is good.
\end{prop}

Thus $\cP(z,v)$ is partitioned into good subsets as follows. The
individual $\La$-paths that are $j$-absent are good.
The $j$-present paths are partitioned into
$\cP_\fc$ according to the
$j$-switching classes $\fc$ of their Bruhat chain.
$\cP_\fc$ is further partitioned according to $\hhd$, the hyperplane sequence with the vertical hyperplanes deleted.
Thus it suffices to prove Propositions \ref{P:absent good}
and \ref{P:re-refined master equation}.

The proof of Proposition \ref{P:re-refined master equation} is in \S \ref{SS:telescoping on ladder}-\ref{SS:endpoints}. The proof of Proposition \ref{P:absent good} is in \S \ref{SS:absent good}.

\subsection{Telescoping on a ladder}
\label{SS:telescoping on ladder}
We first tackle the $j$-present case.
Let $\fc$ be a $j$-present switching class of chains
from $z$ to $v$.

Choose a chain $\xdot^{\,0}\in\fc$, and let $R_1,\dotsc,R_q$ be its carrier
regions. Let $Q_\ell:=\Lad_{j,R_\ell}(\xdot^{\,0})$ for $1\leq\ell\leq q.$
$Q_1,\ldots,Q_q$ are the $j$-ladders associated with these carrier regions, listed in their order along the chain.

We first count the admissible labeled chains through one carrier ladder $Q_{\ell}$ and compute the sum of their local contributions to $\wt_j$. 
Throughout this calculation, all horizontal hyperplanes and all data outside the ladder are fixed. 
We vary only the position and the admissible height (integer label) of the unique vertical edge in region $R_\ell$.

Letting $L=L_\ell = L(Q_\ell)$ be the number of horizontal covers in each row of
$Q_\ell$ (so the region $R_\ell$ has $L+1$ covers, as in Remark~\ref{R:preladder})
write the lower row of $Q_\ell$ as
\[
u_0\lessdot u_1\lessdot\cdots\lessdot u_L,
\qquad \text{with $j\in A_L(u_p)$ for all $0\le p\le L$}
\]
and its upper row as $\bu_p=s_ju_p$ for $0\leq p\leq L$.
The $p$-th path through the ladder is
\[
u_0\lessdot\cdots\lessdot u_p
\lessdot\bu_p\lessdot\bu_{p+1}
\lessdot\cdots\lessdot\bu_L,
\qquad 0\leq p\leq L.
\]
Denote the resulting full chain from $z$ to $v$ by $\xdot^{(p)}$.

Let $\beta_i^\vee$ be the common positive coroot labeling
$u_{i-1}\lessdot u_i$ and
$\overline u_{i-1}\lessdot\overline u_i$.
The vertical coroot at position $p$ is denoted $\gamma_p^\vee=u_p^{-1}\alpha_j^\vee>0$.
Fix the horizontal hyperplanes $h_i=(\beta_i^\vee,t_i)$, $1\leq i\leq L$. This sequence is the same for every labeling of every chain in the ladder.
Let $h_0$ and $h_{L+1}$ be the fixed hyperplanes immediately before and after the ladder, when present,
and suppose
\[
h_0>h_1>\cdots>h_L>h_{L+1}.
\]
At a missing boundary, use $h_0=+\infty$ and $h_{L+1}=-\infty$, with
\[
N_{<+\infty}(\xi^\vee)=\pair{\xi^\vee}{\La},
\qquad
N_{<-\infty}(\xi^\vee)=0
\qquad\text{for $\xi^\vee\in \Phivplus$}.
\]

For $0\leq p\leq L$, define
\[
V_p=
\left\{
s\in\Z_{\geq0}:
\begin{array}{l}
g=(\gamma_p^\vee,s)\text{ is a }\La\text{-hyperplane},\\
h_p>g>h_{p+1}
\end{array}
\right\}.
\]
For each $s\in V_p$, the fixed horizontal hyperplanes, together with the vertical hyperplane $g=(\gamma_p^\vee,s)$ inserted, determine a unique $\La$-path.
Let
\[
\nu_p=|V_p|,
\qquad
T=\sum_{p=0}^L\nu_p,
\qquad
B_{\mathrm{in}}=N_{<h_0}(\gamma_0^\vee),
\qquad
B_{\mathrm{out}}=N_{<h_{L+1}}(\gamma_L^\vee).
\]
Thus $T$ counts the labeled paths through this ladder with the fixed horizontal and outside data.

For $\xdot^{(p)}$ with vertical hyperplane $g=(\gamma_p^\vee,s)$, define
\[
\begin{aligned}
\wt_j^{\mathrm{lad}}(p,s)
:={}&
\sum_{i=1}^{p}
\pair{u_i^{-1}\alpha_j^\vee}{\beta_i}
N_{<h_i}(\beta_i^\vee)
\\
&+
\pair{\bar u_p^{-1}\alpha_j^\vee}{\gamma_p}
N_{<g}(\gamma_p^\vee)
\\
&+
\sum_{i=p+1}^L
\pair{\bar u_i^{-1}\alpha_j^\vee}{\beta_i}
N_{<h_i}(\beta_i^\vee).
\end{aligned}
\]
These are the contributions of the region $Q_\ell$ to $\wt_j$ for the fixed $\La$-path:
going over the lower-row covers, the vertical cover, and the upper-row covers, respectively.
By Lemma \ref{L:ladder-insertion-count}
\begin{equation}\label{eq:ladder-count}
T=B_{\mathrm{in}}-B_{\mathrm{out}}
-\sum_{i=1}^L
 \pair{\gamma_{i-1}^\vee}{\beta_i}t_i
\end{equation}
holds. We record from its proof some facts we need later.
\begin{align}\label{eq:ladder-coroot-reflection}
\gamma_i^\vee &= s_{\beta_i}\gamma_{i-1}^\vee \\
\label{eq:ladder-reflection-difference}
N_{<h_i}(\gamma_i^\vee)
-N_{<h_i}(\gamma_{i-1}^\vee)
&=-\pair{\gamma_{i-1}^\vee}{\beta_i}t_i \\
\label{eq:ladder-gap-count}
\nu_i&=N_{<h_i}(\gamma_i^\vee)
     -N_{<h_{i+1}}(\gamma_i^\vee).
\end{align}

We next calculate the local contribution to $\wt_j$. Using \eqref{eq:ladder-coroot-reflection}, we obtain
\begin{equation}\label{eq:ladder-pairing-sign}
\pair{\gamma_i^\vee}{\beta_i}
=-\pair{\gamma_{i-1}^\vee}{\beta_i}.
\end{equation}
On the lower row, the vertical coroot after the $i$th horizontal
cover is $\gamma_i^\vee$; on the upper row, it is
$-\gamma_i^\vee$.
After the vertical cover at position $p$, it is
$-\gamma_p^\vee$, which pairs to $-2$ with its associated
root. Therefore,
\begin{equation}\label{eq:ladder-local-weight}
\wt_j^{\mathrm{lad}}(p,s)
=
-\sum_{i=1}^p
 \pair{\gamma_{i-1}^\vee}{\beta_i}t_i
-2s
+\sum_{i=p+1}^L
 \pair{\gamma_{i-1}^\vee}{\beta_i}t_i.
\end{equation}
Let
\[
A_p=N_{<h_p}(\gamma_p^\vee),
\qquad
S_p^-=\sum_{i=0}^{p-1}\nu_i,
\qquad
S_p^+=\sum_{i=p+1}^L\nu_i.
\]
We now evaluate the sum on the segment of the ladder before the vertical cover and on the segment after.
For $1\leq i\leq L$, the reflection formula \eqref{eq:ladder-reflection-difference} and the definition of $A_i$ and \eqref{eq:ladder-gap-count} give
\begin{align*}
\pair{\gamma_{i-1}^\vee}{\beta_i}t_i
&=
N_{<h_i}(\gamma_{i-1}^\vee)
-N_{<h_i}(\gamma_i^\vee)\\
&=
A_{i-1}-\nu_{i-1}-A_i.
\end{align*}
Summing over the first segment, the intermediate
$A_i$-terms cancel, yielding
\begin{align*}
\sum_{i=1}^{p}
\pair{\gamma_{i-1}^\vee}{\beta_i}t_i
&=
\sum_{i=1}^{p}
(A_{i-1}-A_i-\nu_{i-1})\\
&=
A_0-A_p-\sum_{i=0}^{p-1}\nu_i\\
&=
B_{\mathrm{in}}-A_p-S_p^-.
\end{align*}

For the second segment, the same calculation gives
\[
\sum_{i=p+1}^L
\pair{\gamma_{i-1}^\vee}{\beta_i}t_i
=
A_p-A_L-\sum_{i=p}^{L-1}\nu_i.
\]
By the definitions of $\nu_L$ and $B_{\mathrm{out}}$,
\[
A_L=B_{\mathrm{out}}+\nu_L.
\]
Therefore,
\begin{align*}
\sum_{i=p+1}^L
\pair{\gamma_{i-1}^\vee}{\beta_i}t_i
&=
A_p-B_{\mathrm{out}}-\sum_{i=p}^L\nu_i\\
&=
A_p-B_{\mathrm{out}}-\nu_p-S_p^+,
\end{align*}
where the last equality uses $S_p^+=\sum_{i=p+1}^L\nu_i$.
Substituting into \eqref{eq:ladder-local-weight} yields
\[
\wt_j^{\mathrm{lad}}(p,s)
=-B_{\mathrm{in}}-B_{\mathrm{out}}
 +2A_p-2s-\nu_p+S_p^--S_p^+.
\]
Summing over $s\in V_p$ and using \eqref{E:insertion-height-sum} we obtain
\begin{align*}
  \sum_{s\in V_p} \wt_j^{\mathrm{lad}}(p,s) &= \nu_p(-B_{\mathrm{in}}-B_{\mathrm{out}}+2A_p-\nu_p+S_p^--S_p^+) - \nu_p(2A_p-\nu_p-1) \\
  &= \nu_p
 \bigl(
 1-B_{\mathrm{in}}-B_{\mathrm{out}}+S_p^--S_p^+
 \bigr).
\end{align*}
Finally,
\[
\sum_{p=0}^L\nu_pS_p^-
=\sum_{0\leq d<p\leq L}\nu_d\nu_p
=\sum_{p=0}^L\nu_pS_p^+.
\]
Summing over $p$ proves 
\begin{equation}\label{eq:ladder-weight-sum}
\sum_{p=0}^L\sum_{s\in V_p}
\wt_j^{\mathrm{lad}}(p,s)
=T(1-B_{\mathrm{in}}-B_{\mathrm{out}}).
\end{equation}
When there are no outside boundary constraints,
$B_{\mathrm{in}}=\pair{\gamma_0^\vee}{\La}$
and $B_{\mathrm{out}}=0$.
Writing
\[
u_\bullet=(u_0\lessdot\cdots\lessdot u_L),
\qquad
\overline u_\bullet
=(\overline u_0\lessdot\cdots\lessdot\overline u_L),
\]
equation \eqref{eq:ladder-count} becomes
\begin{equation}\label{eq:unconstrained-insertion}
T=\wt_j(u_\bullet,h_\bullet)
 =-\wt_j(\overline u_\bullet,h_\bullet).
\end{equation}
These are the two orientations of the endpoint insertion
count.

Next, we use the fact that the switching class $\fc$ is basically the product of 
its carrier ladders; see Remark \ref{R:product of ladders}.
Apply the above calculations to each carrier ladder $Q_\ell$.
Write its lower row as
\[
u_{\ell,0}\lessdot\cdots\lessdot u_{\ell,L_\ell},
\qquad
\gamma_{\ell,p}^\vee
:=u_{\ell,p}^{-1}\alpha_j^\vee.
\]
Let $h_{\ell,1},\ldots,h_{\ell,L_\ell}$ be its horizontal hyperplanes from $\widehat h_\bullet$, and let $h_{\ell,0}$ and $h_{\ell,L_\ell+1}$ be its boundary hyperplanes, with the conventions above.
Apply \eqref{eq:ladder-count} and \eqref{eq:ladder-weight-sum} to each carrier ladder $Q_\ell$. Use a subscript $\ell$ on the corresponding single-ladder notation, and let $L_\ell$ be its number of horizontal covers. 
In particular, $V_{\ell,p}$ is the set of admissible vertical heights, and $B_{\ell,\mathrm{in}}$, $B_{\ell,\mathrm{out}}$ are the boundary counts. Let
\[
\mathcal I_\ell
=\{(p,s):0\leq p\leq L_\ell,\ s\in V_{\ell,p}\},
\qquad
M_\ell=|\mathcal I_\ell|
=\sum_{p=0}^{L_\ell}|V_{\ell,p}|.
\]

The carrier regions have fixed endpoints, and the fixed connector hyperplanes separate their insertion gaps.
Thus choosing one pair $(p_\ell,s_\ell)\in\mathcal I_\ell$ for each ladder determines a unique labeled path.
Conversely, every path in $\cP_\fc(\hhd)$ determines these pairs uniquely. 
Hence $\cP_\fc(\hhd) \longleftrightarrow \prod_{\ell=1}^q\mathcal I_\ell$ is a bijection, and
\begin{equation}\label{eq:class-fiber-size}
|\cP_\fc(\hhd)|
=M,
\qquad
M:=\prod_{\ell=1}^qM_\ell.
\end{equation}

\subsection{Transport across connectors}
\label{SS:transport}
Let $x\lessdot y=xs_\beta$ be a connector, so that
$j\in D_L(x)\cap A_L(y)$, and let
$h=(\beta^\vee,t)$ label this cover. Let
\[
\gamma^\vee=-x^{-1}\alpha_j^\vee>0,
\qquad
\eta^\vee=y^{-1}\alpha_j^\vee>0.
\]
We claim that
\begin{equation}\label{eq:connector-count}
N_{<h}(\gamma^\vee)+N_{<h}(\eta^\vee)
=1+\pair{y^{-1}\alpha_j^\vee}{\beta}t.
\end{equation}

We have $\eta^\vee=-s_\beta\gamma^\vee$ and
\[
\pair{\eta^\vee}{\beta}
=\pair{\gamma^\vee}{\beta}.
\]
The connector is nonvertical, so
$\gamma^\vee\neq\beta^\vee$.
Applying \eqref{E:reflection formula} to
$-\gamma^\vee$ and using the signed extension gives
\begin{align*}
N_{<h}(\eta^\vee)
&=N_{<h}(-\gamma^\vee)
  +\pair{\gamma^\vee}{\beta}t\\
&=1-N_{<h}(\gamma^\vee)
  +\pair{\eta^\vee}{\beta}t,
\end{align*}
which proves \eqref{eq:connector-count}.

Let $h_\ell^{\mathrm{con}}=(\beta_\ell^\vee,t_\ell)$ be the fixed connector hyperplane between $Q_\ell$
and $Q_{\ell+1}$, and let $y$ be the vertex after this connector. Its contribution to the path weight is
$J_\ell =\pair{y^{-1}\alpha_j^\vee}{\beta_\ell}t_\ell.$
The same hyperplane is the outgoing boundary of $Q_\ell$ and the incoming boundary of $Q_{\ell+1}$.
Hence \eqref{eq:connector-count} gives
\begin{equation}\label{eq:connector-transport}
J_\ell
=B_{\ell,\mathrm{out}}
 +B_{\ell+1,\mathrm{in}}-1.
\end{equation}

Choose a chain
$\xdot=(z=x_0\lessdot\cdots\lessdot x_L=v)$
in $\fc$. Let $\mleft$ be the index of the first vertex $x_{\mleft}$ of the first carrier region $R_1$
and $\mright$ the index of the last vertex $x_{\mright}$ of the last carrier region $R_q$.
Let $\Eleft$ be the contribution to $\wt_j(\xdot,\hdot)$ coming from the vertices up to and including the
vertex $x_{\mleft}$. Let $\Eright$ be similar but for the vertices starting with $x_{\mright}$ and going to the end of $\xdot$.
Define the fixed exterior contributions by
\begin{align*}
\Eleft
&=\pair{z^{-1}\alpha_j^\vee}{\La}
 +\sum_{i=1}^{\mleft}
  \pair{x_i^{-1}\alpha_j^\vee}{\beta_i}t_i,\\
\Eright
&=\sum_{i=\mright+1}^L
  \pair{x_i^{-1}\alpha_j^\vee}{\beta_i}t_i.
\end{align*}
Here let $h_i=(\beta_i^\vee,t_i)$ on the exterior edges;
these edges and labels are fixed throughout $\cP_{\fc}(\hhd)$.
An exterior connector, when present, is included in
the corresponding sum.

Set
\begin{equation}\label{eq:Xi-definition}
\Xi
=\Eleft+\Eright+1-B_{1,\mathrm{in}}-B_{q,\mathrm{out}},
\end{equation}
and write
\[
\Wt_j(\mathfrak c,\widehat h_\bullet)
=
\sum_{(\xdot,h_\bullet)\in
      \cP_\fc(\hhd)}
\wt_j(\xdot,h_\bullet).
\]
We claim that
\begin{equation}\label{eq:fiber-weight-Xi}
\Wt_j(\mathfrak c,\widehat h_\bullet)=M\Xi.
\end{equation}

First compute the contribution of the carrier ladders.
Write $\wt_{j,\ell}^{\mathrm{lad}}(p,s)$ for the local
weight in $Q_\ell$. For a path in the fiber, let
$(p_\ell,s_\ell)\in\mathcal I_\ell$ denote its choice
in this ladder. Each choice in $\mathcal I_\ell$
occurs once for every combination of choices in the
other ladders. Therefore,
\begin{align*}
&\sum_{(\xdot,h_\bullet)\in
 \cP_\fc(\hhd)}
 \wt_{j,\ell}^{\mathrm{lad}}(p_\ell,s_\ell)\\
&\qquad=
\left(\prod_{d\ne\ell}M_d\right)
\sum_{p=0}^{L_\ell}\sum_{s\in V_{\ell,p}}
 \wt_{j,\ell}^{\mathrm{lad}}(p,s)\\
&\qquad=
\left(\prod_{d\ne\ell}M_d\right)
M_\ell
\bigl(1-B_{\ell,\mathrm{in}}-B_{\ell,\mathrm{out}}\bigr)\\
&\qquad=
M\bigl(1-B_{\ell,\mathrm{in}}-B_{\ell,\mathrm{out}}\bigr),
\end{align*}
where we used \eqref{eq:ladder-weight-sum} and \eqref{eq:class-fiber-size}.
Summing over $\ell$ gives
\begin{equation}\label{eq:class-fiber-ladder-weight}
\sum_{(\xdot,h_\bullet)\in \cP_\fc(\hhd)}\sum_{\ell=1}^q \wt_{j,\ell}^{\mathrm{lad}}(p_\ell,s_\ell)= M\sum_{\ell=1}^q \bigl(1-B_{\ell,\mathrm{in}}-B_{\ell,\mathrm{out}}\bigr).
\end{equation}

For each path, its weight is the sum of $\Eleft+\Eright$,
the contributions inside the carrier ladders given by \eqref{eq:class-fiber-ladder-weight}, 
and the internal connector contributions
$J_1,\ldots,J_{q-1}$.
The exterior and connector contributions are fixed
throughout the fiber. Thus
\eqref{eq:class-fiber-size} and
\eqref{eq:class-fiber-ladder-weight} give
\[
\Wt_j(\mathfrak c,\widehat h_\bullet)
=M\left(
\Eleft+\Eright
+\sum_{\ell=1}^q
 (1-B_{\ell,\mathrm{in}}-B_{\ell,\mathrm{out}})
+\sum_{\ell=1}^{q-1}J_\ell
\right).
\]

Using \eqref{eq:connector-transport}, all interior
boundary counts cancel:
\begin{equation*}
    \sum_{\ell=1}^q (1-B_{\ell,\mathrm{in}}-B_{\ell,\mathrm{out}}) +\sum_{\ell=1}^{q-1}J_\ell=1-B_{1,\mathrm{in}}-B_{q,\mathrm{out}}.
\end{equation*}
Consequently,
\[
\Wt_j(\mathfrak c,\widehat h_\bullet)
=M\bigl(
\Eleft+\Eright+1-B_{1,\mathrm{in}}-B_{q,\mathrm{out}}
\bigr)
=M\Xi,
\]
by \eqref{eq:Xi-definition}. This proves
\eqref{eq:fiber-weight-Xi}.

\subsection{Endpoint evaluations}
\label{SS:endpoints}

Since $D_L(w)\sqcup A_L(w)=I$ for all $w$, \eqref{E:epsilon} gives
\begin{align*}
 \epsilon_j=\chi_A+\chi_B-1.
\end{align*}

We next show that every
$(\xdot,h_\bullet)\in
\cP_\fc(\hhd)$ satisfies
\begin{align}
a_j(\xdot,h_\bullet)
&=B_{1,\mathrm{in}}-\Eleft-\chi_A,
\label{eq:left-endpoint-evaluation}\\
b_j(\xdot,h_\bullet)
&=\Eright+\chi_B-B_{q,\mathrm{out}}.
\label{eq:right-endpoint-evaluation}
\end{align}

First suppose $\chi_A=1$, that is,
$x_0$ is a $j$-descent.
Then the initial region is a noncarrier region
consisting entirely of $j$-descents. 
Say it consists of $x_0,\ldots,x_{\mleft-1}$.
It is followed by the connector
$x_{\mleft-1}\lessdot x_\mleft$, labeled by $h_\mleft$.
Let
\[
\tau_p^\vee = -x_p^{-1}\alpha_j^\vee>0
\qquad\text{for $0\leq p<\mleft$.}
\]

Every inverse image under $\Phi_j$ is obtained by
choosing $0\leq p<\mleft$, replacing the chain by
\[
s_jx_0\lessdot\cdots\lessdot s_jx_p
\lessdot x_p\lessdot x_{p+1}\lessdot\cdots\lessdot v,
\]
and inserting a $\La$-hyperplane
$g=(\tau_p^\vee,s)$ satisfying
$h_p>g>h_{p+1}$, where $h_0=+\infty$.

Let $\Jleft=\pair{x_\mleft^{-1}\alpha_j^\vee}{\beta_\mleft}t_\mleft$ be the contribution of the exterior connector.
By \eqref{eq:connector-count},
\[
\Jleft-N_{<h_\mleft}(\tau_{\mleft-1}^\vee)
=B_{1,\mathrm{in}}-1.
\]
Consequently, 
\begin{align*}
a_j(\xdot,\hdot)
&=\sum_{p=0}^{\mleft-1}
 \bigl(
 N_{<h_p}(\tau_p^\vee)
 -N_{<h_{p+1}}(\tau_p^\vee)
 \bigr)\\
&=-\pair{z^{-1}\alpha_j^\vee}{\La}
  -\sum_{i=1}^{\mleft-1}
   \pair{x_i^{-1}\alpha_j^\vee}{\beta_i}t_i
  -N_{<h_\mleft}(\tau_{\mleft-1}^\vee)\\
&=-\Eleft+\Jleft-N_{<h_\mleft}(\tau_{\mleft-1}^\vee)\\
&=B_{1,\mathrm{in}}-\Eleft-1.
\end{align*}

Next suppose $\chi_A=0$. The first carrier region starts at $z$.
There is no left endpoint family, and
\[
a_j(\xdot,\hdot)=0,
\qquad
\Eleft=B_{1,\mathrm{in}}
=\pair{z^{-1}\alpha_j^\vee}{\La}.
\]
This proves \eqref{eq:left-endpoint-evaluation}
in both cases.

Now suppose $\chi_B=1$.
The connector $x_\mright\lessdot x_{\mright+1}$, labeled by
$h_{\mright+1}$, is followed by the terminal noncarrier
region. Let
\[
\eta_p^\vee=x_p^{-1}\alpha_j^\vee>0
\qquad(\mright+1\leq p\leq L).
\]

Every inverse image under $\Psi_j$ is obtained by
choosing $\mright+1\leq p\leq L$, replacing the chain by
\[
z=x_0\lessdot\cdots\lessdot x_p
\lessdot s_jx_p\lessdot\cdots\lessdot s_jx_L=s_jv,
\]
and inserting a $\La$-hyperplane
$g=(\eta_p^\vee,s)$ satisfying
$h_p>g>h_{p+1}$, where $h_{L+1}=-\infty$.

Let $\Jright =\pair{x_{\mright+1}^{-1}\alpha_j^\vee}{\beta_{\mright+1}} t_{\mright+1}$ be the contribution of the exterior connector.
By \eqref{eq:connector-count},
\[
N_{<h_{\mright+1}}(\eta_{\mright+1}^\vee)
=1-B_{q,\mathrm{out}}+\Jright.
\]
The telescoping calculation from \S \ref{SS:telescoping on ladder} and the definition of $\Eright$ give
\begin{align*}
b_j(\xdot,\hdot)
&=\sum_{p=\mright+1}^L
 \bigl(
 N_{<h_p}(\eta_p^\vee)
 -N_{<h_{p+1}}(\eta_p^\vee)
 \bigr)\\
&=N_{<h_{\mright+1}}(\eta_{\mright+1}^\vee)
 +\sum_{i=\mright+2}^L
 \bigl(
 N_{<h_i}(\eta_i^\vee)
 -N_{<h_i}(\eta_{i-1}^\vee)
 \bigr)\\
&=N_{<h_{\mright+1}}(\eta_{\mright+1}^\vee)
 +\sum_{i=\mright+2}^L
  \pair{x_i^{-1}\alpha_j^\vee}{\beta_i}t_i\\
&=1-B_{q,\mathrm{out}}+\Jright
 +\sum_{i=\mright+2}^L
  \pair{x_i^{-1}\alpha_j^\vee}{\beta_i}t_i\\
&=\Eright+1-B_{q,\mathrm{out}}.
\end{align*}

If $\chi_B=0$, the last carrier region ends at $v$,
and
\[
b_j(\xdot,h_\bullet)=0,
\qquad
\Eright=B_{q,\mathrm{out}}=0.
\]
This proves \eqref{eq:right-endpoint-evaluation}.

Subtracting the two endpoint formulas and using
\eqref{eq:endpoint-indicators}, we obtain
\begin{align}
b_j-a_j-\epsilon_j
&=\Eleft+\Eright+\chi_A+\chi_B
 -B_{1,\mathrm{in}}-B_{q,\mathrm{out}}
 -(\chi_A+\chi_B-1)\notag\\
&=\Eleft+\Eright+1-B_{1,\mathrm{in}}-B_{q,\mathrm{out}}
=\Xi.
\label{eq:pointwise-boundary-Xi}
\end{align}
Together with \eqref{eq:fiber-weight-Xi}, this gives
\begin{equation}\label{eq:present-fiber-master}
\sum_{(\xdot,h_\bullet)\in
      \cP_\fc(\hhd)}
(b_j-a_j)
=M(\Xi+\epsilon_j)
=\Wt_j(\fc,\hhd)+\epsilon_j M.
\end{equation}
This says $\cP_\fc(\hhd)$ is good, concluding the proof of 
Proposition \ref{P:re-refined master equation}.

\subsection{Proof of Proposition \ref{P:absent good}}
\label{SS:absent good}
We must show that 
\begin{align}\label{E:singleton good}
  b_j(\xdot,\hdot) - a_j(\xdot,\hdot) = \wt_j(\xdot,\hdot) + \epsilon_j
  \qquad\text{for all $j$-absent $(\xdot,\hdot)\in \cP(z,v)$.}
\end{align}

Along a $j$-absent chain, the coroots
$x_p^{-1}\alpha_j^\vee$ cannot change from positive
to negative, since such a change would occur along
a $j$-vertical edge by the Diamond Lemma.
Hence these coroots are either all negative,
all positive, or negative followed by positive.
These correspond respectively to a chain consisting
entirely of left $j$-descents, entirely of left
$j$-ascents, or having a unique connector separating
the two types.

If every vertex has a left $j$-descent,
\eqref{eq:unconstrained-insertion} gives
$a_j=-\wt_j(\xdot,h_\bullet)$, $b_j=0$,
and $\epsilon_j=0$ and \eqref{E:singleton good} holds.

Similarly, if every vertex has a left $j$-ascent,
$a_j=0$,
$b_j=\wt_j(\xdot,h_\bullet)$,
and $\epsilon_j=0$
and again \eqref{E:singleton good} holds.
Both cases include the length-zero chain.

In the remaining case there is exactly one connector,
say $x_c\lessdot x_{c+1}$, labeled by
$h=h_{c+1}=(\beta^\vee,t)$.
Let $\gamma^\vee=-x_c^{-1}\alpha_j^\vee>0$,
$\eta^\vee=x_{c+1}^{-1}\alpha_j^\vee>0$.
We have
\[
\wt_j(\xdot,h_\bullet)=\Eleft+J+\Eright
\]
where
\begin{align*}
\Eleft
&=\pair{z^{-1}\alpha_j^\vee}{\La}
  +\sum_{i=1}^{c}
   \pair{x_i^{-1}\alpha_j^\vee}{\beta_i}t_i,\\
\Eright
&=\sum_{i=c+2}^L
   \pair{x_i^{-1}\alpha_j^\vee}{\beta_i}t_i,
\qquad
J=\pair{\eta^\vee}{\beta}t.
\end{align*}

The telescoping calculations of \S\ref{SS:endpoints}, applied
with the connector $x_c\lessdot x_{c+1}$ in the roles of $x_{\mleft-1}\lessdot x_{\mleft}$ and
$x_{\mright}\lessdot x_{\mright+1}$ (that is, $\mleft=c+1$ and $\mright=c$), but stopped before
\eqref{eq:connector-count} is applied, give
\[
a_j=-\Eleft-N_{<h}(\gamma^\vee),
\qquad
b_j=\Eright+N_{<h}(\eta^\vee).
\]
Here, unlike in \S\ref{SS:transport},
$\Eleft$ does not contain the connector term $J$.
By \eqref{eq:connector-count},
\begin{align*}
b_j-a_j
&=\Eleft+\Eright
 +N_{<h}(\gamma^\vee)+N_{<h}(\eta^\vee)\\
&=\Eleft+\Eright+1+J\\
&=\wt_j(\xdot,\hdot)+1.
\end{align*}
Here $j\in D_L(z)\cap A_L(v)$, so $\epsilon_j=1$.
This proves \eqref{E:singleton good}
and concludes the proof of Proposition \ref{P:absent good} and
the proof of Theorem \ref{thm:main}.

\section{Restriction to parabolic quotients}
\label{S:parabolic}
Consider the affine Kac-Moody dual filtered graph $\Gamma_\La$.

Let $J\subseteq I$. Say that $\La$ is supported on $I\setminus J$ if 
$\pair{\alpha_j^\vee}{\La}=0$ for $j\in J$.
Let $W^J$ be the minimum length coset representatives in
$W/W_J$ where $W_J$ is the subgroup of $W$ generated by $s_j$ for $j\in J$.
Let $\widehat{\Z[W^J]}:=\prod_{w\in W^J}\Z w$.

\begin{prop}[Restriction to parabolic quotients] 
\label{P:parabolic-restriction} Working in the affine Kac-Moody dual filtered graph
$\Gamma_\La=(\Gamma_1(\La),\Gamma_2)$ with $\La$ supported on $I\setminus J$,
let $\widehat{\Z[W^J]}$ be as above.
Then $U_{\Gamma_1(\La)}$ and $D_{\Gamma_2}$ act on $\widehat{\Z[W^J]}$ and the restriction
of $(\Gamma_1(\La),\Gamma_2)$ to $W^J$ is a dual filtered graph with differential coefficient
$r=\pair{\Kcen}{\La}$.
\end{prop}

\begin{proof}
By the proof of \cite[Proposition 2.16]{LS-dgg}, $W^J$ is
a lower order ideal in the left weak order. Thus $D$ preserves 
$\widehat{\Z[W^J]}$. Every
Bruhat cover $x\lessdot y$ with $x\in W^J$ and
$y\notin W^J$ has the form $y=xs_i$ for some $i\in J$: this follows from the right-handed descent version of Lemma \ref{L:diamond lemma}.
Such an exiting cover has coroot label $\alpha_i^\vee$.
Since $\pair{\alpha_i^\vee}{\La}=0$, it admits no
$\La$-hyperplane label. Hence every admissible
$\La$-path starting in $W^J$ remains in $W^J$.
Thus $c_z^w=0$ whenever $z\in W^J$ and $w\notin W^J$,
so $U$ also preserves $\widehat{\Z[W^J]}$.
Restricting Theorem~\ref{thm:main} proves the result.
\end{proof}

\begin{remark}\label{R:La0 dual filtered graph}
Taking $J=I_\fin$ and $\La=\La_0$ gives a
dual filtered graph on $W^-=W^{I_\fin}$ with
differential coefficient $r=\pair{\Kcen}{\La_0}=k_0=1$.
After the change of conventions in Appendix~\ref{SS:PP}, this level-one relation is the commutation relation of \cite{PP}.
In Section~\ref{sec:affine-type-A} we recover the M\"obius deformation of Young's lattice as $n\to\infty$ using affine type $A_{n-1}^{(1)}$,
and in Section~\ref{sec:shifted-mobius-young} we recover the M\"obius deformation of shifted Young's lattice
(Theorem~\ref{T:shifted limit}) using affine type $D_{n+1}^{(2)}$.
\end{remark}

\section{Enumerative consequences}
\label{S:count}
As observed by \cite{PP}, dual filtered graphs automatically produce enumerative identities involving ordered
set partitions and certain pairs of labeled paths in filtered graphs,
in the same kind of way that dual graded graphs yield Schensted identities involving permutations and pairs of chains in graded graphs. We restate these in our notation with the general differential coefficient $r$ incorporated.

Let $S(n,k)$ be the Stirling number of the second kind and let
$T(n,k)=k!S(n,k)$, which is the number of ordered set partitions, 
partitions of an $n$-set into
a sequence of $k$ blocks (nonempty subsets).

\begin{theorem} \label{thm:moments} (cf.\ \cite[Theorem 8.1]{PP})
Let $(\Gamma_1,\Gamma_2)$ be a dual filtered graph with differential coefficient $r$. Suppose $V$ has a unique element
$e\in V$ with $\rho(e)=0$ and suppose $D(e)=0$. Then for all $k,n\in \Z_{\ge0}$,
\begin{align}\label{E:DFG identity}
\braket{e^*}{D^nU^k}{e} = r^n T(n,k).
\end{align}
\end{theorem}
\begin{proof}
By induction on $k$, \eqref{E: dual filtered graph properties} gives $DU^k=U^kD+rk(U^{k-1}+U^k)$. Let
$a_{n,k}=\braket{e^*}{D^nU^k}{e}$. Since $D(e)=0$, we get $a_{n,k}=rk(a_{n-1,k-1}+a_{n-1,k})$ for $n\ge1$, and
$a_{0,k}=\delta_{k0}$ because $U$ strictly raises $\rho$. The numbers $r^nT(n,k)$ satisfy the same
recursion and initial values, because $T(n,k)=k\,(T(n-1,k-1)+T(n-1,k))$.
\end{proof}

\begin{example} The Kac-Moody dual filtered graph
$\Gamma_\La=(\Gamma_1(\La),\Gamma_2)$ satisfies the hypotheses of Theorem \ref{thm:moments}: the identity element $e$ is the unique element
of $W$ of length $0$, and $D(e)=0$ by Remark~\ref{R:KM down}.
\end{example}

The left hand side of \eqref{E:DFG identity} 
can be interpreted combinatorially as counting pairs of labeled paths.
Suppose a filtered graph $\Gamma$ has a unique element $e$ with $\rho(e)=0$.
For $x\in V$ and $k\in \Z_{\ge0}$ let $\Pi^\Gamma_x(k)$ be the set of labeled $k$-step $\Gamma$-paths from $e$ to $x$,
that is, pairs $(\xdot,C_\bullet)$ where $\xdot=(e=x_0\to x_1\to \dotsm \to x_k=x)$ is a $k$-step path 
from $e$ to $x$ in $\Gamma$ (that is, $(x_{i-1},x_i)\in E(\Gamma)$ for all $1\le i\le k$) and
$C_\bullet=(C_1,C_2,\dotsc,C_k)\in \Z_{\ge0}^k$ 
is such that $0 \le C_i < m_\Gamma(x_{i-1},x_i)$ for all $1\le i\le k$.
\footnote{For each path $\xdot$ the labels $C_\bullet$ range over a Cartesian product, which is very different
from the set of labeled paths given by $\La$-paths, 
where the height labels $t_\bullet$ on the sequence of Bruhat covers are constrained not only by upper bounds on edge labels, but also by the lex $\La$-chain condition which asserts that adjacent labeled covers must lex-decrease.} 
Thus
\begin{align}\label{E:f def}
    |\Pi^\Gamma_x(k)| = \sum_{\xdot} \prod_{i=1}^k m_\Gamma(x_{i-1},x_i),
\end{align}
summed over $k$-step paths $\xdot$ from $e$ to $x$.
The following enumerative result is reminiscent of the Robinson-Schensted bijection but with $r$-colored ordered set partitions instead of permutations.

\begin{corollary}\label{cor:moments}
With the hypotheses of Theorem \ref{thm:moments},
for all $n,k\geq0$,
the set $\bigsqcup_{x\in V} (\Pi^{\Gamma_1}_x(k) \times \Pi^{\Gamma_2}_x(n))$
has the same cardinality as the set of ordered set partitions of an $n$-set into $k$ blocks such that every element of the $n$-set is given one of $r$ colors.
\end{corollary}
\begin{proof} 
We have $\braket{e^*}{D^nU^k}{e}=\sum_{x\in V}|\Pi_x^{\Gamma_2}(n)|\,|\Pi_x^{\Gamma_1}(k)|$ by \eqref{E:f def}, since a term of $D^n(x)$ at $e$
is an $n$-step path from $e$ to $x$ in $\Gamma_2$. The Corollary follows from Theorem \ref{thm:moments}.
\end{proof}

Write $\Pi_x^{\Gamma}(\le n) = \bigsqcup_{k=0}^n \Pi_x^\Gamma(k)$, the set of labeled paths in $\Gamma$ from $e$ to $x$ that use at most $n$ steps.

\begin{corollary} With the hypotheses of Theorem \ref{thm:moments},
the cardinality of $\bigsqcup_{x\in V} (\Pi_x^{\Gamma_1}(\le n)\times \Pi_x^{\Gamma_2}(n))$
equals the number of ordered set partitions of $[n]$ into any number of blocks with each element of $[n]$ colored using the set $[r]$.
\end{corollary}
\begin{proof} Sum Corollary \ref{cor:moments} over $0\le k\le n$; an $n$-set has no partition into more than $n$ blocks.
\end{proof}

We now allow the steps in $\Gamma_1$ and $\Gamma_2$ to be interleaved.
For $a,b\in\Z_{\ge0}$ let $\mathrm{Osc}(a,b)$ be the set of \emph{labeled oscillating paths} from $e$ to $e$ with
$a$ up steps and $b$ down steps: sequences $e=x_0,x_1,\dotsc,x_{a+b}=e$ in $V$ in which each step is designated
up or down, with $a$ up steps and $b$ down steps in any order, such that
\begin{itemize}
\item if the $i$-th step is up then $(x_{i-1},x_i)\in E(\Gamma_1)$, and the step carries a label $C_i$ with $0\le C_i<m_{\Gamma_1}(x_{i-1},x_i)$;
\item if the $i$-th step is down then $(x_i,x_{i-1})\in E(\Gamma_2)$, and the step carries a label $C_i$ with $0\le C_i<m_{\Gamma_2}(x_i,x_{i-1})$.
\end{itemize}
Thus $|\mathrm{Osc}(a,b)|$ is the sum of $\braket{e^*}{w}{e}$ over the words $w$ in the operators $U$ and $D$ having $a$ letters $U$ and
$b$ letters $D$.

Let $S_{\ge2}(n,k)$ be the number of (unordered) set partitions of an $n$-set into $k$ blocks, each of size at least $2$.

\begin{theorem}\label{thm:oscillating} With the hypotheses of Theorem \ref{thm:moments}, for all $a,b\in\Z_{\ge0}$,
\begin{align}\label{E:oscillating}
|\mathrm{Osc}(a,b)| = r^b\, S_{\ge2}(a+b,a).
\end{align}
That is, $\mathrm{Osc}(a,b)$ has the same cardinality as the set of set partitions of $[a+b]$ into $a$ blocks of size at least $2$,
in which every element that is not the minimum of its block is given one of $r$ colors. In particular, for all $n\in\Z_{\ge0}$,
\begin{align}\label{E:oscillating sum}
\braket{e^*}{(D+U)^n}{e} = \sum_{k=0}^n r^{n-k} S_{\ge2}(n,k).
\end{align}
\end{theorem}
\begin{proof}
Write \eqref{E: dual filtered graph properties} as $DU=UD+r\,\id+r\,U$. Thus when $D$ is moved to the right past a $U$, there are three possibilities:
$D$ passes the $U$; or $D$ is absorbed and the $U$ is deleted, with coefficient $r$; or $D$ is absorbed and the $U$ is kept, with coefficient $r$.
If $D$ passes every $U$ then it reaches $e$ and gives $0$, since $D(e)=0$. Hence
\begin{align}\label{E:D absorbed}
D\,U^m(e)=\sum_{i=1}^m r\,(U^{m-1}+U^m)(e),
\end{align}
where the $i$-th summand comes from $D$ being absorbed by the $i$-th $U$, which is deleted in the first term and kept in the second.

Let $w$ be a word with $a$ letters $U$ and $b$ letters $D$. Number its letters $1,2,\dotsc,a+b$ in the order in which they act on $e$, that is, from right to left,
and label each $U$ by its number. Applying the letters one at a time and expanding by \eqref{E:D absorbed}, we write $w(e)$ as a sum over histories.
A history keeps track of the set $P$ of labels of the $U$'s that are present, starting with $P=\varnothing$. If the $i$-th letter is $U$ then $i$ is added to $P$.
If the $j$-th letter is $D$ then some $i\in P$ is chosen, a factor $r$ is acquired, and $i$ is either deleted from $P$ or kept.
A history ending with the set $P$ contributes $r^b\,U^{|P|}(e)$. Since $U$ strictly raises $\rho$, we have $\braket{e^*}{U^m}{e}=\delta_{m0}$.
Therefore $\braket{e^*}{w}{e}$ is $r^b$ times the number of histories for $w$ that end with $P=\varnothing$.

Given such a history, for each $i$ such that the $i$-th letter is $U$, form the block consisting of $i$ and all $j$ such that the $j$-th letter is a $D$ that chose $i$.
This is a set partition of $[a+b]$ into $a$ blocks. The minimum of each block is the label of its $U$, since a $U$ must be present to be chosen,
and each block has size at least $2$, since its $U$ is eventually deleted.
Conversely, let a set partition of $[a+b]$ into $a$ blocks of size at least $2$ be given. It arises from exactly one word and one history: the minima of the blocks are the positions of the letters $U$,
each remaining element $j$ is the position of a $D$ that chooses the minimum of the block of $j$, and this $U$ is deleted if $j$ is the maximum of its block and is kept otherwise.
Summing over all words $w$ with $a$ letters $U$ and $b$ letters $D$ proves \eqref{E:oscillating}. Summing over $a+b=n$ gives \eqref{E:oscillating sum}.
\end{proof}

\begin{example} Let $a=b=2$. For $w=DDUU$ the first two letters to act give $P=\{1,2\}$. The third must delete $1$ or $2$ and the fourth deletes the other.
The two histories correspond to the set partitions $13|24$ and $14|23$. For $w=DUDU$ the only history corresponds to $12|34$. The other words contribute $0$, so
$|\mathrm{Osc}(2,2)|=3r^2$.
\end{example}

\begin{remark}
The blocks in Theorem \ref{thm:oscillating} are unordered, while those in Corollary \ref{cor:moments} are ordered.
The latter counts only the oscillating paths whose up steps all precede their down steps, and its set partitions are of the set of down steps alone.

Blocks of size greater than $2$ come from the term $r\,U$ in \eqref{E: dual filtered graph properties}. For a dual graded graph
this term is absent, every block has size $2$, and $|\mathrm{Osc}(a,b)|$ is $r^a(2a-1)!!$ if $a=b$ and $0$ otherwise.
\end{remark}

\section{Affine type A and the M\"obius--Young limit}
\label{sec:affine-type-A}

In this section let $\fg$ be of type $A_{n-1}^{(1)}$ for $n\ge2$ so that $I=\Z/n\Z = \{0,1,2,\dotsc,n-1\}$ and $\La=\La_0$.
All coefficients of $\Kcen$ are $1$. By Proposition~\ref{P:parabolic-restriction}, the Kac-Moody dual filtered graph restricts to the subset $W^-$ of affine Grassmannian elements.
There is a bijection $W^-\cong \cC_n$ of $W^-$ with the set of $n$-cores $\cC_n$ \cite[Prop. 8.9]{LLMS}.
We describe the up and down operators $U_n$ and $D_n$ on $\widehat{\Z[\cC_n]}$
using the strong and weak orders on cores.
By Prop. \ref{P:parabolic-restriction} and Remark \ref{R:La0 dual filtered graph}
they satisfy
\[
D_nU_n-U_nD_n=\id+U_n.
\]
We show that the corresponding graphs stabilize as $n\to\infty$ to the M\"obius--Young dual filtered graph of Patrias and Pylyavskyy \cite[\S 4.2]{PP}, whose vertices are partitions.

\subsection{Affine permutations and cores}
\subsubsection{Affine permutations}

For the combinatorics relevant for this section refer to \cite{LLMS}. By \cite[\S 3.6]{Lus}
the affine Weyl group $W$ is isomorphic to the group of affine permutations $\tS_n$,
the permutations $w$ of $\Z$ that are $n$-periodic ($w(i+n)=w(i)+n$ for all $i\in \Z$) and
shift-neutral ($\sum_{i=1}^n (w(i)-i)=0$). By $n$-periodicity $w\in \tS_n$ is uniquely specified by its \emph{window}, the sequence $(w(1),w(2),\dotsc,w(n))$.

The simple reflection $s_i$ for $0\le i\le n-1$ is 
the element of $\tS_n$ that exchanges $i$ and $i+1$ and leaves fixed other congruence classes modulo $n$.
For $i, j\in \Z$ with $j-i\notin n\Z$ let $t_{i,j}\in \tS_n$ be the element that exchanges $i$ and $j$
and leaves fixed the other congruence classes. The $t_{i,j}$ are the reflections in $\tS_n$.
We have $t_{i,j} = t_{i+kn,j+kn}$ for $k\in \Z$.

$S_n$ embeds as a subgroup of $\tS_n$ by extending by $n$-periodicity.
Let $\tS_n^-$ be the minimal length coset representatives in $\tS_n/S_n$.
These are precisely the affine permutations with increasing window.

\subsubsection{Edge sequences, partitions, and cores}
We may regard a partition $\gamma$ as a set of cells $\{(i,j)\in \Z_{>0}^2\mid 1\le j\le \gamma_i\}$. The \emph{content} of a cell $(i,j)\in \Z_{>0}^2$ is $j-i$.
We use French notation throughout: rows are numbered from bottom to top and columns from left to right. 

Given a partition $\gamma$,
consider the sequence of south and east steps going from northwest to southeast that trace the edge of the
French diagram of the partition $\gamma$; see Figure \ref{F:strong cover 5-cores}(a).
This data is a function $\es_\gamma:\Z\to\{0,1\}$ called the \emph{edge sequence of $\gamma$} \cite{vL}, where
$\es_\gamma(i)=0$ (resp. $1$) if the $i$-th step goes to the south (resp. east), with indexing normalized so that as $i\in\Z$ increases, one travels to the southeast and the main diagonal separates the $0$-th and first step. 
\begin{remark}\label{R:edge sequence}
The function $\es_\gamma$ has the famous characterization (which is equivalent to \cite[(I.1.7)]{Mac} after index-shifting) that $\es_\gamma^{-1}(1) = \{j-\gamma^\top_j\mid j\ge1\}$
and $\es_\gamma^{-1}(0) = \{\gamma_j-j+1\mid j\ge1\}$,
where $\gamma^\top$ is the conjugate (transpose) of $\gamma$.
\end{remark}

\begin{example} For $\gamma=(8,4,4,1,1,1,1)$ we have $\gamma^\top=(7,3,3,3,1,1,1,1)$
and $\es_\gamma^{-1}(1)$ is the bottom sequence of integers below. See also Figure \ref{F:strong cover 5-cores}(a).
\[
\begin{array}{ccccccccccc}
    1&2&3&4&5&6&7&8&9&10&\dotsm \\
    7&3&3&3&1&1&1&1&0&0&\dotsm \\ \hline
    -6&-1&0&1&4&5&6&7&9&10&\dotsm 
\end{array}
\]
\end{example}

The group $\tS_n$ acts on $\Z$ by definition. Therefore it acts on the set of partitions $\bY$ by
acting on the domain $\Z$ of their edge sequences: for $w\in \tS_n$ and $\gamma\in\bY$, $w\gamma\in\bY$ is defined by $\es_{w\gamma} = \es_\gamma \circ w^{-1}$ \cite{vL}. Explicitly this action is as follows.

For $\gamma\in\bY$, a cell $s\notin\gamma$ is \emph{$\gamma$-addable} if $\gamma\cup\{s\}$ is a partition, and a cell $s\in\gamma$ is \emph{$\gamma$-removable} if $\gamma\setminus\{s\}$ is a partition.
In terms of edge sequences, there is a $\gamma$-addable (resp. $\gamma$-removable) cell $s$ of content $c$
if and only if $(\es_\gamma(c),\es_\gamma(c+1))=(0,1)$ (resp. $(1,0)$). 
The content $c$ diagonal has neither a $\gamma$-addable nor $\gamma$-removable cell if and only if
$(\es_\gamma(c),\es_\gamma(c+1))$ is $(0,0)$ or $(1,1)$. Say a cell has residue $i$ if its content
is congruent to $i$ modulo $n$. By definition $s_i\in \tS_n$
acts on $\gamma$ by swapping the $(i+kn)$-th and $(i+1+kn)$-th bits for all $k$,
which means simultaneously adding to $\gamma$ every $\gamma$-addable cell of residue $i$ 
and removing from $\gamma$ every $\gamma$-removable cell of residue $i$.

One may show that $\tS_n\varnothing=\cC_n$ \cite[Prop. 8.9]{LLMS}.
Since $S_n$ is the stabilizer of $\varnothing$ there are induced canonical bijections
$\tS_n^-\cong \tS_n/S_n\cong \cC_n$. We denote the bijection $\cC_n\to \tS_n^-$ by $\gamma\mapsto w_\gamma$.

For a set $S$ of integers with a smallest element, say $x\in S$ is 
\emph{leading} if $x = \min \{ y\in S\mid y\equiv x\pmod n\}$.

\begin{lemma} \label{L:window from core} 
For $\gamma\in \cC_n$ 
the window of $w_\gamma$ is the increasing sequence of leading elements
in the set $\{j-\gamma^\top_j\mid j\ge1\}$ of horizontal edge labels of $\gamma$.
\end{lemma}
\begin{proof}
By Remark \ref{R:edge sequence} the set $S$ of horizontal edges of $\es_\gamma$
is $\{1-\gamma^\top_1,2-\gamma^\top_2,\dotsc\}$.
By definition $\es_\gamma = \es_{\varnothing} \circ w_\gamma^{-1}$.
On the other hand $S =\es_\gamma^{-1}(1) = w_\gamma(\Z_{>0})$. 
By periodicity and the increasing window property for $w_\gamma\in \tS_n^-$,
$(w_\gamma(1),\dotsc,w_\gamma(n))$ is increasing and each is a leading element in $S$.
\end{proof}

The strong Bruhat order on $\tS_n^-$ corresponds to containment of cores \cite{MM} \cite[Prop. 9.3]{LLMS}.
We write $\gamma\lessdot\eta$ for the covering relation in Bruhat order.
We write $\gamma \prec\eta$ if $\gamma\lessdot\eta$ and $\eta=s_i\gamma$ for some $i\in I$.
This is the covering relation for the weak order on $\cC_n$.

\subsection{Marked strong covers}
Using the \cite{LLMS} description of marked strong covers, we give a rule for reading the $\La_0$-hyperplane of a marked strong cover, and its position in the lex order,
directly from the source core and the marked ribbon. 

A \emph{ribbon} is a rookwise-connected skew shape (difference of partition diagrams) whose cells have distinct contents.
The \emph{head} of a ribbon is its southeastmost (maximum content) cell.

Let $\gamma\lessdot \eta$ be a strong cover in $\cC_n$. Let $\beta^\vee$ be the right reflection coroot of the cover $w_\gamma\lessdot w_\eta$ and $m=\pair{\beta^\vee}{\La_0}$. 
By \cite[Remark 2.4, Proposition~9.5]{LLMS} the following hold. The skew diagram $\eta/\gamma$ is the union $\bigsqcup_{0\le s<m} R_s$ of $m$ connected components $R_s$ which are ribbons that are translates of each other. They are labeled in increasing order from northwest to southeast: $\cont(\hed(R_{s+1}))=n+\cont(\hed(R_s))$ for all $0\le s<m-1$. According to \cite{LLMS} a marked cover of cores consists of a cover
$\gamma\lessdot \eta$ of cores together with a choice $R_s$ of ribbon component (mark the component $R_s$).
This is equivalent to a $\La_0$-hyperplane of the form $(\beta^\vee,s)$ for $0\le s< m=\pair{\beta^\vee}{\La_0}$. By \cite{LLMS} this is also equivalent to giving a pair of indices $i<j$ with $w_\eta=w_\gamma t_{i,j}$ where $i\le 0 < j$. Let $(i_s,j_s)$ be the indices corresponding to the component $R_s$:
by the translate property $(i_s,j_s)=(i_0+sn,j_0+sn)$ for $0\le s<m$.

Let $(b_1,\dotsc,b_n)$ be the window of $w_\gamma$.
Let $L_s$ (resp. $H_s$) be the minimum (resp. maximum) content among cells of $R_s$.
Let $p,q\in \{1,2,\dotsc,n\}$ be such that $b_p\equiv L_s \pmod n$ and
$b_q \equiv H_s+1 \pmod n$. Note that $p$ and $q$ are independent of $s$.

\begin{lemma}\label{L:marking positions}
We have
\[
(i_s,j_s)=\bigl(p-mn+sn,q+sn\bigr),
\]
$L_s=b_p+(s-m)n$ and $H_s+1=b_q+sn$.
\end{lemma}

\begin{proof} By the translate property it is enough to prove the formula for $s=0$.
We write $(i,j,L,H)$, dropping the subscript $0$.
By \cite[Propositions~9.5 and~9.7]{LLMS},
$i= w_\gamma^{-1}(L)$ and $j= w_\gamma^{-1}(H+1)$ satisfy $i\le 0<j$ and $w_\eta = w_\gamma t_{i,j}$.
Let $k\in \Z$ be such that $L = b_p + kn$. By periodicity and the definition of window $i = w_\gamma^{-1}(L)=kn + w_\gamma^{-1}(b_p)=kn+p$. That is, $i\equiv p \pmod n$. Similarly $j\equiv q\pmod n$. The $m$ markings correspond exactly to the translates $(i_0+sn,j_0+sn)$ with $i_0+sn\le 0<j_0+sn$, so this holds for $0\le s\le m-1$ and fails for $s=-1$ and $s=m$. Thus $1\le j_0\le n$ and $1-n\le i_{m-1}\le 0$, and since $p,q\in \{1,2,\dotsc,n\}$ we get $j_0=q$ and $i_{m-1}=p-n$.
Therefore $i_0=p-mn$ as required.
\end{proof}

\begin{definition}\label{D:marking type}
To a marked strong cover we attach the data $(s,m,p,q)$, all read off from the source core $\gamma$ and the
marked ribbon as in Lemma~\ref{L:marking positions}.
\end{definition}

\begin{lemma}\label{L:type minus}
Let $\gamma\lessdot\eta$ be a strong cover of $n$-cores and $\beta^\vee$ the right reflection coroot of
the cover $w_\gamma\lessdot w_\eta$. Then we have $p>q$, so $1\le q\le n-1$, and
\[
\beta^\vee=m\Kcen-(\alpha_q^\vee+\alpha_{q+1}^\vee+\cdots+\alpha_{p-1}^\vee).
\]
In particular, letting $\beta^\vee = \sum_{\ell\in I} c_\ell \alpha_\ell^\vee$ we have
$c_0=m$, $c_r=m-1$ for $q\le r<p$, and $c_r=m$ for the other $r$ with $1\le r\le n-1$.
\end{lemma}

\begin{proof}
We have $p\neq q$, since $i_0\not\equiv j_0\pmod n$. Right multiplication by $t_{p-mn,q}$ exchanges the values in
positions $p-mn+sn$ and $q+sn$ for all $s\in\Z$. Since $w_\gamma(r+sn)=b_r+sn$, this gives
\[
w_\eta(q)=w_\gamma(p-mn)=b_p-mn,\qquad w_\eta(p)=w_\gamma(q+mn)=b_q+mn .
\]
If $p<q$, then $b_p<b_q$, so $w_\eta(p)>w_\eta(q)$ and the window of $w_\eta$ is not increasing, contradicting
$w_\eta\in \tS_n^-$. Hence $p>q$. The coroot of the reflection $t_{i,j}$ with $i<j$ is
$\sum_{u=i}^{j-1}\alpha_{\bar u}^\vee$, where $\bar u$ is the residue of $u$ modulo $n$; here $i=p-mn$ and $j=q$. The interval $[p-mn,p-1]$ contains $m$ complete periods of residues, and removing
$[q,p-1]$ from it leaves $[p-mn,q-1]$. Therefore
\[
\beta^\vee=\sum_{u=p-mn}^{q-1}\alpha_{\bar u}^\vee=\sum_{u=p-mn}^{p-1}\alpha_{\bar u}^\vee-\sum_{u=q}^{p-1}\alpha_u^\vee
=m\Kcen-(\alpha_q^\vee+\cdots+\alpha_{p-1}^\vee).\qedhere
\]
\end{proof}

The marking of the component $R_s$ is labeled by the $\La_0$-hyperplane $h=(\beta^\vee,s)$. This is a
$\La_0$-hyperplane, because $0\le s<m=c_0=\pair{\beta^\vee}{\La_0}$ by Lemma~\ref{L:type minus}. For a
fixed cover, $s\mapsto(\beta^\vee,s)$ is a bijection from the $m$ markings of the cover onto its admissible
labels, the $\La_0$-hyperplanes with coroot $\beta^\vee$ (see Example~\ref{X:cover}). Consequently,
$\La_0$-paths along a saturated chain of strong covers of $n$-cores correspond bijectively to chains of marked strong covers
whose hyperplanes lex decrease.

\begin{prop}\label{P:Lambda0 order on markings}
Let $h=(\beta^\vee,s)$ and $h'=(\beta'^\vee,s')$ be the $\La_0$-hyperplanes of two marked strong covers of $n$-cores,
possibly with different source cores, with data $(s,m,p,q)$ and $(s',m',p',q')$. Then $h>_\lex h'$ if and only if
\begin{enumerate}
\item $s/m>s'/m'$; or
\item $s/m=s'/m'$ and $(q,m,-p)>_\lex(q',m',-p')$; that is, the larger $q$ wins, then the larger $m$, then the
smaller $p$.
\end{enumerate}
\end{prop}

\begin{proof}
By the definition of the lex order, $h$ is compared through its key $\frac1{c_0}(s,c_0,c_1,\dots,c_{n-1})$.
By Lemma~\ref{L:type minus} this key is $(s/m,\,1,\,1-x_1,\dots,1-x_{n-1})$, where $x_r=\chi(q\le r<p)/m$. Define
$x'$ in the same way from $(m',p',q')$. So $h>_\lex h'$ if and only if $s/m>s'/m'$, or $s/m=s'/m'$ and
$x<_\lex x'$. The vector $x$ is $0$ in positions $r<q$, equals $1/m$ in positions $q\le r<p$, and is $0$ in
positions $r\ge p$. Hence, if $q\ne q'$, the first position where $x$ and $x'$ differ is $\min(q,q')$, and the
cover with the larger $q$ has the smaller entry there. If $q=q'$ and $m\ne m'$, it is position $q$, and the
larger $m$ has the smaller entry. If $q=q'$, $m=m'$ and $p\ne p'$, it is position $\min(p,p')$, and the smaller
$p$ has the smaller entry. This gives (1) and (2). Finally, if $s/m=s'/m'$ and $(q,m,p)=(q',m',p')$, then $s=s'$
and $\beta^\vee=\beta'^\vee$ by Lemma~\ref{L:type minus}, so $h=h'$.
\end{proof}

\begin{example}\label{X:strong cover 5-cores} We consider the strong cover 
defined by the strong covering relation of $5$-cores $\gamma\lessdot\eta$ 
where $\gamma=(8,4,4,1,1,1,1)$ and $\eta=(8,6,5,3,2,1,1)$. 
See Figure \ref{F:strong cover 5-cores}.

\begin{figure}[ht]
\centering
\begin{tikzpicture}[x=0.9cm,y=0.9cm,
  cellfill/.style={draw=black!70,fill=white,line width=0.4pt},
  ctext/.style={font=\scriptsize},
  hedge/.style={line width=1.1pt,black},
  vedge/.style={line width=1.1pt,black},
  hlab/.style={font=\scriptsize,text=blue!60!black,anchor=south,inner sep=0pt,yshift=1.5pt},
  vlab/.style={font=\scriptsize,text=red!60!black,anchor=west,inner sep=0pt,xshift=2pt},
  bmark/.style={draw=blue!60!black,inner sep=1pt,rounded corners=1pt},
  headbox/.style={draw=black,line width=1.3pt},
  riblab/.style={font=\small}]
\draw[cellfill] (0,0) rectangle (1,1); \node[ctext] at (0.5,0.5) {$0$};
\draw[cellfill] (1,0) rectangle (2,1); \node[ctext] at (1.5,0.5) {$1$};
\draw[cellfill] (2,0) rectangle (3,1); \node[ctext] at (2.5,0.5) {$2$};
\draw[cellfill] (3,0) rectangle (4,1); \node[ctext] at (3.5,0.5) {$3$};
\draw[cellfill] (4,0) rectangle (5,1); \node[ctext] at (4.5,0.5) {$4$};
\draw[cellfill] (5,0) rectangle (6,1); \node[ctext] at (5.5,0.5) {$5$};
\draw[cellfill] (6,0) rectangle (7,1); \node[ctext] at (6.5,0.5) {$6$};
\draw[cellfill] (7,0) rectangle (8,1); \node[ctext] at (7.5,0.5) {$7$};
\draw[cellfill] (0,1) rectangle (1,2); \node[ctext] at (0.5,1.5) {$-1$};
\draw[cellfill] (1,1) rectangle (2,2); \node[ctext] at (1.5,1.5) {$0$};
\draw[cellfill] (2,1) rectangle (3,2); \node[ctext] at (2.5,1.5) {$1$};
\draw[cellfill] (3,1) rectangle (4,2); \node[ctext] at (3.5,1.5) {$2$};
\draw[cellfill] (0,2) rectangle (1,3); \node[ctext] at (0.5,2.5) {$-2$};
\draw[cellfill] (1,2) rectangle (2,3); \node[ctext] at (1.5,2.5) {$-1$};
\draw[cellfill] (2,2) rectangle (3,3); \node[ctext] at (2.5,2.5) {$0$};
\draw[cellfill] (3,2) rectangle (4,3); \node[ctext] at (3.5,2.5) {$1$};
\draw[cellfill] (0,3) rectangle (1,4); \node[ctext] at (0.5,3.5) {$-3$};
\draw[cellfill] (0,4) rectangle (1,5); \node[ctext] at (0.5,4.5) {$-4$};
\draw[cellfill] (0,5) rectangle (1,6); \node[ctext] at (0.5,5.5) {$-5$};
\draw[cellfill] (0,6) rectangle (1,7); \node[ctext] at (0.5,6.5) {$-6$};
\draw[hedge] (0,7)--(1,7); \node[hlab,bmark] at (0.5,7) {$-6$};
\draw[hedge] (1,3)--(2,3); \node[hlab] at (1.5,3) {$-1$};
\draw[hedge] (2,3)--(3,3); \node[hlab,bmark] at (2.5,3) {$0$};
\draw[hedge] (3,3)--(4,3); \node[hlab,bmark] at (3.5,3) {$1$};
\draw[hedge] (4,1)--(5,1); \node[hlab] at (4.5,1) {$4$};
\draw[hedge] (5,1)--(6,1); \node[hlab] at (5.5,1) {$5$};
\draw[hedge] (6,1)--(7,1); \node[hlab] at (6.5,1) {$6$};
\draw[hedge] (7,1)--(8,1); \node[hlab,bmark] at (7.5,1) {$7$};
\draw[hedge] (8,0)--(9,0); \node[hlab] at (8.5,0) {$9$};
\draw[hedge] (9,0)--(10,0); \node[hlab] at (9.5,0) {$10$};
\draw[hedge] (10,0)--(11,0); \node[hlab] at (10.5,0) {$11$};
\draw[hedge] (11,0)--(12,0); \node[hlab] at (11.5,0) {$12$};
\draw[hedge] (12,0)--(13,0); \node[hlab,bmark] at (12.5,0) {$13$};
\draw[vedge] (8,0)--(8,1); \node[vlab] at (8,0.5) {$8$};
\draw[vedge] (4,1)--(4,2); \node[vlab] at (4,1.5) {$3$};
\draw[vedge] (4,2)--(4,3); \node[vlab] at (4,2.5) {$2$};
\draw[vedge] (1,3)--(1,4); \node[vlab] at (1,3.5) {$-2$};
\draw[vedge] (1,4)--(1,5); \node[vlab] at (1,4.5) {$-3$};
\draw[vedge] (1,5)--(1,6); \node[vlab] at (1,5.5) {$-4$};
\draw[vedge] (1,6)--(1,7); \node[vlab] at (1,6.5) {$-5$};
\draw[vedge] (0,7)--(0,8); \node[vlab] at (0,7.5) {$-7$};
\draw[->,gray] (0,0)--(13.6,0); \draw[->,gray] (0,0)--(0,8.6);
\end{tikzpicture}

\smallskip
(a) $\gamma$, with contents and boundary step labels, with the $b_i$ boxed

\bigskip
\begin{tikzpicture}[x=0.7cm,y=0.7cm,
  cellfill/.style={draw=black!70,fill=white,line width=0.4pt},
  ctext/.style={font=\scriptsize},
  hedge/.style={line width=1.1pt,black},
  vedge/.style={line width=1.1pt,black},
  hlab/.style={font=\scriptsize,text=blue!60!black,anchor=south,inner sep=0pt,yshift=1.5pt},
  vlab/.style={font=\scriptsize,text=red!60!black,anchor=west,inner sep=0pt,xshift=2pt},
  bmark/.style={draw=blue!60!black,inner sep=1pt,rounded corners=1pt},
  headbox/.style={draw=black,line width=1.3pt},
  riblab/.style={font=\small}]
\draw[cellfill,fill=gray!18] (0,0) rectangle (1,1);
\draw[cellfill,fill=gray!18] (1,0) rectangle (2,1);
\draw[cellfill,fill=gray!18] (2,0) rectangle (3,1);
\draw[cellfill,fill=gray!18] (3,0) rectangle (4,1);
\draw[cellfill,fill=gray!18] (4,0) rectangle (5,1);
\draw[cellfill,fill=gray!18] (5,0) rectangle (6,1);
\draw[cellfill,fill=gray!18] (6,0) rectangle (7,1);
\draw[cellfill,fill=gray!18] (7,0) rectangle (8,1);
\draw[cellfill,fill=gray!18] (0,1) rectangle (1,2);
\draw[cellfill,fill=gray!18] (1,1) rectangle (2,2);
\draw[cellfill,fill=gray!18] (2,1) rectangle (3,2);
\draw[cellfill,fill=gray!18] (3,1) rectangle (4,2);
\draw[cellfill,fill=gray!18] (0,2) rectangle (1,3);
\draw[cellfill,fill=gray!18] (1,2) rectangle (2,3);
\draw[cellfill,fill=gray!18] (2,2) rectangle (3,3);
\draw[cellfill,fill=gray!18] (3,2) rectangle (4,3);
\draw[cellfill,fill=gray!18] (0,3) rectangle (1,4);
\draw[cellfill,fill=gray!18] (0,4) rectangle (1,5);
\draw[cellfill,fill=gray!18] (0,5) rectangle (1,6);
\draw[cellfill,fill=gray!18] (0,6) rectangle (1,7);
\draw[cellfill,fill=orange!45] (1,3) rectangle (2,4); \node[ctext] at (1.5,3.5) {$-2$};
\draw[cellfill,fill=orange!45] (2,3) rectangle (3,4); \node[ctext] at (2.5,3.5) {$-1$};
\draw[cellfill,fill=orange!45] (1,4) rectangle (2,5); \node[ctext] at (1.5,4.5) {$-3$};
\draw[headbox] (2.08,3.08) rectangle (2.92,3.92);
\node[riblab] at (2.5,4.5) {$R_{0}$};
\draw[cellfill,fill=cyan!35] (4,1) rectangle (5,2); \node[ctext] at (4.5,1.5) {$3$};
\draw[cellfill,fill=cyan!35] (5,1) rectangle (6,2); \node[ctext] at (5.5,1.5) {$4$};
\draw[cellfill,fill=cyan!35] (4,2) rectangle (5,3); \node[ctext] at (4.5,2.5) {$2$};
\draw[headbox] (5.08,1.08) rectangle (5.92,1.92);
\node[riblab] at (5.5,2.5) {$R_{1}$};
\draw[->,gray] (0,0)--(9,0); \draw[->,gray] (0,0)--(0,7.8);
\end{tikzpicture}

\smallskip
(b) $\eta$, with $\gamma$ shaded gray, ribbons $R_0,R_1$ colored, and heads boxed
\caption{The strong cover $\gamma\lessdot\eta$ of Example~\ref{X:strong cover 5-cores}. In (b), contents are shown
in the ribbon cells.}
\label{F:strong cover 5-cores}
\end{figure}
Elements of $\tS_n$ are specified by windows. Reading the steps $b_i$, which are boxed in the edge sequence diagram, we get $(b_1,\dots,b_5)=(-6,0,1,7,13)=w_\gamma$. $w_\eta=(-6,-3,1,10,13)$ is determined similarly.
The diagram $\eta/\gamma$ consists of $m=2$ ribbons $R_0$ and $R_1$ of size $3$.
Working with $R_0$ we have $L=-3$ and $H=-1$, and $L$ and $H+1$ are congruent to $7=b_4$ and
$0=b_2$, so $p=4$ and $q=2$. Therefore $(i_0,j_0)=(p-mn,q)=(-6,2)$.
The data of Definition~\ref{D:marking type} are $(s,m,p,q)=(0,2,4,2)$ for $R_0$ and $(1,2,4,2)$ for $R_1$.

The coroot of the cover is
$\beta^\vee=\sum_{u=-6}^{1}\alpha_{\bar u}^\vee=2\Kcen-(\alpha_2^\vee+\alpha_3^\vee)$
so $c_{w_\gamma}^{w_\eta}=\pair{\beta^\vee}{\La_0}=2$. The markings of $R_0$ and $R_1$ correspond to the $\La_0$-hyperplanes $(\beta^\vee,0)$ and $(\beta^\vee,1)$, with lex keys
$(0,1,1,\tfrac12,\tfrac12,1)$ and $(\tfrac12,1,1,\tfrac12,\tfrac12,1)$.
\end{example}

Call a chain of marked strong covers in $\cC_n$ a \emph{$\La_0$-path} if its $\La_0$-hyperplanes strictly decrease, as
determined by Proposition~\ref{P:Lambda0 order on markings}. By the bijection above, $c_{w_\gamma}^{w_\eta}$ is
the number of $\La_0$-paths from $\gamma$ to $\eta$.

\begin{remark}\label{R:markings and strong strips}
\begin{enumerate}
\item The leading statistic $s/m$ is the relative position of the marked ribbon among its $m$ translates. Along a $\La_0$-path it weakly decreases.
\item In the position encoding of \cite{LLMS}, $j_s=q+sn$, so comparing the positions $j_s$ amounts to comparing $(s,q)$. This agrees
with the proposition when the values of $m$ agree (so that comparing $s/m$ amounts to comparing $s$) and the $(s,q)$ differ, which is typical for large $n$, but not in
general.
\item The comparison of $m$ in Proposition~\ref{P:Lambda0 order on markings} cannot be omitted: the triple
$(s/m,q,p)$ does not determine the hyperplane. For $n=2$, the
chain $\varnothing\lessdot(1)\lessdot(2,1)$, with the second cover marked by its component of index $0$, has data
$(s,m,p,q)=(0,1,2,1)$ and then $(0,2,2,1)$. The two covers have the same $(s/m,q,p)$ but different
hyperplanes, which only $m$ distinguishes; the larger $m$ wins, so the marked chain is not a $\La_0$-path.
\item The $\La_0$-path decreasing condition is not a strong strip condition in the sense of \cite{LLMS}. In the limit, strong strips become horizontal strips, whereas the $\La_0$-paths 
become rook strips.
\end{enumerate}
\end{remark}

\subsection{Strong and weak operators}
Counting $\La_0$-paths as above, we have
\[
U_n(\gamma)=
\sum_{\substack{\eta\in\cC_n\\
                \gamma\subsetneq\eta}}
c_{w_\gamma}^{\,w_\eta}\,\eta.
\]

Let $R_n(\gamma)$ be the set of residues of the $\gamma$-removable cells. For $i\in R_n(\gamma)$, let $\gamma^{(i)}$ be the core obtained by removing all
$\gamma$-removable cells of residue $i$. That is, $\gamma^{(i)} = s_i \gamma \prec \gamma$
\cite[\S 8.2]{LLMS}. 
Since $k_i=1$ for all $i\in I$ in type $A_{n-1}^{(1)}$, we have
\begin{equation}
\label{eq:core-weak-down}
D_n(\gamma)=
\sum_{i\in R_n(\gamma)}\gamma^{(i)}
+
|R_n(\gamma)|\,\gamma.
\end{equation}

For $1\le k\le n-1$ let $\bY_{n,k}$ denote the subposet of $(\bY,\subseteq)$
of partitions contained in the $k\times (n-k)$ rectangular partition.
Let $\cC_{n,k}$ be the subposet of $(\cC_n,\preceq)$
restricted to the elements of $\bY_{n,k}$. 
Let $\bY_n$ be the set of partitions $\nu$ with $\nu_1+\nu_1^\top\le n$.
Observe that $(\bY_n,\subseteq) = \bigcup_{k=1}^{n-1} (\bY_{n,k},\subseteq)$.

\begin{lemma}\label{L:small posets}
$(\cC_{n,k},\preceq)$ and $(\bY_{n,k},\subseteq)$
are the same poset for all $1\le k\le n-1$.

In particular $\bY_n$ consists of $n$-cores
and the $\bY$-poset and $\cC_n$-poset structure on $\bY_n$ are the same.
\end{lemma}
\begin{proof} The box $(1,1)$ in any partition in $\bY_{n,k}$
has hook strictly less than $n$. It follows that $\cC_{n,k}=\bY_{n,k}$.
Let $\gamma\in\bY_{n,k}$. Its cells inside the box have contents in the interval $[1-k,n-k-1]$ of $n-1$
consecutive integers, while its addable cells have contents in $[-k,n-k]$, and only those of content $-k$ or
$n-k$ lie outside the box. So two distinct $\gamma$-addable cells of the same residue must have contents
$-k$ and $n-k$, one of them outside the box. Hence if $s_i\gamma\succ\gamma$ with $s_i\gamma\in\bY_{n,k}$, then
$s_i$ adds a single cell. Conversely, if $\gamma\cup\{x\}\in\bY_{n,k}$ for a $\gamma$-addable cell $x$ of
residue $i$, then the content of $x$ lies in $[1-k,n-k-1]$, so no other $\gamma$-addable or
$\gamma$-removable cell has residue $i$, and $s_i\gamma=\gamma\cup\{x\}$. So the covers of
$(\cC_{n,k},\preceq)$ and of $(\bY_{n,k},\subseteq)$ agree.
Since the strong order on $\cC_n$ is containment and every partition in $\bY_{n,k}$ is an $n$-core, a strong cover between elements of $\bY_{n,k}$ also adds a single box.
The Lemma follows.
\end{proof}

Given partitions $\mu\supset\la$, the skew shape $\mu/\lambda$ (difference of partition diagrams) is a \emph{rook strip} if no two of its cells lie in the same row or the same column.

\begin{theorem}[Stable type A limit]
\label{thm:stable-type-A}
For partitions $\la,\mu$, the matrix entries $\braket{\mu^*}{U_n}{\la}$ and $\braket{\mu^*}{D_n}{\la}$ are independent of $n$ for $n>\max(|\la|,|\mu|)$ and $U_n$ and $D_n$ stabilize coefficientwise to
\begin{align*}
U_\infty(\lambda)
&=
\sum_{\substack{\mu\supsetneq\lambda\\
                 \mu/\lambda\text{ is a rook strip}}}
\mu,\\
D_\infty(\lambda)
&=
|\la^-| \la + \sum_{\mu\in\la^-}  \mu,
\end{align*}
where $\la^-$ is the set of cocovers of $\la$ in the poset $(\bY,\subseteq)$.
\end{theorem}
\begin{proof} Let $\la,\mu,n$ be as in the hypotheses. Then $\la,\mu\in \bY_n$, so both are $n$-cores.
The entry $\braket{\mu^*}{U_n}{\la}$ is $0$ for all such $n$ unless $\la\subsetneq\mu$, so assume this. Then
$\mu\ne\varnothing$; let $k\ge1$ be the number of rows of $\mu$. Since $\mu_1+k-1\le|\mu|<n$, every partition $\gamma$ with
$\la\subseteq\gamma\subseteq\mu$ lies in $\bY_{n,k}$, so by Lemma~\ref{L:small posets} it is an $n$-core and each
strong cover between such partitions adds one cell. Its ribbon is that cell, so $m=1$ and $s=0$.

For $\gamma\in\bY_{n,k}$, the $n$ boundary steps of $\gamma$ inside the $k\times(n-k)$ box have the consecutive labels
$1-k,\dots,n-k$, one in each residue class. The other horizontal steps have labels $j>n-k$ and the other vertical
steps have labels at most $-k$. Hence $b_j=j-\gamma^\top_j$ for $1\le j\le n-k$, and $b_{n+1-i}=\gamma_i-i+1+n$
for $1\le i\le k$. If the cover adds the cell $(r,c)$, then $\gamma_r=c-1$ and $\gamma^\top_c=r-1$, so
$L=H=c-r$ is the label of the vertical step in row $r$ and $H+1$ is the label of the horizontal step in column
$c$. Thus $(s,m,p,q)=(0,1,n+1-r,c)$, and by Proposition~\ref{P:Lambda0 order on markings} the hyperplane of the
cover adding $(r,c)$ is larger than that of the cover adding $(r',c')$ if and only if $(c,r)>_\lex(c',r')$.

So a $\La_0$-path from $\la$ to $\mu$ adds the cells of $\mu/\la$ in lexicographically decreasing order of
$(c,r)$. Two of these cells cannot share a column, since the later one would lie below the earlier one in that
column. So the columns strictly decrease. A later cell cannot lie weakly below and weakly left of an earlier one, so
the rows strictly increase, and $\mu/\la$ is a rook strip. Conversely, if $\mu/\la$ is a rook strip, then each of its
cells is addable to $\la$ (the cells directly below it and directly left of it lie in $\mu$ but not in
$\mu/\la$). So they can be added in any order, and the order of decreasing column is the unique $\La_0$-path. Hence $c_{w_\la}^{w_\mu}=\chi(\mu/\la\text{ is a rook strip})$, which
gives $U_\infty$.

Finally, the contents of the cells of $\la\in\bY_n$ lie in an interval of fewer than $n$ integers, so distinct
removable cells have distinct residues. Then $\la^{(i)}$ removes one cell, $\{\la^{(i)}\}=\la^-$ and
$|R_n(\la)|=|\la^-|$, so \eqref{eq:core-weak-down} gives $D_\infty$.
\end{proof}

\begin{corollary}
    Take $\La=\La_0$ in affine type $A_{n-1}^{(1)}$. The restriction of $(\Gamma_1(\La_0), \Gamma_2(\Kcen))$ to $W^-$, identified with $n$-cores, forms a dual filtered graph with $r=1$ and the graphs stabilize coefficientwise as $n\to\infty$ to the M\"obius--Young dual filtered graph (the M\"obius deformation of Young's lattice) \cite{PP}.
\end{corollary}

\section{The shifted M\"obius--Young limit}
\label{sec:shifted-mobius-young}
We work with the twisted affine root system $D_{n+1}^{(2)}$ for $n\ge2$, the type dual to $C_n^{(1)}$.
These dual root systems share the same affine Weyl group.

Let $W_n$ be the affine Weyl group, with simple reflections $s_0,\dotsc,s_n$. Let $W_n^-$ be the set of minimal-length representatives of the cosets $wW_\fin.$

Denote by $\SY$ the graded graph on strict partitions $\la$, pictured by their shifted diagrams $\sh(\la)$, whose edges add a single cell with multiplicity $1$,
and by $\SY'$ the graded graph that gives multiplicity $2$ to the addition of off-diagonal cells.
Theorem~\ref{T:shifted limit} shows that, as $n\to\infty$, the affine Grassmannian restriction of our dual filtered graph with $\La=\La_0$
converges to the M\"obius deformation of $(\SY,\SY')$ of Patrias and Pylyavskyy \cite[\S~5.2]{PP} (in our conventions), which adds (to $\SY'$) at each $\la$ loops of multiplicity
$m_{\Gamma_2}(\la,\la) = \sum_{(\mu,\la)\in E(\Gamma_2)} m_{\Gamma_2}(\mu,\la)$.

\subsection{Folding}
We use Dynkin folding for dual filtered graphs. We will not formalize this idea;
for dual graded graphs folding was formalized in \cite{LS-dgg}.

We abbreviate $D$ for $D_{n+1}^{(2)}$ and $A$ for $A_{2n-1}^{(1)}$.
Consider the folding map $p:I(A)\to I(D)$ defined by $p(i)=i$ for $0\le i\le n$
and $p(2n-i)=i$ for $1\le i\le n-1$. 
Note that the fibers of this map consist of the singletons $0$ and $n$
and non-adjacent doubletons $\{i,2n-i\}$ for $1\le i\le n-1$.

There is an injective group homomorphism $\iota:W(D) \to W(A)$ given by
$s_i\mapsto \prod_{j\in p^{-1}(i)} s_j$.
Via this embedding $W(D)$ acts on partitions.
The orbit $W(D)\cdot\varnothing$ is the set $\cC_{2n}^\top$ of self-transpose $2n$-cores.
The stabilizer of $\varnothing$ is the subgroup $(W(D))_\fin$ of $W(D)$.
Let $W(D)^-$ denote the set of minimum length coset representatives for $W(D)/W(D)_\fin$.
We obtain canonical bijections $W(D)^-\cong W(D)/W(D)_\fin \cong \cC_{2n}^\top$ \cite[Prop. 5.1, Lemma 5.4]{LS-dgg}. For $\gamma\in \cC_{2n}^\top$ we denote by $w_\gamma$ its image in $W(D)^-$.

There is an embedding $\phi: P(D)\to P(A)$ given by $\La_i\mapsto \sum_{j\in p^{-1}(i)} \La_j$ and $\delta\mapsto\delta$.
This induces a map $Q(D)\to Q(A)$ given by $\al_i\mapsto \sum_{j\in p^{-1}(i)} \al_j$.
This is consistent with $\delta\mapsto\delta$.

There is a map $\phi^\vee:Q^\vee(D)\to Q^\vee(A)$ 
given by $\al_i^\vee\mapsto \al_i^\vee + \al_{2n-i}^\vee$ for all $i\in I$ (indices modulo $2n$).
In particular $\al_0^\vee\mapsto 2\al_0^\vee$ and $\al_n^\vee\mapsto 2\al_n^\vee$.
Then $\Kcen\mapsto 2\Kcen$, and $\pair{\phi^\vee(h)}{\phi(\la)}=2\pair{h}{\la}$ for $h\in Q^\vee(D)$, $\la\in P(D)$.
These maps intertwine $\iota$:
\begin{equation}\label{eq:folding equivariance}
\phi(vy)=\iota(v)\phi(y),\qquad \phi^\vee(vh)=\iota(v)\phi^\vee(h)\qquad(v\in W(D),\ y\in P(D),\ h\in Q^\vee(D)).
\end{equation}
For $\phi$ this is the $W(D)$-equivariance of $P(D)\to P(A)$. For $\phi^\vee$ take $v=s_i$: since $\phi^\vee(h)$ is invariant under $j\mapsto 2n-j$ and pairs with $\phi(\al_i)$ to $2\pair{h}{\al_i}$,
we get $\pair{\phi^\vee(h)}{\al_j}=\pair{h}{\al_i}$ for $j\in p^{-1}(i)$ if $i\ne0,n$, and $\pair{\phi^\vee(h)}{\al_i}=2\pair{h}{\al_i}$ if $i\in\{0,n\}$, which gives $\phi^\vee(s_ih)=\iota(s_i)\phi^\vee(h)$.

For a strict partition $\nu$ we write $\sh(\nu)$ for its shifted diagram,
defined by $\sh(\nu) = \{(i,j)\mid i\le j\le i+\nu_i-1\}$.
For any $\la\in \bY^{\top}$, there is a unique strict partition denoted
$\urtriangle(\la)$ such that $\sh(\urtriangle(\la)) = \{(i,j)\in \la\mid i\le j\}$.

For a cell $s$ let $\res(s)=\mathrm{content}(s)\bmod 2n$.

\subsection{The strong and weak operators}
The strong order on $\cC_{2n}^{\top}$ is inclusion.
We write $\lambda\lessdot\mu$ when there is no self-conjugate $2n$-core strictly between them.
These are exactly the Bruhat covers $w_\la\lessdot w_\mu$ in $W(D)^-$ \cite[Proposition~5.1 and Lemma~5.4]{LS-dgg}.

The simple reflection
$s_i$ adds to $\la\in\cC_{2n}^\top$ all $\la$-addable cells $s$, or removes all $\la$-removable cells $s$, such that $p(\res(s))=i$.

For a strong cover $\la\lessdot\mu$ in $\cC_{2n}^\top$ let $\beta^\vee=\sum_{i=0}^nc_i\al_i^\vee$ be its right reflection coroot in $D_{n+1}^{(2)}$, so $w_\mu=w_\la s_\beta$.
Since $\pair{\beta^\vee}{\La_0}=c_0$, the $\La_0$-hyperplanes of the cover are $(\beta^\vee,t)$ for
$0\le t<c_0$, with lex keys $\frac{1}{c_0}(t,c_0,c_1,\ldots,c_n)$.

For $\lambda\subsetneq\mu$ in $\cC_{2n}^{\top}$, take a chain of strong covers $\lambda=\lambda^{(0)}\lessdot\lambda^{(1)}\lessdot\cdots\lessdot\lambda^{(d)}=\mu.$
Fill the boxes of
$\sh(\urtriangle(\lambda^{(j)}))\setminus
 \sh(\urtriangle(\lambda^{(j-1)}))$ with $j$ and record a height $t_j$ with $0\le t_j<c_0$, where $c_0$ is computed for the cover $\lambda^{(j-1)}\lessdot\lambda^{(j)}$. Let $c_n^\vee(\lambda,\mu)$ count these marked shifted fillings whose keys strictly decrease
from the first step to the last. Define
\begin{equation}\label{eq:shifted-affine-up}
U_n(\lambda)
=
\sum_{\substack{\mu\in\cC_{2n}^{\top}\\
                 \lambda\subsetneq\mu}}
c_n^\vee(\lambda,\mu)\,\mu.
\end{equation}

The coefficients of $\Kcen$ for $D_{n+1}^{(2)}$ are $k_0=k_n=1$ and $k_i=2$ for $0<i<n$. Whenever $s_i$ removes $\lambda$-removable cells, we draw $k_i$ parallel edges to the smaller core $s_i\lambda$ and one loop per edge.
Thus
\begin{equation}\label{eq:shifted-affine-down}
D_n(\lambda)
=
\sum_{\substack{0\le i\le n\\s_i\lambda\subsetneq\lambda}}
k_i(s_i\lambda+\lambda).
\end{equation}

\begin{prop}\label{P:shifted dual}
Let $\fg$ be of type $D_{n+1}^{(2)}$ and $\La=\La_0$. Under $w_\la\leftrightarrow\la$, the operators $U_n$ and $D_n$ of
\eqref{eq:shifted-affine-up} and \eqref{eq:shifted-affine-down} are the restrictions of $U_{\Gamma_1(\La_0)}$ and
$D_{\Gamma_2}$ to $\widehat{\Z[W_n^-]}$. Hence $(U_n,D_n)$ is a dual filtered graph on $\cC_{2n}^{\top}$ with
differential coefficient $r=\pair{\Kcen}{\La_0}=1$.
\end{prop}
\begin{proof}
Under $\iota$, $s_i$ maps to $\prod_{j\in p^{-1}(i)}s_j$, and the left descent set of the image of
$w_\la$ is stable under $j\mapsto 2n-j$. So $D_L(w_\la)$ is the set of $i$ such that $s_i$ removes $\la$-removable cells, and
\eqref{eq:shifted-affine-down} is $D_{\Gamma_2}$.
The chains in the definition of $c_n^\vee$ are the saturated Bruhat chains in $W_n^-$. By the proof of
Proposition~\ref{P:parabolic-restriction}, every $\La_0$-path starting in $W_n^-$ stays in $W_n^-$, so every
$\La_0$-path from $w_\la$ to $w_\mu$ lies along such a chain. The $\La_0$-hyperplanes of each cover are the $(\beta^\vee,t)$ with $0\le t<c_0$,
and their keys are the ones used to define $c_n^\vee$. Hence $c_n^\vee(\la,\mu)=c_{w_\la}^{w_\mu}$ and
\eqref{eq:shifted-affine-up} is $U_{\Gamma_1(\La_0)}$. Since $\La_0$ is supported on
$\{0\}$, Proposition~\ref{P:parabolic-restriction} with $J=\{1,\dots,n\}$ and Theorem~\ref{thm:main} for
$D_{n+1}^{(2)}$ give the claim.
\end{proof}

\subsection{The $\La_0$-keys of strong covers}\label{SS:shifted keys}
We now describe $\beta^\vee$, and hence the $\La_0$-hyperplanes and their keys, for every strong cover in $\cC_{2n}^\top$,
in terms of the strict partitions $\urtriangle(\la)\subset\urtriangle(\mu)$. Let $N=2n$.

We use the conventions of Section~\ref{sec:affine-type-A} for $A=A_{N-1}^{(1)}$, with $N$ in place of $n$. The boundary of a partition $\gamma$
has its horizontal step in column $j$ labeled $j-\gamma^\top_j$ and its vertical step in row $i$ labeled $\gamma_i-i+1$, and every integer labels exactly one step.
The group $W(A)$ acts on these edge sequences, and if $u\cdot\varnothing=\gamma$ then the step of $\gamma$ labeled $u(x)$ is horizontal if and only if $x\ge1$.
If $\gamma$ is an $N$-core then $w^A_\gamma(r+Nl)=b_r+Nl$ for $1\le r\le N$ and $l\in\Z$, where $b_1<\dots<b_N$ are the smallest horizontal labels of $\gamma$
in the $N$ residue classes. For $a<b$ with $b-a\notin N\Z$, the positive coroot of the reflection $t_{a,b}$ is $\sum_{u=a}^{b-1}\al_{\bar u}^\vee$.
Let $\sigma$ be the diagram automorphism $j\mapsto -j$ of $A$. On affine permutations it is $\sigma(u)(x)=1-u(1-x)$, since this sends $s_j$ to $s_{-j}$.
It fixes $\iota(W(D))$ pointwise, and $\sigma(t_{a,b})=t_{1-b,1-a}$.

For a strict partition $\kappa$ let $S(\kappa)=\{1-k: k\in\kappa\}\cup(\Z_{\ge1}\setminus\kappa)$. Every residue class modulo $N$ meets $S(\kappa)$ and $S(\kappa)$ is bounded below.
List the minima of the $N$ sets $S(\kappa)\cap(z+N\Z)$ in increasing order. The \emph{rank} $\operatorname{rk}_\kappa(z)\in\{1,\dots,N\}$ of a class $z$ is the position of $\min(S(\kappa)\cap(z+N\Z))$ in this list.

\begin{lemma}\label{L:shifted labels}
Let $\nu\in\cC_{2n}^\top$, $\kappa=\urtriangle(\nu)$ and $w=\iota(w_\nu)$.
\begin{enumerate}
\item The horizontal labels of $\nu$ form the set $S(\kappa)$, and the positive vertical labels of $\nu$ are the parts of $\kappa$.
\item $w=w^A_\nu$, and $w(1-x)=1-w(x)$ for all $x\in\Z$.
\item For every $x\in\Z$, $\operatorname{rk}_\kappa(w(x))\equiv x\pmod N$.
\end{enumerate}
\end{lemma}
\begin{proof}
(1) Let $\ell$ be the length of $\kappa$. For $i\le\ell$, row $i$ of $\nu$ consists of the $i-1$ cells $(i,j)$ with $j<i$, which are transposes of cells of $\sh(\kappa)$,
and the $\kappa_i$ cells of $\sh(\kappa)$ in row $i$. So $\nu_i=\kappa_i+i-1$ and the vertical label of row $i$ is $\kappa_i$. For $i>\ell$ we have $\nu_i\le\ell<i$, so the
vertical label of row $i$ is at most $0$. Since $\nu=\nu^\top$, the horizontal label of column $j$ is $1-\kappa_j$ for $j\le\ell$ and is positive for $j>\ell$.
Since every integer labels exactly one step, the positive vertical labels are the parts of $\kappa$, the positive horizontal labels are the positive non-parts, and the
nonpositive horizontal labels are the $1-\kappa_j$.

(2) We have $\iota(w_\nu)\cdot\varnothing=\nu$, so it suffices to show that $\iota(w_\nu)$ has no right descent $s_j$ with $1\le j\le N-1$. Since $w_\nu\in W(D)^-$, the roots
$w_\nu(\al_k)$ are positive for $1\le k\le n$, so $\iota(w_\nu)\phi(\al_k)=\phi(w_\nu\al_k)$ is a nonzero nonnegative combination of simple roots, by \eqref{eq:folding equivariance}. For $k=n$ this says
$\iota(w_\nu)\al_n>0$. For $1\le k\le n-1$ it says that $\iota(w_\nu)\al_k+\iota(w_\nu)\al_{N-k}$ is positive. These two real roots are exchanged by $\sigma$, which fixes
$\iota(w_\nu)$ and preserves positivity, so both are positive. The identity $w(1-x)=1-w(x)$ is $\sigma(w)=w$.

(3) By (1) and the conventions above, $w(r+Nl)=b_r+Nl$ where $b_1<\dots<b_N$ are the minima of the classes of $S(\kappa)$. So $w(x)\equiv b_r$ with $r\equiv x$, and $\operatorname{rk}_\kappa(b_r)=r$.
\end{proof}

\begin{prop}\label{P:shifted keys}
Let $\la\lessdot\mu$ be a strong cover in $\cC_{2n}^\top$ with right reflection coroot $\beta^\vee=\sum_{k=0}^nc_k\al_k^\vee$. Let $\kappa=\urtriangle(\la)$ and $\kappa'=\urtriangle(\mu)$, and
\[
Z=\{z+N\Z: z\in\kappa'\setminus\kappa\}\cup\{1-z+N\Z: z\in\kappa\setminus\kappa'\}.
\]
Then $Z$ has one or two elements. Let $A\le B$ be the ranks $\operatorname{rk}_\kappa(z)$, $z\in Z$, with $A=B$ if $|Z|=1$. Let $\tilde m=\frac12|\kappa\triangle\kappa'|$, and let $m=\tilde m$ if
$|Z|=2$ and $m=2\tilde m$ if $|Z|=1$. Then $m$ is a positive integer, $1\le A\le n$, $A\le B\le N-A$, and
\begin{align*}
c_0&=m,\qquad c_n=m-\chi(B\le n),\\
c_k&=\begin{cases}2m-\chi(k\ge A)-\chi(k\ge B)&\text{if $B\le n$,}\\ 2m-\chi(A\le k<N+1-B)&\text{if $B>n$,}\end{cases}\qquad 1\le k\le n-1.
\end{align*}
\end{prop}
\begin{proof}
Write $\beta=v\al_{i_0}$ with $v\in W(D)$ and $i_0\in I(D)$, so that $\beta^\vee=v\al_{i_0}^\vee$ and $s_\beta=vs_{i_0}v^{-1}$. By \eqref{eq:folding equivariance},
$\phi^\vee(\beta^\vee)=\iota(v)\phi^\vee(\al_{i_0}^\vee)$. Let $\gamma^\vee=\iota(v)\al_{i_0}^\vee$, a real coroot of $A$ with reflection $s_\gamma=\iota(v)s_{i_0}\iota(v)^{-1}$.
If $i_0\in\{0,n\}$ then $\phi^\vee(\beta^\vee)=2\gamma^\vee$ and $\iota(s_\beta)=s_\gamma$. Otherwise $\phi^\vee(\beta^\vee)=\gamma^\vee+\sigma(\gamma^\vee)$ and $\iota(s_\beta)=s_\gamma s_{\sigma\gamma}$.
In both cases $\phi^\vee(\beta^\vee)$ is a nonzero nonnegative combination of simple coroots, and $\sigma$ preserves positivity, so $\gamma^\vee$ is positive.
Write $s_\gamma=t_{i,j}$ with $i<j$, so that $\gamma^\vee=\sum_{u=i}^{j-1}\al_{\bar u}^\vee$ and $\sigma(\gamma^\vee)=\sum_{u=1-j}^{-i}\al_{\bar u}^\vee$.
In the first case $s_\gamma$ is $\sigma$-fixed, so $\sigma(\gamma^\vee)=\gamma^\vee$. In both cases, comparing coefficients
(those of $\al_0^\vee$ and $\al_n^\vee$ in $\phi^\vee(\beta^\vee)$ are $2c_0$ and $2c_n$) gives
\begin{equation}\label{eq:folded interval}
c_k=\#\{u\in[i,j-1]: u\equiv k\text{ or }u\equiv-k\pmod N\}\qquad(0\le k\le n).
\end{equation}

The reflection $t_{i,j}$ is $\sigma$-fixed if and only if $t_{1-j,1-i}=t_{i,j}$, that is, $i+j\equiv1\pmod N$; the alternative $1-j\equiv j$ is impossible since $N$ is even.
So in the second case the classes of $i$, $j$, $1-i$ and $1-j$ modulo $N$ are distinct, and in the first case $i+j\equiv1$.

Let $p,q\in\{1,\dots,N\}$ with $p\equiv i$ and $q\equiv j$, and write $i=p+N\alpha$ and $j=q+N(\alpha+M)$. The multiples of $N$ in $[i,j-1]$ are $N(\alpha+1),\dots,N(\alpha+M)$,
so $c_0=M$ by \eqref{eq:folded interval}.
Let $w=\iota(w_\la)$ and $w'=\iota(w_\mu)=w\,\iota(s_\beta)$, both affine Grassmannian by Lemma~\ref{L:shifted labels}(2). Since $t_{i,j}$ maps $q$ to $p-NM$ and $p$ to $q+NM$, and $s_{\sigma\gamma}$, if present, does not move the classes of $p$ and $q$, we get $w'(q)=b_p-NM$ and $w'(p)=b_q+NM$, and the increasing window of $w'$ forces $q<p$ as in the proof of Lemma~\ref{L:type minus}. Translating $[i,j-1]$ by $-N\alpha$ does not change \eqref{eq:folded interval}, and $[p,q-1+NM]$ is the union of $M$ full periods
$[p,p-1+NM]$ minus $[q+NM,p-1+NM]$. Therefore $c_k=Md_k-e_k$, where $d_k=2$ for $1\le k\le n-1$, $d_0=d_n=1$, and $e_k=\#\{u\in[q,p-1]:u\equiv\pm k\}$.

Let $A_0=\min(q,N+1-p)$ and $B_0=\max(q,N+1-p)$; since $q<p$, $A_0+B_0\le N$, so $A_0\le n$ and $B_0\le N-A_0$. Since $[q,p-1]\subseteq[1,N-1]$, $e_0=0$, and
$e_n=\chi(q\le n<p)=\chi(B_0\le n)$. For $1\le k\le n-1$,
\[
e_k=\chi(q\le k\le p-1)+\chi(q\le N-k\le p-1)=\chi(k\ge A_0)+\chi(k\ge B_0)-\chi(k\ge N+1-B_0)-\chi(k\ge N+1-A_0),
\]
because $\{p,N+1-q\}=\{N+1-A_0,N+1-B_0\}$. The last term vanishes since $N+1-A_0\ge n+1$. If $B_0\le n$ the third term vanishes too. If $B_0>n$ the second term vanishes and
$N+1-B_0>A_0$, so $e_k=\chi(A_0\le k<N+1-B_0)$. This is the displayed formula with $(M,A_0,B_0)$ in place of $(m,A,B)$. Finally, $A_0=B_0$ exactly when $p+q=N+1$, that is, when $s_\gamma$ is $\sigma$-fixed.

It remains to show that $A=A_0$, $B=B_0$ and $m=M$. Let $x=w(i)$ and $y=w(j)$. By Lemma~\ref{L:shifted labels}(2),(3), $\operatorname{rk}_\kappa(y)=q$ and $\operatorname{rk}_\kappa(1-x)=\operatorname{rk}_\kappa(w(1-i))=N+1-p$.
By the convention on edge sequences, the step of $\mu$ labeled $w(u)$ has the type of the step of $\varnothing$ labeled $\iota(s_\beta)(u)$, so $\la$ and $\mu$ differ exactly at the labels
$w(u)$ for which $u$ and $\iota(s_\beta)(u)$ lie on different sides of $\tfrac12$. For $t_{i,j}$ these are $x+Nl$ and $y+Nl$ for the $M$ integers $l$ with $i+Nl\le0<j+Nl$.
The label $x+Nl$ is vertical in $\la$ and horizontal in $\mu$, and $y+Nl$ the reverse. For $t_{1-j,1-i}$ they are $1-y-Nl$ and $1-x-Nl$ for the same $l$, by $w(1-u)=1-w(u)$.
Let $Y$ be the set of labels that are horizontal in $\la$ and vertical in $\mu$. In the second case $Y=\{y+Nl\}\cup\{1-x-Nl\}$ has $2M$ elements, in the two distinct classes of $j$ and $1-i$. In the first case
$\iota(s_\beta)=t_{i,j}$ and $Y=\{y+Nl\}$ has $M$ elements, in one class, which contains $1-x$ since $1-i\equiv j$.
By Lemma~\ref{L:shifted labels}(1), a positive label is vertical exactly when it is a part, and a label $z\le0$ is vertical exactly when $1-z$ is not a part. Hence
$Y\cap\Z_{\ge1}=\kappa'\setminus\kappa$ and $Y\cap\Z_{\le0}=1-(\kappa\setminus\kappa')$. So $Z$ is the set of classes of $Y$, $|Y|=|\kappa\triangle\kappa'|$, and the claims follow:
$|Z|=2$ and $m=\tilde m=M$ in the second case, $|Z|=1$ and $m=2\tilde m=M$ in the first, and $\{A,B\}=\{q,N+1-p\}$. Finally $Y\ne\varnothing$ since $\la\ne\mu$, so $m=M\ge1$.
\end{proof}

\begin{prop}\label{P:shifted order}
For a strong cover $\la\lessdot\mu$ in $\cC_{2n}^\top$ with data $m,\tilde m,A,B$ as in Proposition~\ref{P:shifted keys}, let $\tilde B=B$ if $A<B$ and $\tilde B=n+\frac12$ if $A=B$.
Let $h=(\beta^\vee,t)$ and $h'=(\beta'^\vee,t')$ be $\La_0$-hyperplanes of two strong covers in $\cC_{2n}^\top$, possibly with different source cores. Then $h>_\lex h'$ if and only if
\[
\Bigl(\frac tm,\ A,\ \tilde m,\ \tilde B\Bigr)>_\lex\Bigl(\frac{t'}{m'},\ A',\ \tilde m',\ \tilde B'\Bigr).
\]
\end{prop}
\begin{proof}
By Proposition~\ref{P:shifted keys}, the key of $h$ is $\bigl(\frac tm,1,2-f_1,\dots,2-f_{n-1},1-f_n\bigr)$, where $f_k=e_k/m$ with $e_k=2m-c_k$ for $k<n$ and $f_n=\chi(B\le n)/m$.
So $h>_\lex h'$ if and only if $t/m>t'/m'$, or $t/m=t'/m'$ and $f<_\lex f'$. We describe $f=(f_1,\dots,f_n)$. It vanishes at $k<A$. If $A=n$ then $B=n$ (as $A\le B\le N-A$), $m=2\tilde m$, and
$f=(0,\dots,0,\frac1{2\tilde m})$. Let $A\le n-1$. Then $f_A=\frac1{\tilde m}$: if $A=B$ then $e_A=2$ and $m=2\tilde m$; if $A<B\le n$ then $e_A=1$; if $B>n$ then $e_A=1$ since $A<N+1-B$.
After position $A$ the profile is one of the following, writing $v=\frac1{\tilde m}$:
\begin{enumerate}
\item[(U)] $A<B\le n-1$: $f_k=v$ for $A\le k<B$, $f_k=v+\frac1m$ for $B\le k\le n-1$, and $f_n=\frac1m$;
\item[(C)] $A=B$ or $B\in\{n,n+1\}$, so $\tilde B\in\{n,n+\frac12,n+1\}$: $f_k=v$ for $A\le k\le n-1$ and $f_n=(n+1-\tilde B)\,v$;
\item[(D)] $B\ge n+2$: $f_k=v$ for $A\le k<N+1-B$, $f_k=0$ for $N+1-B\le k\le n-1$, and $f_n=0$.
\end{enumerate}
In case (D), $A<N+1-B\le n-1$. Now compare $f$ and $f'$. If $A\ne A'$, say $A>A'$, then $A'\le n-1$ and $f_{A'}=0<f'_{A'}$, so $f<_\lex f'$. Let $A=A'$. If $A=n$ then $f<_\lex f'$
if and only if $\tilde m>\tilde m'$. If $A\le n-1$, the entries at position $A$ are $\frac1{\tilde m}$ and $\frac1{\tilde m'}$, so we may assume $\tilde m=\tilde m'$. Then the two profiles
start with the same value $v$ at $A$. A profile of type (D) drops below $v$ at $N+1-B$, earlier for larger $B$. A profile of type (U) rises above $v$ at $B$, later for larger $B$.
A profile of type (C) stays at $v$ up to $n-1$ and ends with $(n+1-\tilde B)v$. Hence, for $\tilde m=\tilde m'$, $f<_\lex f'$ if and only if $\tilde B>\tilde B'$. If moreover $\tilde B=\tilde B'$ then $f=f'$; since also $\tilde m=\tilde m'$ and $A=B$ if and only if $A'=B'$, we get $m=m'$, and then
$t/m=t'/m'$ gives $t=t'$. Thus $h=h'$ exactly when the two quadruples agree, which completes the proof.
\end{proof}

For $\la\subsetneq\mu$ in $\cC_{2n}^\top$, Propositions~\ref{P:shifted keys} and~\ref{P:shifted order} compute $c_n^\vee(\la,\mu)$ from the strict partitions alone: it is the number of chains
$\la=\la^{(0)}\lessdot\cdots\lessdot\la^{(s)}=\mu$ of strong covers with heights $0\le t_j<m_j$ such that the quadruples $(t_j/m_j,A_j,\tilde m_j,\tilde B_j)$ strictly decrease.

\subsection{The large rank limit}
If $\la$ is a strict partition let $\bxs(\la)\in \bY^\top$ be such that $\urtriangle(\bxs(\la))=\la$.
Suppose $\la_1\le n$. Then $\bxs(\la)$ has
all hook lengths at most $2n-1$, so $\bxs(\la)\in\cC_{2n}^\top$. All cells of $\bxs(\la)$ have residues in $\{-(n-1),\dots,n-1\}$, so
residue $n$ never occurs and residue $0$ occurs only on the diagonal. Hence on such shapes $D_n$ is $\SY'$
(multiplicity $1$ for adding a diagonal cell and $2$ for an off-diagonal cell) with the loops of \cite{PP}.

Recall that $\sh(\la)$ is an order ideal of the poset of cells $(r,c)$ with $1\le r\le c$, ordered by
$(r,c)\le(r',c')$ if $r\le r'$ and $c\le c'$, and every order ideal of this poset is $\sh(\la)$ for a unique strict partition $\la$.
The lower covers of $(r,c)$ in this poset are $(r,c-1)$ if $r<c$ and $(r-1,c)$ if $r>1$.
For a strict partition $\la$, a cell $s\notin\sh(\la)$ with $s=(r,c)$, $r\le c$, is \emph{$\la$-addable} (for strict partitions this always refers to the shifted diagram) if $\sh(\la)\cup\{s\}$ is again an order ideal, that is, if the lower covers of $s$ lie in $\sh(\la)$.
Two $\la$-addable cells lie in different rows: if $(r,c)$ and $(r,c')$ with $c<c'$ were both $\la$-addable then $(r,c'-1)\in\sh(\la)$, hence $(r,c)\in\sh(\la)$.

\begin{lemma}\label{L:small coroot}
Let $\nu\lessdot\nu'$ be a strong cover in $\cC_{2n}^\top$ with $\nu'_1\le n$. Then $\sh(\urtriangle(\nu'))\setminus\sh(\urtriangle(\nu))$
is a single cell $(r,c)$ with $1\le r\le c\le n$, and in Proposition~\ref{P:shifted keys} we have $m=1$, $A=r$ and $B=c$. In particular $\pair{\beta^\vee}{\La_0}=c_0=1$.
\end{lemma}
\begin{proof}
Every self-conjugate partition $\kappa\subseteq\nu'$ satisfies $\kappa_1\le n$, so it is a $2n$-core, as observed above.
Hence the self-conjugate $2n$-cores between $\nu$ and $\nu'$ are all the self-conjugate partitions between them, and these
correspond under $\urtriangle$ to the order ideals between $\sh(\urtriangle(\nu))$ and $\sh(\urtriangle(\nu'))$. So $\nu\lessdot\nu'$ if and only if
$\sh(\urtriangle(\nu'))=\sh(\urtriangle(\nu))\cup\{(r,c)\}$ for a cell $(r,c)$ with $r\le c$, that is, $\nu'=\nu\cup\{(r,c),(c,r)\}$. Since $(1,c)\in\nu'$ we have $c\le\nu'_1\le n$.

Let $\kappa=\urtriangle(\nu)$, of length $\ell$, and $\kappa'=\urtriangle(\nu')$. Then $\kappa_1=\nu_1\le n$, so $S(\kappa)$ has no element below $1-n$, and its elements in $[1-n,n]$ are pairwise
incongruent modulo $N$. So each $z\in S(\kappa)\cap[1-n,n]$ is the minimum of its class, and $\operatorname{rk}_\kappa(z)=\#\{z'\in S(\kappa):z'\le z\}$.

Let $\kappa_{\ell+1}=0$. Then $\kappa_r=c-r$, and $\kappa'$ is obtained from $\kappa$ by replacing the part $c-r$ by $c-r+1\le n$, which is not a part of $\kappa$
(if $r=c=\ell+1$ this adds the part $1$). So $Z$ consists of the classes of $c-r+1$ and $1-(c-r)$, which differ by $2(c-r)\in[0,N-2]$. If $r<c$ then $|Z|=2$, $|\kappa\triangle\kappa'|=2$ and $m=\tilde m=1$; if $r=c$ then $|Z|=1$, $|\kappa\triangle\kappa'|=1$ and $m=2\tilde m=1$. The elements of $S(\kappa)$ that are at most $1-\kappa_r$ are $1-\kappa_1,\dots,1-\kappa_r$ (for $r=\ell+1$ the last one is $1\notin\kappa$), so $\operatorname{rk}_\kappa(1-(c-r))=r$. The elements of $S(\kappa)$ that are at most
$c-r+1$ are the $\ell$ numbers $1-\kappa_i$ with $i\le\ell$ and the non-parts in $[1,c-r+1]$. The parts in this interval are $\kappa_r,\dots,\kappa_\ell$, so there are $c-r+1-(\ell-r+1)=c-\ell$
such non-parts, and $\operatorname{rk}_\kappa(c-r+1)=c$. Hence $A=r$ and $B=c$.
\end{proof}

\begin{theorem}\label{T:shifted limit}
Let $\la\subsetneq\mu$ be strict partitions with $\mu_1\le n$. Then
\[
c_n^\vee(\bxs(\la),\bxs(\mu))=\begin{cases}1&\text{if every cell of $\sh(\mu)\setminus\sh(\la)$ is $\la$-addable,}\\0&\text{otherwise.}\end{cases}
\]
This is $|\mu_{\SY}(\la,\mu)|$ for the M\"obius function of shifted Young's lattice. Consequently $(U_n,D_n)$ converges coefficientwise as
$n\to\infty$ to the M\"obius deformation of $(\SY,\SY')$.
\end{theorem}
\begin{proof}
Every self-conjugate $2n$-core $\nu$ with $\bxs(\la)\subseteq\nu\subseteq\bxs(\mu)$ has $\nu_1\le n$. By Lemma~\ref{L:small coroot}, a chain of strong covers from
$\bxs(\la)$ to $\bxs(\mu)$ adds the cells of $\sh(\mu)\setminus\sh(\la)$ one at a time, in an order $s_1,\dots,s_d$ such that every
$\sh(\la)\cup\{s_1,\dots,s_k\}$ is an order ideal. Conversely every such order arises from exactly one chain, because each one-cell step between self-conjugate partitions $\nu\subseteq\bxs(\mu)$ is a strong cover by the first paragraph of the proof of Lemma~\ref{L:small coroot}. Each cover has $m=1$, so it carries the single height $t=0$. If $s_k=(r_k,c_k)$, its quadruple in Proposition~\ref{P:shifted order} is $(0,r_k,1,c_k)$ if $r_k<c_k$ and
$(0,r_k,\frac12,n+\frac12)$ if $r_k=c_k$. These quadruples compare as the pairs $(r_k,c_k)$ do lexicographically, and so do the keys.
So $c_n^\vee(\bxs(\la),\bxs(\mu))$ is the number of such orders with $(r_1,c_1)>_\lex\cdots>_\lex(r_d,c_d)$.

Take such an order. Suppose $r_k=r_l$ with $k<l$, so $c_k>c_l\ge r_k$. The set $\sh(\la)\cup\{s_1,\dots,s_{k-1}\}$ is an order ideal containing the lower cover $(r_k,c_k-1)$ of $s_k$,
so it contains $s_l\le(r_k,c_k-1)$, a contradiction. So the rows are distinct and $r_1>\dots>r_d$. Now let $s'$ be a lower cover of $s_k$. The set $\sh(\la)\cup\{s_1,\dots,s_{k-1}\}$ contains $s'$. If $s'=(r_k,c_k-1)$ then $s'$ is in the row of $s_k$, so $s'$ is not a cell of the skew shape. If $s'=(r_k-1,c_k)$ and $s'=s_l$, then $l<k$, while $r_l<r_k$ forces $l>k$.
In both cases $s'\in\sh(\la)$. So every cell of the skew shape is $\la$-addable, and the order is the one by decreasing rows.

Conversely, if every cell of $\sh(\mu)\setminus\sh(\la)$ is $\la$-addable, these cells lie in distinct rows. Listing them by decreasing rows gives such an order, since
the lower covers of each cell lie in $\sh(\la)$, and the keys strictly decrease. This proves the formula.

The poset of order ideals of a finite poset is a distributive lattice, and its M\"obius function is $(-1)^{|J\setminus I|}$ if $J\setminus I$ is an antichain and $0$
otherwise \cite[\S~3.9]{EC1}. Shifted Young's lattice is the lattice of finite order ideals of the cell poset above, and $\sh(\mu)\setminus\sh(\la)$ is an antichain exactly when each of its cells
is minimal in the complement of $\sh(\la)$, that is, $\la$-addable.

For fixed strict $\la$ and $\mu$, once $n\ge\max(\la_1,\mu_1)$ the coefficient of $\bxs(\mu)$ in $U_n(\bxs(\la))$ is $|\mu_\SY(\la,\mu)|$ by the formula above, and the coefficient of
$\bxs(\mu)$ in $D_n(\bxs(\la))$ is given by $\SY'$ with the loops of \cite{PP} by the discussion before Lemma~\ref{L:small coroot}. This is the M\"obius deformation of $(\SY,\SY')$.
\end{proof}

\appendix

\section{Comparing with conventions in \texorpdfstring{\cite{PP}}{[PP]}}
\label{SS:PP}

\begin{corollary}
\label{C:to PP}
Suppose we have a dual filtered graph with $U=U_{\Gamma_1}$
and $D=D_{\Gamma_2}$ and differential coefficient $r$. 
Let $U'=\Dtr$ and $D'=\Utr$ where $\tr$ means transpose.
Then
\[
D'U'-U'D'=r(\id+D').
\]
\end{corollary}
The equation with primed operators and $r=1$ is the original relation of \cite{PP}.

\begin{proof}
\begin{align*}
D'U'-U'D'
&=\Utr \Dtr-\Dtr\Utr\\
&= (DU-UD)^\tr \\
&= r(\id+ U)^\tr \\
&= r (\id + D').
\end{align*}
\end{proof}

\begin{remark} 
For the affine Kac-Moody dual filtered graph, the values of $U$
on vertices give infinite $\Z$-linear combinations of vertices.
The operators $U'$ and $D'$ have the advantage of not involving 
infinite linear combinations. Our choice of conventions is consistent with \cite{LS-dgg} where the vertex set represents Schubert classes in the cohomology of the affine flag variety and $U$ is a multiplication operator acting on the Schubert basis.
\end{remark}

\section{\texorpdfstring{$K$}{K}-theory of affine Kac-Moody flag varieties and Grassmannians}
\label{S:app up}

\subsection{Thick and thin Kac-Moody partial flag varieties}
We follow \cite{Ku}.
Let $\mathcal G$ be a symmetrizable Kac--Moody group, over the field of complex numbers $\mathbb C$
and completed along the negative roots. Let
$\mathcal G^{\min}\subset\mathcal G$ be the minimal Kac--Moody group
of \cite[\S~7.4]{Ku1}. 
Let $\cB$ be the standard positive Borel subgroup $\cB\subset\GG$
and $\cB^-$ the standard negative Borel subgroup.
Let $J\subset I$ be a subset of Dynkin nodes.
Let $\cP\subset \Gmin$ be the standard positive parabolic subgroup, generated by $\cB$ and
lifts to $\Gmin$ of the simple reflections $s_j$ for $j\in J$.
Then $X_\cP=\Gmin/\cP$ is a thin partial flag ind-variety \cite{Ku1} and $\bX_\cP=\GG/\cP$ is a thick Kashiwara partial flag scheme \cite{Kas}.
Let $W$ be the Weyl group, $W_\cP$ the subgroup of $W$ generated by the simple reflections $s_i$ for $i \in J$,
and $W^\cP$ the set of minimal length coset representatives in $W/W_\cP$.
When $J=\emptyset$, so that $\cP=\cB$, we write $X=\Gmin/\cB$ and $\bX=\GG/\cB$.
Let $\cT\subset \cB$ be the standard maximal torus.

For $w\in W$ let $\dot{w}\in \Gmin$ be a lift to the normalizer of $\cT$; cosets $\dot w\cP/\cP$ do not depend on the choice of lift.
For $w\in W^\cP$ there is a cell $C_w^\cP=\cB \dot w\cP/\cP\subset X_\cP$. 
Its closure $X_w^\cP:=\overline{C_w^\cP}\subset X_\cP$ is a thin Schubert variety,
an irreducible projective variety of dimension $\ell(w)$.
Let $K^\cT_*(X_\cP)$ be the Grothendieck group of $\cT$-equivariant coherent sheaves on $X_\cP$
with proper support. Omitting $\cT$ means to drop the $\cT$-equivariance.
The structure sheaf $\cO_{X_w^\cP}$ defines a class $[\cO_w^\cP]_\cT\in K^\cT_*(X_\cP)$.
The classes $\{[\cO_w^\cP]_\cT \mid w\in W^\cP\}$ form an $R(\cT)$-basis of $K^\cT_*(X_\cP)$.
Let $\partial X_w^\cP=X_w^\cP\setminus C_w^\cP$ be the boundary of $X_w^\cP$, with its reduced
subscheme structure, and let
$\xi_w^\cP := [\mathcal O_{X_w^\cP}(-\partial X_w^\cP)]_\cT\in K^\cT_*(X_\cP)$ be the equivariant class of the ideal sheaf of $\partial{X_w^\cP}$
in $X_w^\cP$. One has \cite{Ku:personal} \cite[Prop. 1.5]{LuS}
\[
[\cO_w^\cP]_{\cT} = \sum_{\substack{v\in W^\cP \\ v\le w}} \xi_v^\cP.
\]
Since this relation is unitriangular, the classes $\{\xi_w^\cP\mid w\in W^\cP\}$ form another
$R(\cT)$-basis of $K^\cT_*(X_\cP)$.
For the affine Grassmannians in untwisted affine type see \cite[Lemma 2]{LLiMiS}.

For $w\in W^\cP$, $\cB^-\dot w\cP/\cP\subset\bX_\cP$ is an infinite dimensional cell.
Its closure $X^w_\cP=\overline{\cB^-\dot w\cP/\cP}$ is a thick Schubert variety,
which is an irreducible subscheme of codimension $\ell(w)$ in $\bX_\cP$.

Let $S\subset W^\cP$ be a finite Bruhat order ideal, that is,
a finite subset such that $x\in S$ and $y\leq x$ imply $y\in S$.
Let $U^-$ be the unipotent radical of $\cB^-$, and set
$\Omega^S=\bigcup_{w\in S}wU^-\cP/\cP$, a finite union of $W$-translates
of the big cell $U^-\cP/\cP$ in $\bX_\cP$.
By definition, an $\mathcal O_{\bX_\cP}$-module $M$ is
coherent if $M|_{\Omega^S}$ is a coherent
$\mathcal O_{\Omega^S}$-module for every finite Bruhat order ideal $S\subset W^\cP$.

Let $K_\cT^*(\bX_\cP)$ be the Grothendieck group of $\cT$-equivariant coherent sheaves on $\bX_\cP$.
The structure sheaf $\cO_{X^w_\cP}$ of $X^w_\cP$ defines a class
$[\cO^w_\cP]_\cT\in K_\cT^*(\bX_\cP)$. By \cite{KS},
\[
K_\cT^*(\bX_\cP)
=\varprojlim_S K_\cT^*(\Omega^S)
\cong\prod_{w\in W^\cP}R(\cT) [\cO^w_\cP]_\cT.
\]

There is a well-defined pairing \cite[Lemma 3.5]{Ku}
\begin{equation}\label{E:Euler pairing for affine flag variety}
\pair{\cdot}{\cdot}:
K_\cT^*(\bX_\cP)\otimes_{R(\cT)}K^\cT_*(X_\cP)\longrightarrow R(\cT)
\end{equation}
given by
\[
\pair{[M]}{[\mathcal F]}
=\sum_{i\geq0}(-1)^i
\chi_\cT\left(
X_m,\mathcal{T}or_i^{\mathcal O_{\bX_\cP}}(M,\mathcal F)
\right).
\]
Here $M$ is a $\cT$-equivariant coherent sheaf on $\bX_\cP$,
$\mathcal F$ is a $\cT$-equivariant coherent sheaf on $X_\cP$ supported on the finite union of Schubert varieties
$X_m=\bigcup_{\substack{w\in W^\cP \\ \ell(w)\leq m}} C_w^\cP$ for some $m$, regarded as an $\cO_{\bX_\cP}$-module via the closed embedding $X_m\subset\bX_\cP$,
and $\chi_\cT$ is the equivariant Euler--Poincar\'e characteristic.
Under this pairing, the thick Schubert structure sheaf classes and the thin boundary ideal sheaf classes are dual (with similar proof as in \cite[Proposition~3.10]{BaKu}):
\[
\pair{[\cO^u_\cP]_\cT}{\xi_v^\cP}=\delta_{uv}
\qquad(u,v\in W^\cP).
\]

The $\cT$-fixed points of $X_\cP$ (and of $\bX_\cP$) are the points $\dot w\cP/\cP$ for $w\in W^\cP$.
For $w\in W$ there is a $\cT$-equivariant point class
$[w]_\cT\in K^\cT_*(X_\cP)$ for the point $\dot w\cP/\cP$.
For $w\in W^\cP$ the classes $[w]_{\cT}$ are a $\Frac(R(\cT))$-basis of $\Frac(R(\cT))\otimes_{R(\cT)} K^\cT_*(X_\cP)$. For a class $f\in K_\cT^*(\bX_\cP)$ we use the notation
$f|_w = \pair{f}{[w]_{\cT}}\in R(\cT)$. This is the localization of $f$ at $w$.
Thus $f$ defines a function $W\to R(\cT)$, $w\mapsto f|_w$. This function is constant on left $W_\cP$-cosets:
$f|_{wu}=f|_w$ for $u\in W_\cP$ since $[wu]_\cT=[w]_\cT$.

\subsection{The affine Grassmannians \texorpdfstring{$\Gr$}{Gr} and \texorpdfstring{$\tGr$}{Gr (thick)}}
Suppose the Kac-Moody group $\GG$ is of affine type. 
Let $\cP\subset \cG^{\min}$ be the standard positive maximal parahoric subgroup for $J=I_\fin$.
Then $\Gr = \cG^{\min}/\cP$ is the thin affine Grassmannian.
We write $W^- = W^\cP$ and $W_\fin=W_\cP$ in the current situation.
For $w\in W^-$, instead of using the notation $\cP$ we use the notation $\Gr$.
Then $K^\cT_*(\Gr)$ has two $R(\cT)$-bases $\{[\cO_w^\Gr]_\cT  \mid w\in W^-\}$
and $\{\xi_w^\Gr\mid w\in W^-\}$.
Similarly for $w\in W^-$ let $X^w_\tGr=X^w_\cP$ be the thick Schubert variety in $\tGr=\GG/\cP$.
Then $K_{\cT}^*(\tGr) = \prod_{w\in W^-} R(\cT) [\cO^w_\tGr]_\cT$.
The above pairing for our $\GG$ and $\cP$ gives
\[
\pair{\cdot}{\cdot}_\Gr:
K_\cT^*(\tGr)\otimes_{R(\cT)}K^\cT_*(\Gr)\longrightarrow R(\cT)
\]
and it satisfies
\begin{equation}
\label{E: the dual basis of structure sheaf and ideal sheaf affine grassmannian}
\pair{[\cO^u_{\tGr}]_\cT}{\xi_v^{\mathrm{Gr}}}_{\mathrm{Gr}}
=\delta_{uv}
\qquad\text{for \text{$u,v\in W^-$.}}
\end{equation}
See also \cite[Lemma 2]{LLiMiS}.

\subsection{$K$-theory Chevalley rule}
Working in nonequivariant $K$-cohomology of the thick affine flag variety $\bX$,
let $\La\in P^+$ and let $L^{-\La}\in K^*(\bX)$ denote the class of the standard line bundle on $\bX$ of weight $-\La$. Let $\cO^z=[\cO_{X^z}]\in K^*(\bX)$ be the class of the structure sheaf $\cO_{X^z}$.
The non-equivariant specialization of
\cite[Theorem 4.8]{LenS} gives
\begin{equation}\label{E: line bundle class multiplication}
L^{-\La} \cO^z 
=
\sum_{v \ge z} (-1)^{\ell(v)-\ell(z)} c_z^v \cO^v.
\end{equation}
The dependence on $\La$ is suppressed in the notation $c_z^v$.
The summand $v=z$ is given by just $\cO^z$.

\begin{align*}
\bigl(\id-L^{-\La}\bigr) \cO^z
&= \cO^z - \sum_{v\ge z} (-1)^{\ell(v)-\ell(z)} c_z^v \cO^v \\
&= \sum_{v>z} (-1)^{1+\ell(v)-\ell(z)} c_z^v \cO^v.
\end{align*}
For the $i$th fundamental weight $\La_i$, we have
$\cO^{s_i} = 1-L^{-\La_i}$ by the non-equivariant
specialization of \cite[Section~10]{KS}.
Comparing with Definition~\ref{D:KM up}, multiplication by $\id-L^{-\La}$ in the basis $\cO^v$ is the operator
$U^{\mathrm{geo}}=-\sigma U\sigma$ of Proposition~\ref{R:sign twist}, where $U=U_{\Gamma_1(\La)}$ and $\cO^v$ corresponds to $v$.
In particular, for $\La=\La_i$ our Kac-Moody up operator is $-\sigma\circ(\text{multiplication by }\cO^{s_i})\circ\sigma$.

\section{Geometric origin of Kac-Moody down operator}
\label{S:app down}

We work in an affine Kac-Moody root system.

The down operator in our dual filtered graph $\Gamma_\La$
has its origin in the Schubert calculus of the $K$-homology $K_*(\Gr)$,
which is governed by the $K$-theoretic analogue $\bK$ of Peterson's affine nilHecke ring
with small torus action \cite{LSS}. This has been defined in \cite{LSS} for untwisted affine type.
Here we generalize it to all affine root systems. It is mostly straightforward but there are a few additional checks, especially in type $A_{2n}^{(2)}$, the only affine root system with three root lengths.

\subsection{Translations and $s_0$}
Let $M = \sum_{u\in W_\fin} \Z u (a_0^{-1} \thuz)$ where $\thuz=\sum_{i\in I_\fin} a_i \alpha_i$. The element $\thuz$ is a real root. We have $M \subset a_0^{-1} Q_\fin$. 
There is a group isomorphism $W\cong M \rtimes W_\fin$ \cite[\S~6.5]{Kac}.
The embedding $M\to W$ is denoted $\xi\mapsto t_\xi$ for $\xi\in M$.
We have
$u t_\xi u^{-1} = t_{u(\xi)}$ in $W_\af$ for $\xi\in M$ and $u\in W_\fin$.

In untwisted affine type $a_0=1$ and $\thuz$ is the highest root of the classical
subalgebra.\footnote{Often in untwisted type $Q^\vee$ is used for the translation lattice. $M\subset \mathbb{Q}\otimes_{\Z} Q_\fin$ is the image of $Q^\vee$ under Kac's map $\nu$ \cite[\S 2.1]{Kac}.} In dual untwisted type $a_0=1$ and $\thuz$ is the dominant
short root. In $A_{2n}^{(2)}$, $\thuz$ is the highest root and $a_0=2$, and $a_0^{-1}\thuz$ is not a root;
it is the first classical fundamental weight.
Since $\delta=a_0\alpha_0+\thuz$ (see \S\ref{SS:root system}) we have
\begin{align}
\label{E:cl alpha0}
    \cl(\alpha_0) &= -a_0^{-1} \thuz \\
\label{E:s0}
    s_0 &= t_{a_0^{-1}\thuz} s_\thuz.
\end{align}

\subsection{Peterson's small-torus affine $K$-nilHecke algebra}

Let $G_\fin$ be the simple,
simply connected complex algebraic group associated with the classical
root subsystem of Kac-Moody affine algebra $\fg$ and let $T$ be a maximal torus of $G_\fin$. There is an
isomorphism
\begin{equation}\label{E:e basis of RT}
R(T)\cong\Z[P_\fin]
     =\bigoplus_{\la\in P_\fin}\Z e^\la,
\end{equation}
where $R(T)$ is the Grothendieck ring of finite-dimensional
$T$-modules and $e^\la$ is the class of the one-dimensional
$T$-module of weight $\la$. Let
$Q(T)=\operatorname{Frac}(R(T))$. In this appendix only, for affine roots $\beta$,
if we write $e^\beta\in R(T)$ we mean $e^{\cl(\beta)}$.

The projection $\cl:W\to W_\fin$ is the group homomorphism defined by
$\cl(t_\xi u)=u$ for $u\in W_\fin$ and
$\xi\in M$. It induces the level-zero action of $W$ on $P_\fin$:
\[
t_\xi u\cdot\mu=u\cdot\mu
\qquad\text{for all $u\in W_\fin$, $\xi\in M$, and $\mu\in P_\fin$.}
\]
Thus $W$ acts on $R(T)$ and $Q(T)$. Let
$\mathbb K_{Q(T)}=Q(T)\otimes_{\Z}\Z[W]$ be the twisted group algebra, with product
\[
(p\otimes v)(q\otimes w)=p(v\cdot q)\otimes vw
\qquad\text{for all $p,q\in Q(T),\ v,w\in W$.}
\]
Let $\cl:P\to P_\fin$ be the classical projection. For an affine root $\alpha$
define $c(\alpha)=1-e^{\alpha}\in R(T)$.
For $i\in I$, define
$T_i=c(\alpha_i)^{-1}(s_i-1)\in \bK_{Q(T)}$.
The elements $T_i$ satisfy the quadratic and braid relations
\begin{equation}\label{E: braid relation for T}
T_i^2=-T_i,
\qquad
\underbrace{T_iT_j\cdots}_{m_{ij}}
=\underbrace{T_jT_i\cdots}_{m_{ij}},
\end{equation}
where the braid relation applies for $i\ne j$ and $m_{ij}<\infty$.
Here $m_{ij}=2,3,4,6$, or $\infty$ according as
$a_{ij}a_{ji}=0,1,2,3$, or at least $4$.
Thus
$T_w=T_{i_1}\cdots T_{i_N}$ is well defined for any reduced word
$w=s_{i_1}\cdots s_{i_N}$. Moreover,
\[
T_iT_w=
\begin{cases}
T_{s_iw},&s_iw>w,\\
-T_w,&s_iw<w,
\end{cases}
\qquad
T_wT_i=
\begin{cases}
T_{ws_i},&ws_i>w,\\
-T_w,&ws_i<w.
\end{cases}
\]

The algebra $\mathbb K_{Q(T)}$ acts on $Q(T)$, and
\begin{equation}\label{E: T action on the product of qq'}
T_i\cdot(qq')
=(T_i\cdot q)q'+(s_i\cdot q)(T_i\cdot q')
\qquad(q,q'\in Q(T)).
\end{equation}
Consequently, in $\mathbb K_{Q(T)}$,
\begin{equation}\label{E: T action on q}
T_iq=(T_i\cdot q)+(s_i\cdot q)T_i
\qquad(q\in Q(T)).
\end{equation}
The subring $\mathbb K_0$ generated by $\{T_i:i\in I\}$ is called
the $0$-Hecke ring. It has the presentation
\eqref{E: braid relation for T} and the $\Z$-basis
\[
\mathbb K_0=\bigoplus_{w\in W}\Z T_w.
\]

For $\la\in P_\fin$, set $m=\pair{\alpha_i^\vee}{\la}$,
using the level-zero lift from \S \ref{SS:root system}. Then
\begin{equation}\label{E:T on lambda}
T_i\cdot e^\la
=\frac{e^{s_i\la}-e^\la}{1-e^{\alpha_i}}
=
\begin{cases}
e^{s_i\la}
(1+e^{\alpha_i}+\cdots+e^{(m-1)\alpha_i}),&m>0,\\
0,&m=0,\\
-e^\la
(1+e^{\alpha_i}+\cdots+e^{(-m-1)\alpha_i}),&m<0.
\end{cases}
\end{equation}
Hence $\mathbb K_0$ preserves $R(T)$.

The $K$-nilHecke ring $\bK$ is the subring of
$\mathbb K_{Q(T)}$ generated by $\mathbb K_0$ and $R(T)$.

Using \eqref{E: T action on q}, the $T_w$ form a left $R(T)$-basis of $\bK$.
Note that $W\subset\bK$, since
$s_i=1+(1-e^{\alpha_i})T_i$. 
We have
$\mathbb K_{Q(T)}\cong Q(T)\otimes_{R(T)}\mathbb K$
due to the triangularity between the $Q(T)$-bases $W$
and $\{T_w\mid w\in W\}$: there is an expansion $T_w = \sum_{v\le w} a_{vw} v$
with $a_{v,w}\in Q(T)$ and $a_{ww}\ne0$.

\subsection{Peterson subalgebra $\bL$}
The $K$-Peterson subalgebra
$\bL=Z_{\bK}(R(T))$ is by definition the centralizer of $R(T)$
in $\bK$ \cite{LSS}.

Let $\bL_{Q(T)}=\bigoplus_{\la\in M}Q(T)\,t_\la\subset \mathbb K_{Q(T)}$; it is a commutative subring, since
translations act trivially on $Q(T)$. Note that $W_\fin$ acts  on $\bL_{Q(T)}$ by conjugation since it acts on $M$ and on $Q(T)$. We have 
\begin{align}
   Z_{\bK_{Q(T)}}(Q(T)) &= \bL_{Q(T)} \\
\label{E:L and K}
\bL &= \bL_{Q(T)} \cap \bK.
\end{align}
with the same proof as in the untwisted case of \cite[Lemma 5.2]{LSS}.

For any real root $\alpha$ define 
$T_\alpha = c(\alpha)^{-1}(s_\alpha-1)$.
We have $T_\alpha\in \bK$: if $\alpha = u(\alpha_i)$ for $u\in W$ and $i\in I$ we have
$T_\alpha = u T_i u^{-1}\in \bK$ (recalling that $W\subset \bK$).

\begin{prop} \label{P:action} 
For all affine root systems there is an action $*$ of $\bK_{Q(T)}$ on $\bL_{Q(T)}$
defined by $g * f t_\xi = g f t_\xi$ for $g\in Q(T)$, $u * f t_\xi = u(f) t_{u(\xi)}$ for $u\in W_\fin$, $f\in Q(T)$, and $\xi\in M$
and $t_{\eta}* f t_\xi = f t_{\eta+\xi}$ for $\eta\in M$.
Moreover this restricts to an action of $\bK$ on $\bL$: we have
\begin{align}\label{E:star T on L}
  T_i * b &= T_i b + b T_i + T_i b c(\alpha_i)T_i \qquad\text{for $b\in \bL$ and $i\in I_\fin$}    
\end{align}
and
\begin{align}\label{E:T0*}
T_0* b = \dfrac{c(\thuz)}{c(\alpha_0)} t_{a_0^{-1}\thuz} T_{\thuz}*b + (T_0*1) b.
\end{align}
\end{prop}

\begin{proof} In the untwisted case the proof is given by \cite{Kato} \cite[Lemma 2.21]{ISY}.
In the general affine setting the only part of the proof that needs to be adjusted is the formula
\eqref{E:T0*} and the associated integrality properties.
Equation \eqref{E:T0*} follows from Lemma \ref{L:T0general}.
Since $\thuz=u\alpha_i$ for some $u\in W_\fin$ and $i\in I_\fin$, we have $T_{\thuz}*b=u*\bigl(T_i*(u^{-1}*b)\bigr)\in\bL$ for $b\in\bL$. By Lemma~\ref{L:T0*1} and its proof, $T_0*1\in\bL$ and $c(\thuz)/c(\alpha_0)\in R(T)$. Hence every term of \eqref{E:T0*} lies in $\bK$, so $T_0*b\in\bK\cap\bL_{Q(T)}=\bL$ by \eqref{E:L and K}.
\end{proof}

In the next few Lemmas we use \eqref{E:cl alpha0} and \eqref{E:s0} often. 
\begin{lemma}\label{L:T0general}
\begin{align}
    T_0 = \dfrac{c(\thuz)}{c(\alpha_0)} t_{a_0^{-1}\thuz} T_{\thuz} + (T_0*1).
\end{align}
\end{lemma}
\begin{proof} We have
\begin{align*}
  c(\alpha_0) T_0 &= s_0 - 1 = t_{a_0^{-1}\thuz} s_\thuz - 1 \\
  &=(t_{a_0^{-1}\thuz} s_\thuz - t_{a_0^{-1}\thuz}) + (t_{a_0^{-1}\thuz} - 1) \\
  &= t_{a_0^{-1}\thuz} c(\thuz) T_\thuz+c(\alpha_0) T_0*1.
\end{align*}
Dividing on the left by $c(\alpha_0)$ finishes the proof.
\end{proof}

\begin{lemma} \label{L:T0*1}
$T_0*1 \in \bL$.
\end{lemma}
\begin{proof} By definition $T_0*1 = c(\alpha_0)^{-1}(t_{a_0^{-1}\thuz}-1)$.
We recall that $\thuz$ is a real root so $T_\thuz$ makes sense and is in $\bK$. We have
\begin{align*}
    t_{a_0^{-1}\thuz} - 1 &= s_0 s_{\thuz} - 1 \\ 
    &= (1 + c(\alpha_0) T_0)(1+c(\thuz) T_\thuz) - 1 \\
    &= c(\alpha_0) T_0 + c(\thuz) T_\thuz + c(\alpha_0) T_0 c(\thuz) T_\thuz.
\end{align*}
Dividing on the left by $c(\alpha_0)$ we get
\begin{align*}
  T_0 *1 &= T_0 + \dfrac{c(\thuz)}{c(\alpha_0)}T_\thuz + T_0 c(\thuz) T_\thuz.
\end{align*}
Using \eqref{E:cl alpha0} we see that $c(\theta^0)/c(\alpha_0)\in R(T)$ and that the right hand side is an element of $\bK$. By definition $T_0*1\in \bL_{Q(T)}$, so we have $T_0*1\in \bL$.
\end{proof}

Define the left $Q(T)$-linear map
\[
\prj:\mathbb K_{Q(T)}\to\bL_{Q(T)},\qquad \prj(q\,t_\la u)=q\,t_\la\qquad\text{for $q\in Q(T)$, $\la\in M$, $u\in W_\fin$.}
\]

The following was stated for the untwisted case but the proof in the general case is the same.

\begin{lemma} \cite[Lemma 2.17]{ISY} For $a,a'\in \bK_{Q(T)}$, $b\in \bL_{Q(T)}$, $u\in W_\fin$, and $i\in I_\fin$
\begin{align}
\label{E:pr is identity on L}
    \prj(b) &= b \\
\label{E:pr loses W_fin on right}
    \prj(au) &= \prj(a) \\
\label{E:pr kills classical Ti}
    \prj(aT_i) &= 0 \\
\label{E:ker pr is a left Q(T) module}
    \prj(a'a) &= \prj(a' \prj(a)).
\end{align}
\end{lemma}
\begin{remark} One can equivalently define $a*b= \prj(ab)$ for $a\in \bK_{Q(T)}$ and $b\in \bL_{Q(T)}$.
\end{remark}

Let $J_{Q(T)}=\sum_{j\in I_\fin}\bK_{Q(T)}T_j$.

For $w\in W^-$ define $k_w=T_w*1$. By Prop. \ref{P:action} $\bK*\bL\subset\bL$.
Therefore $k_w\in \bL$.

We generalize the $k_w$ basis of \cite{LSS} to a general affine root system.
The algebraic characterization of $k_w$ is the same as in \cite{LSS}.

\begin{prop}\label{P:k basics}
\begin{enumerate}
\item $\prj$ is the identity on $\bL_{Q(T)}$. In particular $\prj$ is surjective.
\item $\ker \prj$ is a left ideal of $\bK_{Q(T)}$.
\item $\ker \prj = J_{Q(T)}$.
\item $\prj(T_w)=0$ if $w\in W\setminus W^-$.
\item $\ker \prj = \bigoplus_{w\in W\setminus W^-} Q(T) T_w$.
\item $\prj$ restricts to a $R(T)$-linear isomorphism $\bigoplus_{w\in W^-}R(T)T_w\to\bL$. 
\item For $w\in W^-$
\begin{equation}\label{E:k form}
k_w=T_w+\sum_{v\in W\setminus W^-}k_w^vT_v
\end{equation}
with $k_w^v\in R(T)$, and $k_w$ is the only element of
$\bL$ of this form. In particular $\{k_w\mid w\in W^-\}$ is a $R(T)$-basis of $\bL$.
\end{enumerate}
\end{prop}
\begin{proof}
(1) holds by \eqref{E:pr is identity on L} and (2) by \eqref{E:ker pr is a left Q(T) module}.
For (3), since $W=M\rtimes W_\fin$ we have $\bK_{Q(T)}=\bigoplus_{u\in W_\fin}\bL_{Q(T)}\,u$, so
$\ker\prj=\sum_{u\in W_\fin}\bL_{Q(T)}(u-1)$. Let $J_2=\sum_{i\in I_\fin}\bK_{Q(T)}(s_i-1)$. Then
$J_2\subset\ker\prj$ by (2) and \eqref{E:pr loses W_fin on right}. Conversely, if $1\ne u\in W_\fin$ and $us_i<u$
with $i\in I_\fin$, then $u-1=u(s_i-1)+(us_i-1)$, so $u-1\in J_2$ by induction on $\ell(u)$. Hence $\ker\prj=J_2$,
and $J_2=J_{Q(T)}$ because $s_i-1=c(\alpha_i)T_i$ with $c(\alpha_i)$ invertible in $Q(T)$.
For (4), if $w\notin W^-$ then $ws_i<w$ for some $i\in I_\fin$, and $\prj(T_w)=\prj(T_{ws_i}T_i)=0$ by
\eqref{E:pr kills classical Ti}.
For (5), let $J_3=\bigoplus_{w\in W\setminus W^-}Q(T)T_w$. Then $J_3\subset\ker\prj$ by (4). Conversely, for $v\in W$
and $j\in I_\fin$, $T_vT_j$ is $T_{vs_j}$ if $vs_j>v$ and $-T_v$ if $vs_j<v$, and in both cases the index has right
descent $j$, so is not in $W^-$. Hence $\bK_{Q(T)}T_j\subset J_3$, and $\ker\prj=J_{Q(T)}\subset J_3$ by (3).
For (6) and (7), recall $k_w=T_w*1=\prj(T_w)\in\bL$. By (1) and (5), $k_w-T_w\in\ker\prj=J_3$, and the
coefficients of $k_w$ lie in $R(T)$ since $\bL\subset\bK=\bigoplus_{v\in W}R(T)T_v$; this gives \eqref{E:k form}.
If $b\in\bL_{Q(T)}$ has the same form, then $b-k_w\in\bL_{Q(T)}\cap\ker\prj=0$ by (1) and (5). By (5),
$\bK_{Q(T)}=\bigoplus_{w\in W^-}Q(T)T_w\oplus\ker\prj$, so $\prj$ maps $\bigoplus_{w\in W^-}Q(T)T_w$
isomorphically onto $\bL_{Q(T)}$, sending $\sum_wa_wT_w$ to $\sum_wa_wk_w$. If $b=\sum_{w\in W^-}a_wk_w$ lies in
$\bL$, then by \eqref{E:k form} the coefficient of $T_w$ in $b$ is $a_w$ for $w\in W^-$, so $a_w\in R(T)$. This
proves (6), and with it the last claim of (7).
\end{proof}

\subsection{$T$-equivariant $K$-cohomology of $\tGr$}

Following Kostant and Kumar \cite{KK}, let $\Psi$ be the set of left $Q(T)$-linear maps
$\psi:\mathbb K_{Q(T)}\to Q(T)$ with $\psi(\bK)\subset R(T)$. Since the group elements form a $Q(T)$-basis of
$\mathbb K_{Q(T)}$ and lie in $\bK$, $\psi$ is the same as the function $W\to R(T)$, $w\mapsto\psi(w)$, and since
$\bK=\bigoplus_wR(T)T_w$ we have $\Psi=\prod_{w\in W}R(T)\psi^w$, where $\psi^w(T_v)=\delta_{wv}$. Let
\[
\Psi^-=\{\psi\in\Psi\mid \psi(wu)=\psi(w)\text{ for all $w\in W$, $u\in W_\fin$}\}.
\]
A function $\psi\in\Psi$ lies in $\Psi^-$ if and only if it vanishes on $\ker \prj=J_{Q(T)}$, so by
Proposition~\ref{P:k basics}(5), $\Psi^-=\prod_{w\in W^-}R(T)\psi^w$. An element of $\Psi^-$ is determined by its values at the
translations, that is, by its localizations $\psi(t_\la)$ at the $T$-fixed points $t_\la W_\fin$ of $\Gr$, and we have a $R(T)$-algebra isomorphism 
$K_T^*(\tGr)\cong \Psi^-$ sending $\cO^w\mapsto \psi^w$. We have $\psi^w(v) = \pair{v}{\cO^w} = \cO^w|_v$:
the function value is the localization of $\cO^w$ at the $T$-fixed point $v$ which is independent of its coset $v W_\fin$. 

On the other hand, the $T$-fixed points $t_\xi W_\fin$, $\xi\in M$, form a $Q(T)$-basis of $Q(T)\otimes_{R(T)}K^T_*(\Gr)$,
and the Pontryagin product is $t_\xi t_\eta=t_{\xi+\eta}$. So $K^T_*(\Gr)$ is realized as a commutative
$R(T)$-subalgebra of $\bL_{Q(T)}$, and its pairing with $K_T^*(\tGr)$ \cite{Ku} is given by localization,
$\pair{t_\xi W_\fin}{\psi}=\psi(t_\xi)$.

The evaluation pairing
\[
\bL\otimes_{R(T)} \Psi^-\to R(T),\qquad \Bigl\langle\sum_{\la\in M}b_\la t_\la,\ \psi\Bigr\rangle=\sum_{\la\in M}b_\la\,\psi(t_\la)
=\psi(b)
\]
for $b=\sum_{\la\in M} b_\la t_\la$, takes values in $R(T)$ because $\bL\subset\bK$. For $w,v\in W^-$ we have $k_w-T_w\in\ker \prj$, so
$\langle k_w,\psi^v\rangle=\psi^v(T_w)=\delta_{wv}$. Since $\bL=\bigoplus_{w\in W^-}R(T)k_w$, the pairing
identifies $\Psi^-$ with $\Hom_{R(T)}(\bL,R(T))$, and $\{k_w\}$ and $\{\cO^w\}$ are dual bases. We have
$K^T_*(\Gr)\cong \bL$ with $\xi_w\mapsto k_w$ (\cite{LSS} in untwisted type; see Remark~\ref{R:twisted geometry} in twisted type), which explicitly defines the integral pairing $K^T_*(\Gr)\otimes_{R(T)}K_T^*(\tGr)\to R(T)$.

\begin{remark}\label{R:twisted geometry}
In twisted type the only new geometric input is the Pontryagin product. For $\fg$ of type $X_N^{(r)}$ let $\tilde G$ be the simply connected group of type $X_N$ and $\sigma$ its diagram automorphism of order $r$. 
The cases are listed in Table~\ref{T:twisted groups}, where the last column is the parahoric $P$ described below.
\begin{table}[ht]
\centering
\renewcommand{\arraystretch}{1.2}
\begin{tabular}{lllll}
\hline
type of $\fg$ & $\tilde G$ & $\tilde G^\sigma$ & type of $I_\fin$ & $\Gr=L_\sigma\tilde G/P$ with $P=$\\
\hline
$A_{2n-1}^{(2)}$ & $\mathrm{SL}_{2n}$ & $\mathrm{Sp}_{2n}$ & $C_n$ & $\tilde G(\cO)^\sigma$\\
$A_{2n}^{(2)}$ & $\mathrm{SL}_{2n+1}$ & $\mathrm{SO}_{2n+1}$ & $C_n$ & special parahoric with quotient $\mathrm{Sp}_{2n}$\\
$D_{n+1}^{(2)}$ & $\mathrm{Spin}_{2n+2}$ & $\mathrm{Spin}_{2n+1}$ & $B_n$ & $\tilde G(\cO)^\sigma$\\
$E_6^{(2)}$ & $E_6$ & $F_4$ & $F_4$ & $\tilde G(\cO)^\sigma$\\
$D_4^{(3)}$ & $\mathrm{Spin}_8$ & $G_2$ & $G_2$ & $\tilde G(\cO)^\sigma$\\
\hline
\end{tabular}
\caption{Twisted affine types with Kac's labeling: the simply connected group $\tilde G$, the fixed-point group $\tilde G^\sigma$, the type of $I_\fin$, and the parahoric $P$ of the vertex $0$.}
\label{T:twisted groups}
\end{table}
 The affine Kac--Moody group $\cG^{\min}$ is a central extension of the twisted loop group $L_\sigma\tilde G$, and $\Gr=L_\sigma\tilde G/P$, where $P$ is the maximal parahoric of the vertex $0$ \cite{PR}. 
 The reductive quotient of $P$ is $G_\fin$; it equals $\tilde G^\sigma$ except for $A_{2n}^{(2)}$, where $G_\fin=\mathrm{Sp}_{2n}$ while $\tilde G^\sigma=\mathrm{SO}_{2n+1}$ (Table~\ref{T:twisted groups}). In all cases the torus $T$ of $G_\fin$ is identified with $T_{\tilde G}^\sigma$, where $T_{\tilde G}$ is a $\sigma$-stable maximal torus of $\tilde G$: $T_{\tilde G}^\sigma$ is connected and is a maximal torus of $\tilde G^\sigma$, and for $A_{2n}^{(2)}$ the groups $\tilde G^\sigma=\mathrm{SO}_{2n+1}$ and $G_\fin=\mathrm{Sp}_{2n}$ have the same maximal torus, with character lattice $\bigoplus_i\Z\varepsilon_i$. Since $T_{\tilde G}^\sigma$ contains regular elements of $T_{\tilde G}$, it acts on $\Gr$ with the same fixed points as the full torus.
The translation subgroup $M$ of $W$ is $X_*(T_{\tilde G})_\sigma$, and $t_\xi$ is represented by the norm $\prod_{k=0}^{r-1}\sigma^k(\la)(\zeta^kz)\in T_{\tilde G}(\bC((z)))^\sigma$ of a cocharacter $\la$ lifting $\xi$, where $\zeta=e^{2\pi i/r}$. The map $\xi\mapsto t_\xi$ is a group homomorphism, so $t_\xi t_\eta=t_{\xi+\eta}$. The $T$-fixed points of $\Gr$ are the $t_\xi W_\fin$, and we define the product on $Q(T)\otimes_{R(T)}K^T_*(\Gr)$ by $t_\xi t_\eta=t_{\xi+\eta}$, which is the product of $\bL_{Q(T)}$. Since $\bL$ is a subring, this product preserves $K^T_*(\Gr)\cong\bL$. The other ingredients, the Kostant--Kumar localization of the $\cO^w$ and the duality $\pair{\cO^u}{\xi_v}=\delta_{uv}$, hold for every Kac--Moody group, so $K^T_*(\Gr)\cong\bL$ with $\xi_w\mapsto k_w$ in every affine type, and $K_*(\Gr)\cong\bL_0$ after applying $\ev$. 
\end{remark}

For $u,v\in W^-$ write $k_uk_v=\sum_{w\in W^-}d_{uv}^w\,k_w$ with $d_{uv}^w\in R(T)$. In untwisted type Kumar conjectured \cite[Conjecture~1.3]{Ku3} that
$(-1)^{\ell(u)+\ell(v)+\ell(w)}d_{uv}^w\in\Z_{\ge0}[e^{-\alpha_i}-1\mid i\in I_\fin]$; he shows that this is equivalent to positivity in the $T$-equivariant quantum $K$-theory of the finite-dimensional flag variety of $G_\fin$. Using the product of Remark~\ref{R:twisted geometry} we make the same conjecture in dual untwisted type.

\begin{conjecture}\label{C:twisted Kumar positivity}
Let $\fg$ be of dual untwisted type, that is, $A_{2n-1}^{(2)}$, $D_{n+1}^{(2)}$, $E_6^{(2)}$ or $D_4^{(3)}$. Then for all $u,v,w\in W^-$,
\[
(-1)^{\ell(u)+\ell(v)+\ell(w)}\,d_{uv}^w\in\Z_{\ge0}[e^{-\alpha_i}-1\mid i\in I_\fin].
\]
\end{conjecture}

\begin{remark}\label{R:twisted Kumar evidence}
The conjecture fails in type $A_{2n}^{(2)}$, even nonequivariantly. For example, in type $A_6^{(2)}$ let
$u=s_0s_1s_2s_0s_1s_0$ and $w=s_3s_2s_3s_0s_1s_2s_0s_1s_0$. Then $d_{uu}^w=e^{-\varepsilon_1-\varepsilon_2-\varepsilon_3}$, where
$\alpha_1=\varepsilon_1-\varepsilon_2$, $\alpha_2=\varepsilon_2-\varepsilon_3$ and $\alpha_3=2\varepsilon_3$. Since $\ell(u)+\ell(u)+\ell(w)=21$ is odd
and $\ev(d_{uu}^w)=1$, the sign is wrong even in $\bL_0$.
\end{remark}

\subsection{Fomin-Stanley subalgebra}
Define $\ev:R(T)\to\Z$ by $e^\la\mapsto1$ for all $\la\in P_\fin$.
Note that $\ev(c(\alpha))=0$ for all roots $\alpha$ and $\ev(w(q))=\ev(q)$ for all $w\in W$ and $q\in R(T)$ 
under the level zero action of $W$ on $R(T)$.
Extend $\ev$ to a map $\bK\to \bK_0$ by 
$\ev(\sum_{w\in W} q_w T_w) = \sum_{w\in W} \ev(q_w) T_w$ for $q_w\in R(T)$.
Note that $\Z \otimes_{R(T)} \bK \cong \bK_0$ as abelian groups where $R(T)$ acts on $\Z$ by $\ev$:
each exponential acts by $1$.

The $K$-affine Fomin--Stanley subalgebra $\bL_0$ is defined by \cite[\S~6.1]{LSS} 
\begin{align}
\label{E:L0}
\bL_0 &:=\{b\in\bK_0\mid \text{$\ev(bq)=\ev(q)b$ for every $q\in R(T)$} \} \\
\label{E:L0e}
&= \{b\in\bK_0\mid \text{$\ev(be^\la)= b$ for every $\la\in P_\fin$} \}
\end{align}
where the second equality holds by \eqref{E:e basis of RT}.

The following result was proved in untwisted type as \cite[Thm. 6.4]{LSS}
and the same proof works in all affine types. The main job is surjectivity.

\begin{prop} \label{P:L0} $\ev(\bL)\subset\bL_0$, $\ev:\bL\to\bL_0$ is a ring homomorphism, and $\{\ev(k_w)\mid w\in W^-\}$ is a $\Z$-basis of $\bL_0$. Moreover $\ev(k_w)$ is the unique element of $\bL_0$
of the form of the right hand side of \eqref{E:k form} but with coefficients in $\Z$.
\end{prop}

\begin{remark} $\ev:\bL\to\bL_0$ is the algebraic version of the forgetful map $K^T_*(\Gr)\to K_*(\Gr)$.
\end{remark}

\begin{lemma}\label{L:ev T}
For all $i\in I$ and $\la\in P_\fin$
\begin{align}
\label{E:ev T dot exp}
\ev(T_i\cdot e^\la) &= \pair{\alpha_i^\vee}{\la} \\
\label{E:ev Ti e}
\ev(T_ie^\la)&=\pair{\alpha_i^\vee}{\la}+T_i.
\end{align}
\end{lemma}
\begin{proof} Equation \eqref{E:ev T dot exp} follows directly from \eqref{E:T on lambda}.
Equation \eqref{E:ev Ti e} holds by \eqref{E: T action on q} and \eqref{E:ev T dot exp}.
\end{proof}

\begin{lemma}\label{L:ks0} With $k_i$ as in \S \ref{SS:root system}
\begin{equation}\label{E:ks0}
\ev(k_{s_0}) =\sum_{i\in I}k_iT_i.
\end{equation}
\end{lemma}

\begin{proof}
The element $b=\sum_{i\in I}k_iT_i$ has a unique Grassmannian
term, namely $T_0$, with coefficient $1$, since $k_0=1$.
It suffices to prove that $b\in\bL_0$.
By \eqref{E:L0e} it is enough to prove $\ev(b e^\la)=b$ for all $\la\in P_\fin$.
Using \eqref{E:ev Ti e} and 
\eqref{E:Kcen P} we compute
\begin{align*}
\ev(b e^\la)
&=\sum_{i\in I} k_i \ev(T_i e^\la) \\
&= \sum_{i\in I} k_i (\pair{\alpha_i^\vee}{\la}+T_i) \\
&= \pair{\Kcen}{\la} + \sum_{i\in I} k_i T_i \\
&=b.
\end{align*}
\end{proof}

\begin{prop}\label{P:K homology Pieri}
For every $w\in W^-$,
\begin{equation}\label{E:K homology Pieri}
\ev(k_{s_0}) \ev(k_w) = 
-\DL{w}\ev(k_w)
 +\sum_{\substack{i\in A_L(w)\\s_iw\in W^-}}k_i \ev(k_{s_iw}).
\end{equation}
\end{prop}
\begin{proof}
Let $J_0=\bigoplus_{v\in W\setminus W^-}\Z T_v$. It is a left ideal of $\bK_0$: if $v\notin W^-$ then $v$ has a right descent $j\in I_\fin$, and $T_iT_v\in\{T_{s_iv},-T_v\}$ again has right descent $j$. By Proposition~\ref{P:L0}, $\ev(k_{s_0})\ev(k_w)\in\bL_0$, and an element of $\bL_0$ equals $\sum_{x\in W^-}a_x\,\ev(k_x)$, where $a_x$ is its coefficient on $T_x$. By Lemma~\ref{L:ks0} and $\ev(k_w)\in T_w+J_0$,
\[
\ev(k_{s_0})\ev(k_w)\equiv\sum_{i\in I}k_iT_iT_w
=\sum_{i\in A_L(w)}k_iT_{s_iw}-\sum_{i\in D_L(w)}k_iT_w\pmod{J_0},
\]
where $T_{s_iw}\in J_0$ when $s_iw\notin W^-$. Reading off the coefficients of $T_x$, $x\in W^-$, gives \eqref{E:K homology Pieri}.
\end{proof}


\begin{thebibliography}{LLMSSZ}

\bibitem[BaKu]{BaKu} S. Baldwin and S. Kumar, \textit{Positivity in $T$-equivariant $K$-theory of flag varieties associated to Kac--Moody groups II},
Represent. Theory \textbf{21} (2017), 35--60.


\bibitem[BB]{BB} Björner, A. and Brenti, F. (2005) Combinatorics of Coxeter Groups. Springer Verlag, New York.

\bibitem[Bu]{Bu} A. Buch, A Littlewood--Richardson rule for the K-theory of Grassmannians. Acta Math.
Vol. 189 (2002), pp. 37-78.



\bibitem[BKSTY]{BKSTY} A. Buch, A. Kresch, M. Shimozono, H. Tamvakis, and A. Yong.
Stable Grothendieck polynomials and K-theoretic factor sequences. Math. Ann. 340 (2008), no. 2, 359--382.



\bibitem[F]{F} Fomin, S. Duality of Graded Graphs. Journal of Algebraic Combinatorics 3, 357–404 (1994). https://doi.org/10.1023/A:1022412010826

\bibitem[ISY]{ISY} T. Ikeda, M. Shimozono, and K. Yamaguchi.
Equivariant $K$-homology of affine Grassmannian and $K$-theoretic double 
$k$-Schur functions. Adv. Math. 492 (2026), Paper No. 110894, 57 pp.

\bibitem[J]{J}
S.~Jiang, Dual Filtered Graphs for Kac--Moody algebras,
Ph.D. dissertation, Virginia Polytechnic Institute and State University,
Blacksburg, VA, 2024.
\url{https://hdl.handle.net/10919/118929}.
  
\bibitem[Kac]{Kac} Kac, V. G., Infinite-dimensional Lie Algebras. Cambridge University Press, Cambridge,
1990.

\bibitem[Kas]{Kas} M. Kashiwara. The flag manifold of Kac-Moody Lie algebra. Algebraic analysis, geometry, and number theory (Baltimore, MD, 1988), 161-190, Johns Hopkins Univ. Press, Baltimore, MD, 1989.

\bibitem[Kato]{Kato} S. Kato. 
Loop structure on equivariant $K$-theory of semi-infinite flag manifolds.
Ann.\ of Math.\ (2) \textbf{202} (2025), no. 3, 1001--1075.

\bibitem[KK]{KK} B. Kostant and S. Kumar, \textit{$T$-equivariant $K$-theory of generalized flag varieties}, J. Differential Geom. \textbf{32} (1990), 549--603.

\bibitem[KS]{KS} Kashiwara, M.,  Shimozono, M. (2009). Equivariant K-theory of affine flag manifolds and affine Grothendieck polynomials. Duke Mathematical Journal, 148(3), 501-538.

\bibitem[Ku]{Ku} Shrawan Kumar, Positivity in T-equivariant K-theory of flag varieties associated to Kac–Moody groups. J. Eur. Math. Soc. 19 (2017), no. 8, pp. 2469–2519

\bibitem[Ku1]{Ku1} Shrawan Kumar, Kac-Moody Groups, their Flag Varieties and Representation Theory. Progr. Math. 204, Birkh\"auser (2002) Zbl 1026.17030 MR 1923198

\bibitem[Ku2]{Ku:personal} S. Kumar, personal communication.

\bibitem[Ku3]{Ku3} S. Kumar, \textit{Conjectural positivity for Pontryagin product in equivariant $K$-theory of loop groups}, J. Pure Appl. Algebra \textbf{230} (2026), 108274; arXiv:2510.07689.



\bibitem[LLiMiS]{LLiMiS} T. Lam, C. Li, L. Mihalcea, and M. Shimozono.
A conjectural Peterson isomorphism in $K$-theory.
J. Algebra 513 (2018), 326–343.

\bibitem[LLMS]{LLMS} Lam, T., Lapointe, L., Morse, J., and Shimozono, M. Affine insertion and Pieri rules for the affine Grassmannian.
Mem. Amer. Math. Soc. 208 (2010), no.~977. doi: 10.1090/S0065-9266-10-00576-4.

\bibitem[LLMSSZ]{LLMSSZ} T. Lam, L. Lapointe, J. Morse, A. Schilling, M. Shimozono, and M. Zabrocki.
$k$-Schur functions and affine Schubert calculus. Fields Institute Monographs 33, Springer, New York;
Fields Institute for Research in Mathematical Sciences, Toronto, 2014.






\bibitem[LP]{LP} Lenart, C.,  Postnikov, A. (2007). Affine Weyl Groups in K-Theory and Representation Theory. International Mathematics Research Notices, 2007.

\bibitem[LP1]{LP1} Lenart, C.,  Postnikov, A. (2008). A Combinatorial Model for Crystals of Kac-Moody Algebras. Transactions of the American Mathematical Society, 360(8), 4349–4381. http://www.jstor.org/stable/20161427


\bibitem[LenS]{LenS} Lenart, C., and Shimozono, M. ``Equivariant $K$-Chevalley rules for Kac-Moody flag manifolds''.
American Journal of Mathematics, vol. 136, no. 5, 2014, pp. 1175–213. JSTOR, http://www.jstor.org/stable/24477624.






\bibitem[LS2]{LS-dgg} Thomas Lam. Mark Shimozono. "Dual graded graphs for Kac–Moody algebras." Algebra Number Theory 1 (4) 451 - 488, 2007. https://doi.org/10.2140/ant.2007.1.451


\bibitem[LSS]{LSS} Lam, T., Schilling, A., and Shimozono, M. (2010). K-theory Schubert calculus of the affine Grassmannian. Compositio Mathematica, 146(4), 811-852. doi:10.1112/S0010437X09004539

\bibitem[Lus]{Lus} G. Lusztig. Some examples of square integrable representations of semisimple p-adic groups. Trans. AMS 277 (1983), no. 2, 623–653.

\bibitem[LuS]{LuS} M. Lugo and M. Shimozono.
A quantum Bruhat graph interpretation of the M\"obius function on affine Grassmannian elements.
Preprint 2026.

\bibitem[Mac]{Mac} I. G. Macdonald. Symmetric Functions and Hall Polynomials. 2nd ed., Oxford Mathematical Monographs, Oxford University Press, 1995.

\bibitem[MM]{MM} K.~C.~Misra and T.~Miwa. Crystal base for the basic representation of 
$U_q(sl(n))$. Comm. Math. Phys. 134 (1990), no. 1, 79–88.

\bibitem[PR]{PR} G. Pappas and M. Rapoport. Twisted loop groups and their affine flag varieties. Adv. Math. 219 (2008), no. 1, 118--198.

\bibitem[PP]{PP} Patrias, Rebecca; Pylyavskyy, Pavlo. Dual filtered graphs. Algebraic Combinatorics, Volume 1 (2018) no. 4, pp. 441-500. doi : 10.5802/alco.21. https://alco.centre-mersenne.org/articles/10.5802/alco.21/


\bibitem[EC1]{EC1} R. Stanley. Enumerative Combinatorics, Volume 1, 2nd ed. Cambridge Studies in Advanced Mathematics 49, Cambridge University Press, 2012.

\bibitem[St]{St} R. Stanley. Differential posets. J. American Mathematical Society Volume 1 (1988) no. 4, pp. 919–961.

\bibitem[vL]{vL} M. van Leeuwen. 
Edge sequences, ribbon tableaux, and an action of affine permutations.
European J. Combin. 20 (1999), no. 2, 179–195.

\end{thebibliography}
\end{document}